\documentclass[12pt]{amsart}
\usepackage[T1]{fontenc}
\usepackage{lmodern,amsmath,amssymb,amsthm,mathtools}
\usepackage[margin=1in]{geometry}
\usepackage{microtype}
\usepackage{enumitem}
\usepackage[colorlinks=true,linkcolor=blue,citecolor=blue,urlcolor=blue]{hyperref}

\usepackage{booktabs,needspace,mathrsfs,tabularx}
\usepackage{capt-of}
\usepackage{tikz-cd}
\numberwithin{equation}{section}
\newtheorem{theorem}{Theorem}[section]
\newtheorem{lemma}[theorem]{Lemma}
\newtheorem{proposition}[theorem]{Proposition}
\newtheorem{corollary}[theorem]{Corollary}
\newtheorem*{claim}{Claim}
\theoremstyle{definition}\newtheorem{definition}[theorem]{Definition}
\theoremstyle{remark}\newtheorem{remark}[theorem]{Remark}
\newcommand{\R}{\mathbb R}\newcommand{\Q}{\mathbb Q}\newcommand{\Z}{\mathbb Z}
\newcommand{\C}{\mathbb C}
\newcommand{\Ahat}{\widehat A}
\newcommand{\Scal}{\operatorname{Scal}}
\newcommand{\Sc}{\operatorname{Scal}}
\newcommand{\overbar}{\overline}

\newcommand{\Hess}{\operatorname{Hess}}
\newcommand{\II}{\mathrm{II}}
\newcommand{\supp}{\operatorname{supp}}

\newcommand{\ch}{\operatorname{ch}}

\newcommand{\PD}{\operatorname{PD}}

\newcommand{\Id}{\operatorname{id}}
\newcommand{\weight}{\omega}

\DeclareMathOperator{\sgn}{sgn}

\title{Positive scalar curvature and higher $\widehat A$-genera}
\author{Qiaochu Ma}
\address[Qiaochu Ma]{Department of Mathematics, Texas A\&M University }
\email{qiaochu@tamu.edu}
\author{Jinmin Wang}
\address[Jinmin Wang]{State Key Laboratory of Mathematical Sciences, Academy of Mathematics and Systems Science, Chinese Academy of Sciences}
\email{jinmin@amss.ac.cn}
\author{Zhizhang Xie}
\address[Zhizhang Xie]{ Department of Mathematics, Texas A\&M University }
\email{xie@tamu.edu}
\author{Guoliang Yu}
\address[Guoliang Yu]{ Department of Mathematics, Texas A\&M University }
\email{guoliangyu@tamu.edu}
\author{Bo Zhu}
\address[Bo Zhu]{Yau Mathematical Sciences Center, Tsinghua University}
\email{zhub@tsinghua.edu.cn}
\date{}

\newcommand{\prob}{\mu}

\begin{document}

\begin{abstract}
We prove that all higher $\widehat A$-genera of a closed oriented
manifold $M$ vanish if its universal cover is spin and $M$ admits
a metric of positive scalar curvature, confirming a conjecture
of Gromov-Lawson and Rosenberg. Combined with work of Jung and Stolz, this shows
that, for closed  spin manifolds of dimension at least
five, positive scalar curvature exists rationally if and only
if all higher $\widehat A$-genera vanish. More precisely, the vanishing holds if and only if some positive multiple of the manifold's spin bordism class over the classifying space of its fundamental group contains a manifold with positive scalar curvature. In low dimensions, the same statement holds for $M\times B$, where $B$ is a Bott manifold, that is, a closed simply connected spin $8$-manifold with $\widehat A(B)=1$.

We also prove a stronger integral vanishing theorem, as predicted
by the Gromov--Lawson--Rosenberg conjecture, the strong Novikov conjecture, and the  Baum--Connes conjecture.
 Let $M^n$ be a closed spin manifold with fundamental group $\Gamma$. If $M$ admits a metric of positive scalar curvature, then the image of the real Dirac class $[D_M^{\mathbb R}]$ vanishes in the real equivariant $K$-homology group $KO_n^\Gamma(\underline E\Gamma)$, where  $\underline E\Gamma$ is the universal space for proper $\Gamma$-actions. Combined with work of Rosenberg and Stolz, this gives a necessary and sufficient condition for stable positive scalar curvature: $M\times B^r$ admits a metric of positive scalar curvature for some $r\ge0$ if and only if the image of the real
Dirac class vanishes in $KO_n^\Gamma(\underline E\Gamma)$.

Our proof builds on Schoen--Yau's prescribed
mean curvature equations in their proof of the positive
mass theorem, Gromov--Lawson's enlargeability construction,
Connes--Gromov--Moscovici's use of families of maps to
Euclidean space to detect homology classes in their work
on the Novikov conjecture, and the scalar curvature deformation
from the OpenAI preprint on rational inessentiality and
a companion article on positive scalar curvature.
We express the higher $\widehat A$-genera
in terms of relative family indices of Dirac operators with coefficients in
relative vector bundles on the total space of a family
of copies of its universal cover over an auxiliary
parameter space. We then solve a nonlinear mean-curvature
equation to enlarge the fiber metrics, making the
twisting curvature arbitrarily small along the fibers
while preserving a positive lower bound for 
scalar curvature. We apply
the Lichnerowicz formula to prove uniform invertibility
of the Dirac operators and hence the vanishing of their
relative family indices. We then use the relative
family index formula to conclude that the higher $\widehat A$-genera
 vanish. To prove the integral vanishing
theorem, we apply the same deformation to representatives
of real Thom classes and combine the resulting vanishing
of real family indices with the real equivariant
completion theorem and a nilpotence argument.
\end{abstract}

\maketitle

\tableofcontents

\section{Introduction}
\label{sec:introduction}

Scalar curvature is the weakest curvature invariant in Riemannian geometry, yet the existence of a metric with positive scalar curvature constrains both the geometry and the topology of the underlying manifold. It also plays a central role in general
relativity: the scalar curvature measures the energy density of matter. The positive mass theorem then shows that an isolated gravitating system, modeled by an asymptotically flat manifold with nonnegative scalar curvature, has nonnegative total mass \cite{SYMass,WittenMass}. Scalar curvature thus lies at the crossroads of differential geometry, topology, and mathematical physics. A fundamental question is therefore: which smooth closed
manifolds admit a Riemannian metric of positive scalar curvature?

An important obstruction to positive scalar curvature on spin
manifolds comes from the Dirac operator. For a closed spin manifold with a Riemannian metric $g$, Lichnerowicz's formula
\[
 D^2=\nabla^*\nabla+\frac{\Scal_g}{4}
\]
implies  that the Dirac operator $D$   is invertible
when the scalar curvature $\Scal_g$ is positive \cite{Lichnerowicz}.
Together with the Atiyah--Singer index theorem, this implies
that the $\widehat A$-genus must vanish when a closed spin manifold has positive scalar curvature \cite{AS}.

The surgery theorem of Gromov--Lawson
\cite[Theorem~A]{GL} and Schoen--Yau
\cite[Corollary~6]{SYStructure} shows that  if two closed simply connected spin
manifolds of the same dimension at least five represent the
same spin bordism class, then one admits a metric of positive
scalar curvature if and only if the other does. Thus, in the simply connected spin case,
the existence problem reduces to determining which spin
bordism classes admit representatives with positive scalar
curvature. Gromov--Lawson proved that the $\widehat A$-genus is
the only rational obstruction to existence of positive scalar curvature \cite[Corollary~B]{GL}: its vanishing
is equivalent to some positive integer multiple of the spin
bordism class being represented by a simply connected manifold
with positive scalar curvature. Stolz later strengthened this
rational result to a complete criterion for the manifold itself
\cite[Theorem~A]{Stolz}: such a spin  simply connected  manifold admits a metric of positive
scalar curvature if and only if the index of its real Dirac operator, a refinement
of the $\widehat A$-genus, vanishes.

For manifolds with nontrivial fundamental group, the existence
problem involves additional global topology. Gromov conjectured
that every closed oriented manifold with positive scalar curvature
has vanishing simplicial volume \cite{Gromov1986Large, GromovFourLectures}. 
A more general obstruction was formulated
by Gromov-Lawson and  Rosenberg in terms of higher $\widehat A$-genera
\cite{GLComplete,  Rosenberg1983}. Let $M^n$ be a closed manifold,
$\Gamma=\pi_1(M)$, $B\Gamma$ be the classifying space,  and let $u:M\to B\Gamma$ classify the
universal cover. If $\Ahat_j(TM)\in H^{4j}(M;\Q)$ denotes
the degree-$4j$ component of the $\widehat A$-class, a higher
$\widehat A$-genus is a pairing
\[
 \bigl\langle\Ahat_j(TM)\cup u^*c,[M]\bigr\rangle,
 \qquad c\in H^{n-4j}(B\Gamma;\Q).
\]
Gromov-Lawson and Rosenberg conjectured that all higher $\widehat A$-genera vanish when $M$
admits positive scalar curvature and its universal cover is spin \cite{GLComplete, Rosenberg1983}.

There has been substantial recent progress in understanding
vanishing phenomena for manifolds with positive scalar curvature.
 Building on the work \cite{MY}, 
we proved Gromov's
simplicial-volume vanishing conjecture for closed oriented
manifolds whose universal cover is spin. More generally, we
showed that positive scalar curvature forces the Poincar\'e dual
of every component of the $\widehat A$-class to have zero
simplicial norm \cite[Theorem~1.1]{MWXYZ}. Our previous result also gives
vanishing of the simplicial volume under nonnegative scalar
curvature,  with the same hypothesis on the universal cover
\cite[Corollary~1.2]{MWXYZ}. 
OpenAI subsequently proved that every closed connected oriented
smooth manifold of dimension at least two with positive scalar
curvature is \emph{rationally inessential}, without a spin
assumption \cite[Theorem~1.1]{OpenAI}. In other words,
$ u_*[M]=0$ in $H_n(B\Gamma;\Q).$

The first goal of this article is to prove Gromov-Lawson and Rosenberg's higher
$\widehat A$-vanishing conjecture for manifolds whose universal
cover is spin \cite{GLComplete, Rosenberg1983}. 
When $M$ itself is spin, we also prove an integral vanishing theorem
and obtain a criterion for existence of positive scalar curvature after Bott
stabilization.

\begin{theorem}[]
\label{thm:main}
Let $M^n$ be a closed connected oriented manifold, with $n\geq2$,
whose universal cover is spin. Set $\Gamma=\pi_1(M)$, and let
$u:M\to B\Gamma$ classify the universal cover. If $M$ admits a
metric of positive scalar curvature, then
\begin{equation}\label{eq:main}
 u_*\bigl(\Ahat_j(TM)\cap[M]\bigr)=0
 \quad\text{in }H_{n-4j}(B\Gamma;\Q)
 \qquad(0\leq4j\leq n).
\end{equation}
Equivalently, every  higher $\widehat A$-genus vanishes:
\begin{equation}\label{eq:higher-genus}
 \bigl\langle\Ahat_j(TM)\cup u^*c,[M]\bigr\rangle=0
 \qquad\text{for every }c\in H^{n-4j}(B\Gamma;\Q),
 \quad 0\leq4j\leq n.
\end{equation}
\end{theorem}

When $j=0$, Theorem \ref{thm:main} recovers OpenAI's result on rational inessentiality under the spin universal cover and positive scalar curvature  condition. As a consequence, any closed aspherical manifold does not admit a metric with positive scalar curvature. The non-existence of metrics of positive scalar curvature on closed aspherical
manifolds was previously  proved in dimensions $4$ and $5$ by Chodosh--Li \cite{ChodoshLi}, and independently in dimension $5$ by Gromov \cite{GromovAspherical5}.

As an application of the above theorem, we obtain a rational existence criterion for existence of Riemannian metrics with positive scalar curvature. 
To state our result, recall that, for a space $X$, the spin bordism group
$\Omega_n^{\mathrm{Spin}}(X)$ consists of bordism classes of pairs $(N,v)$,
where $N$ is a closed spin manifold of dimension $n$ and
$v\colon N\to X$ is a continuous map.
 Two pairs represent the same class
if there is a compact spin bordism between them together with a
map to $X$ extending their given maps. Addition in the bordism group is induced by
disjoint union. We write
$\Omega_n^{\mathrm{Spin},+}(X)$ for the subgroup of classes
having a representative that admits positive scalar curvature;
such representatives may be disconnected.

For a closed connected spin
manifold $M^n$ with $n\geq5$, the Gromov--Lawson
bordism theorem shows that $M$ admits positive scalar curvature
if and only if its class $[M,u]$ over $B\Gamma$ has a
representative with positive scalar curvature
\cite[Theorem~1.5]{RS}. This makes it natural to ask which
classes, or which positive multiples of classes, have such
representatives. The higher $\widehat A$-genera are bordism
invariants and provide the rational obstructions to this
existence problem. 

Combined with the work of
Jung and Stolz (see \cite[Theorem 3.7]{RS}), we obtain the following consequence of Theorem \ref{thm:main}. 

\begin{theorem}[]
\label{thm:bordism-intro}
Let $M^n$ be a closed connected spin manifold of dimension
$n\geq5$, and set $\Gamma=\pi_1(M)$. Then all higher
$\widehat A$-genera of $M$ vanish if and only if a positive
integer multiple of its spin bordism class in
$\Omega_n^{\mathrm{Spin}}(B\Gamma)$ has a representative
admitting a metric of positive scalar curvature.
The representative can be chosen connected, with its map to
$B\Gamma$ inducing an isomorphism on fundamental groups.
\end{theorem}

The passage to a positive multiple is in general necessary,
even in the simply connected spin case, because the
$\widehat A$-genus does not contain torsion obstructions to
positive scalar curvature \cite{Hitchin}.

Theorem~\ref{thm:bordism-intro} provides a rational existence criterion,
allowing positive multiples of spin bordism classes.
Our next theorem reveals a deeper, integral picture:
positive scalar curvature forces the image of the
real Dirac class to vanish in equivariant
$KO$-homology of the universal space for proper actions of the fundamental group.
This integral vanishing, in turn, gives a necessary
and sufficient condition for the existence of positive
scalar curvature after Bott stabilization, for
arbitrary fundamental groups.
 To state
it, let $E\Gamma$ be the universal free $\Gamma$-space and let
$\underline E\Gamma$ be the universal space for proper
$\Gamma$ actions \cite{BaumConnesHigson1994}. The union of the Rips complexes $P_\Lambda$ with all $\Lambda\geq 0$ give a concrete
realization of the space $\underline E\Gamma$. For each $P_\Lambda$,   its vertices are the elements of $\Gamma$, and a finite set spans
a simplex when its diameter is at most $\Lambda$, here distance is measured using the word metric of the group $\Gamma$. 
The canonical map $E\Gamma\to\underline E\Gamma$ induces the
homomorphism
\begin{equation}\label{eq:intro-proper-comparison}
 j_{\Gamma,n}\colon KO_n(B\Gamma)\cong KO_n^\Gamma(E\Gamma)
      \longrightarrow KO_n^\Gamma(\underline E\Gamma),
\end{equation}
where $KO_n$ denotes periodic real $K$-homology and $KO_n^\Gamma$
its equivariant version. For a closed connected spin manifold
$M^n$ with $\Gamma=\pi_1(M)$ and classifying map
$u\colon M\to B\Gamma$, let
\[
 \widetilde u\colon\widetilde M\to\underline E\Gamma
\]
be the composite of the equivariant lift $\widetilde M\to E\Gamma$
of $u$ with the canonical map $E\Gamma\to\underline E\Gamma$.
Write $[D_M]\in KO_n(M)$ and
$[D_{\widetilde M}]\in KO_n^\Gamma(\widetilde M)$ for the real
Dirac classes of $M$ and its universal cover. Then
\begin{equation}\label{eq:intro-proper-dirac}
 \widetilde u_*[D_{\widetilde M}]
   =j_{\Gamma,n}\bigl(u_*[D_M]\bigr)
   \quad\text{in }KO_n^\Gamma(\underline E\Gamma).
\end{equation}

\begin{theorem}\label{thm:stable-intro}
Let $M^n$ be a closed connected spin manifold, set
$\Gamma=\pi_1(M)$, and let $u\colon M\to B\Gamma$ classify its
universal cover, with $\widetilde u$ as above. Let $B$ be a Bott
manifold, that is, a closed simply connected spin manifold of
dimension $8$ with $\Ahat(B)=1$. Then
$\widetilde u_*[D_{\widetilde M}]=0$ in
$KO_n^\Gamma(\underline E\Gamma)$ if and only if $M\times B^k$
admits a metric of positive scalar curvature for some integer
$k\geq0$.
\end{theorem}

When $M$ is simply connected, the class
$\widetilde u_*[D_{\widetilde M}]$ reduces to the real Dirac index
$\alpha(M)\in KO_n(\mathrm{pt})$ appearing in Stolz's theorem
\cite{Stolz}.

The above theorem is predicted by the stable Gromov-Lawson-Rosenberg conjecture \cite{RS},  the integral strong Novikov conjecture \cite{S8Kasparov}, and the injectivity part of the Baum-Connes conjecture \cite{BaumConnesHigson1994}.
OpenAI has produced a counterexample to the reduced version of the strong Novikov conjecture and the Baum-Connes conjecture \cite{OpenAI2026Injectivity}.
Building on OpenAI's preprint, Nowak \cite{S8Nowak} has constructed a counterexample to the stable version of the
reduced Gromov--Lawson--Rosenberg conjecture.
Remarkably, despite these counterexamples, Theorem~\ref{thm:stable-intro} shows
that the geometric principles behind these conjectures remain true.

\subsection{Organization}
\label{subsec:organization}

In Section~\ref{subsec:proof-outline}, we outline the proof.
In Section~\ref{sec:compact-pairing}, we construct the parameter manifold, the compactly
supported Thom class, and the finite distance coordinates used
to realize that class on a relative target; we also establish
the perturbation bounds that preserve the relative class and
explain the modifications needed when the fundamental group
has torsion.
In Section~\ref{sec:weighted-deformation}, we prove the deformation theorem for a finite
family of coordinate functions by iterating the one-coordinate
construction, using the scalar curvature estimate in Appendix~\ref{app:single-component-computations}
and the solvability of the nonlinear divergence equation in
Appendix~\ref{app:solvability}. We also show that the displacement of each coordinate
can be kept within a prescribed bound and establish the uniform
regularity needed for compact parameter families.
In Section~\ref{sec:bundle-comparison}, we realize the relative class by a twisting
bundle, apply the deformation theorem, and make a conformal
change of the fiber metrics; use the ordinary Lichnerowicz formula
to obtain uniform invertibility, and  finally by the relative family index
formula we complete the proof of  higher $\widehat{A}$-genera vanishing when $M$ is spin.
In Section~\ref{sec:bordism}, we combine the vanishing theorem with the
classical spin bordism criterion to characterize the classes
for which a positive multiple has a representative of positive
scalar curvature; we also arrange that the representative is
connected and that its map to the classifying space induces
the prescribed isomorphism on fundamental groups.
In Section~\ref{sec:proper-dirac}, we prove integral vanishing of the proper equivariant
real Dirac class for arbitrary fundamental groups and give a necessary and sufficient condition for a spin manifold to have 
positive scalar curvature after Bott stabilization.
In Appendix~\ref{app:universal-spin}, we prove   the higher $\widehat{A}$-genera vanishing  where only the universal cover
is spin; we construct the coefficient spinor bundle, enlarge
the metric in the parameter directions, and use a conformal
change and a numerical relative index to prove the required
vanishing.
In Appendix~\ref{app:single-component-computations}, we give the geometric computations underlying the
one-coordinate weighted scalar-curvature estimate.
In Appendix~\ref{app:solvability}, we prove existence, uniqueness, and the regularity
needed for smooth parameter dependence for the nonlinear mean curvature
equation, using uniform gradient estimates and the method of continuity.
In Appendix~\ref{app:proper-stolz-kernel}, we provide further
details of the proof outlined in~\cite[pp.~25--27]{StolzProper},
showing that the kernel of the natural comparison map
$KO_n(B\Gamma)\to KO_n^\Gamma(\underline E\Gamma)$ is contained
in the subgroup generated, after Bott periodicity, by Dirac
classes of closed spin manifolds with positive scalar curvature.

\section*{Acknowledgments}

This paper builds on the deformation techniques from the OpenAI preprints
\cite{OpenAI,AttachedWidth}, on the enlargeability and hypereuclidean
methods of Gromov--Lawson \cite{GLComplete}, on the almost flat bundles
and the parameter space construction of Connes--Gromov--Moscovici
\cite{CGM}, and on Schoen--Yau's use of graph hypersurfaces in their
proof of the positive mass theorem \cite{SYMassII}. We are very grateful to Shmuel Weinberger for truly  inspiring discussions, and in particular for suggesting that the integral Dirac class might vanish for spin manifolds with positive scalar curvature.

\section{Outline of the proof}
\label{subsec:proof-outline}

In this section, we explain how a relative family index of Dirac
operators with coefficients encodes the higher $\widehat A$-genera
and how a geometric deformation makes the curvature of the
coefficient bundles arbitrarily small along the fibers, while
keeping the scalar-curvature control needed for the Lichnerowicz
formula to force this index to vanish. We begin with the
nonpositively curved case, where the deformation is given by an
explicit geometric contraction. We then turn to the case of a
general torsion-free fundamental group, where the deformation is
constructed by solving a nonlinear prescribed mean curvature
equation.

We first recall the family construction of Gromov--Lawson
\cite[Section~13]{GLComplete}. Let $K^N$ be a closed oriented
nonpositively curved manifold, let $L^n$ be a closed spin manifold,
and let $f\colon L\to K$ be a smooth map. For simplicity, assume that
$N$ is even. Write $\Gamma=\pi_1(K)$, let $\widetilde K\to K$ be the
universal cover, and let $\widetilde L\to L$ be its pullback under
$f$, with equivariant lift $\widetilde f\colon\widetilde L\to
\widetilde K$. The Cartan--Hadamard theorem gives a family of maps
\begin{equation}\label{eq:GL-map}
  \varphi_\varepsilon\colon
  (\widetilde L\times\widetilde K)/\Gamma\longrightarrow TK,
  \qquad
  [x,y]\longmapsto
  \varepsilon\exp_y^{-1}\bigl(\widetilde f(x)\bigr),
  \qquad \varepsilon>0.
\end{equation}
Here $T_y\widetilde K$ is identified with the tangent space of $K$
at the image of $y$.

The graph of $\widetilde f$ is the smooth submanifold consisting of
the pairs $(x,\widetilde f(x))$ in
$\widetilde L\times\widetilde K$. The $\Gamma$-equivariance of
$\widetilde f$ provides a well-defined embedding
\[
  \iota_L\colon L\hookrightarrow
  (\widetilde L\times\widetilde K)/\Gamma,
  \qquad [x]\longmapsto[x,\widetilde f(x)],
\]
whose normal bundle is $f^*TK$. Let
$\Theta\in H_c^N(TK;\mathbb Q)$ be the Thom class of $TK$,
normalized to have integral one on each oriented tangent fiber.
The map $\varphi_\varepsilon$ is proper, and its inverse image of
the zero section is precisely $\iota_L(L)$. Its pullback
$\tau_L=\varphi_\varepsilon^*\Theta$ is the compactly supported
Thom class of this embedding, independent of $\varepsilon>0$.

In the non-positively curved case, the geometric deformation is  produced by the fiberwise rescaling
$v\mapsto\varepsilon v$ on $TK$. Nonpositive curvature then makes each
map $\exp_y^{-1}$ $1$-Lipschitz, so the differential of
$\varphi_\varepsilon$ in the $\widetilde L$-directions is of order
$\varepsilon$. This contraction can also be interpreted as a metric enlargement:
for $0<\varepsilon<1$, multiplying the source metric on each
Euclidean tangent space by $\varepsilon^{-2}$ makes the identity
map $\varepsilon$-Lipschitz.
Fix a bundle with connection on $TK$, trivial outside a compact
set, whose relative Chern character is $k\Theta$ for some positive
integer $k$. Positive fiberwise rescalings are properly homotopic,
so the pulled-back relative bundle class remains fixed, with Chern
character $k\tau_L$, while the curvature of its connection in the
$\widetilde L$-directions is of order $\varepsilon^2$.
If $L$ has positive scalar curvature, the Lichnerowicz formula
makes both the twisted and untwisted Dirac families uniformly
invertible for sufficiently small $\varepsilon$, here the twisted and untwisted Dirac families are the Dirac operators with coefficients in the relative bundle class. Their relative
index therefore vanishes. The relative family index theorem then
implies $f_*(\widehat A_j(TL)\cap[L])=0$ for every $j$, proving the
vanishing of all higher $\widehat A$-genera associated to $f$.

We now turn to a closed spin manifold $M^n$ with torsion-free
fundamental group $\Gamma$ and classifying map $u\colon M\to B\Gamma$.
Fix a metric $g$ on $M$ satisfying
\begin{equation}\label{eq:outline-psc-bound}
  \Scal_g\ge\sigma^2>0.
\end{equation}
For sufficiently large $\Lambda$, the map $u$ factors through the
finite quotient complex $P_\Lambda/\Gamma$, where $P_\Lambda$
denotes the Rips complex defined in the introduction.
 A smooth thickening of this
complex, followed by doubling, gives a closed oriented manifold
$Y$ of even dimension $N$ and maps
\begin{equation}\label{eq:outline-factorization}
  M\xrightarrow{f}Y\xrightarrow{h}B\Gamma,
  \qquad h\circ f\simeq u.
\end{equation}
We choose $f$ smooth. The manifold $Y$ will play the role of $K$
in the preceding example.

Let $\widetilde Y\to Y$ be the covering classified by $h$.
Its pullback under $f$ is the universal cover $\widetilde M\to M$,
and $f$ has an equivariant lift $\widetilde f$. Set
$Z=(\widetilde M\times\widetilde Y)/\Gamma$, and let
$p\colon Z\to Y$ be the projection. The $\Gamma$-equivariance of
$\widetilde f$ gives a well-defined embedding
\begin{equation}\label{eq:outline-graph}
  \iota\colon M\hookrightarrow Z,
  \qquad [x]\longmapsto[x,\widetilde f(x)].
\end{equation}
Its normal bundle is $f^*TY$, so it has a compactly supported
Thom class
\begin{equation}\label{eq:outline-thom}
  \tau\in H_c^N(Z;\mathbb Q).
\end{equation}
We realize a positive integer multiple of $\tau$ as the compactly
supported Chern character of a relative vector bundle class
$\xi\in K_c^0(Z)$, so that $\ch_c(\xi)=k\tau$ for some $k>0$.
Concretely, $\xi$ is represented by a bundle with a specified
trivialization outside a compact set, compared with the trivial
bundle of the same rank.

The \emph{Thom identity} expresses the defining property of $\tau$:
integrating a cohomology class on $Z$ against $\tau$ is the same
as restricting it to $\iota(M)$ and integrating over $M$.
Geometrically, the Thom class has integral one along each oriented
normal fiber. Since $p\circ\iota=f$, the relative family index
formula therefore implies
\begin{equation}\label{eq:outline-index}
  \begin{aligned}
  \ch\bigl(\operatorname{Ind}(D^\xi)\bigr)
  &=p_!\bigl(p_M^*\Ahat(TM)\cup\ch_c(\xi)\bigr)\\
  &=k\sum_{0\le4j\le n}
    \operatorname{PD}_Y\!\left(
      f_*(\Ahat_j(TM)\cap[M])\right).
  \end{aligned}
\end{equation}
Here $p_M\colon Z\to M$ is the natural projection
$[x,y]\mapsto[x]$, and $D^\xi$ denotes the family of  Dirac
operators along the fibers of $p\colon Z\to Y$, with coefficients
in the relative bundle class $\xi$. The vertical tangent bundle
of $p$ is $p_M^*TM$, so its $\Ahat$-class is $p_M^*\Ahat(TM)$.

Note that the terms on the right lie in different degrees.
Thus vanishing of this one family index forces every class
$f_*(\Ahat_j(TM)\cap[M])$ to vanish. Since $h\circ f\simeq u$, this
gives the desired vanishing of the higher $\widehat A$-genera.
These topological constructions are carried out inSection~\ref{sec:compact-pairing}.

Our main geometric idea is to achieve the required contraction by
enlarging the metrics along the fibers, while preserving the
relative bundle class and controlling the loss of weighted scalar
curvature. Smooth distance coordinates, followed by a cutoff,
give a bounded map
\begin{equation}\label{eq:outline-bounded-coordinates}
  G=(G_1,\ldots,G_q)\colon Z\longrightarrow\mathbb R^q.
\end{equation}
The twisting bundle is obtained by pulling back a bundle on a
comparison space using $G$ and the projection $p$. The coordinate
construction ensures that a deformation of $G$ preserves $\xi$
provided each coordinate moves by less than a prescribed amount.
This construction is adapted from \cite[Section~3]{OpenAI}; the
displacement bound is given in Proposition~\ref{prop:top-controlled}.

We enlarge the metric in the gradient direction of each coordinate
in turn. This decreases the norm of its differential, and
subsequent enlargements preserve the bounds already obtained.
We realize these enlargements by identifying a fiber $X$ with the
graph of a smooth real-valued function on $X$ and taking the
metric induced from a suitable metric on $X\times\mathbb R$.
Inspired by Schoen--Yau's use of Jang's equation
\cite[Sections~2--4]{SYMassII}, we choose the functions defining the
graphs by solving a nonlinear prescribed curvature equation.

This nonlinear equation controls both the displacement of the coordinates and
the change in weighted scalar curvature,
\[
  \Scal_\omega(g)
  =\Scal_g-2\Delta_g\omega-|d\omega|_g^2,
\]
where $\omega$ is an auxiliary bounded function. 
Repeating the construction with successively smaller displacement
allowances makes all coordinate differentials as small as desired
in finitely many steps, while keeping the total displacement within
the prescribed bound and controlling the loss of weighted scalar
curvature. This deformation theorem is proved in
Section~\ref{sec:weighted-deformation}.

Finally, a conformal change converts the positive weighted
scalar curvature lower bound into a uniform positive scalar curvature
lower bound, while keeping the twisting curvature sufficiently small
relative to this bound. The bounded auxiliary function ensures
that the new fiber metrics remain complete. The scalar curvature
term thus dominates the twisting term in the Lichnerowicz formula,
so both the twisted Dirac family and the Dirac family with trivial
coefficients are uniformly invertible. Their relative family
index therefore vanishes. The index formula~\eqref{eq:outline-index}
then implies the required vanishing of the higher
$\widehat A$-genera.

We treat the case when only the universal cover of $M$ is spin
in Appendix~\ref{app:universal-spin}, following Rosenberg's
construction with coefficients in a suitable
$C^\ast$-algebra~\cite[Section~3(B)]{Rosenberg1983}. For the integral vanishing theorem,
we apply the same deformation to real twisting bundles, making
the corresponding real Dirac families uniformly invertible and hence
forcing their relative family indices to vanish in real
$K$-theory.

\section{Mapping to Euclidean space}
\label{sec:compact-pairing}
In this section, we construct a parameter manifold $Y$, a
map $f\colon M\to Y$ and a relevant Thom class that detects the higher $\Ahat$ classes $f_*(\Ahat_j(TM)\cap[M])$.  Fix a metric $g$ on $M^n$ and use the same notation for its lift to
$\widetilde M$. We first assume that $\Gamma=\pi_1(M)$ is torsion-free.
Section~\ref{subsec:torsion} treats groups with torsion. 
\subsection{Mapping \texorpdfstring{$\widetilde M$}{the universal cover} to a Rips complex}
\label{subsec:probability}
Fix a finite symmetric generating set of $\Gamma$. Write $|\gamma|$
for word length and set
\begin{equation}\label{eq:word-metric}
 d_\Gamma(\gamma,\eta):=|\gamma^{-1}\eta|,\qquad
 B_\Gamma(\gamma,s):=\{\eta\in\Gamma:d_\Gamma(\gamma,\eta)\le s\}.
\end{equation}

\begin{definition}\label{def:rips-complex}
For $s\ge0$, the Rips complex $P_s$ has vertex set $\Gamma$.
A finite nonempty subset spans a simplex if and only if its diameter
is at most $s$. In barycentric coordinates,
\begin{equation}\label{eq:rips-complex}
 P_s=\Big\{\mathbf t=(t_\gamma)\in\ell_1(\Gamma):
 \ t_\gamma\ge0,\quad \sum_{\gamma\in\Gamma}t_\gamma=1,\quad
 \operatorname{diam}_{d_\Gamma}(\supp\mathbf t)\le s\Big\},
\end{equation}
where $\supp\mathbf t=\{\gamma:t_\gamma>0\}$. 
\end{definition}

Lift a finite triangulation $\mathcal T$ of $M$ along the covering
$p:\widetilde M\to M$, and choose one lift $\widetilde v_i$ for each
vertex $v_i$, $i\in I$. Every vertex of the lifted triangulation
$\widetilde{\mathcal T}$ is uniquely of the form $\gamma\widetilde v_i$. Define the labeling map 
\begin{equation}\label{eq:universal-cover-labels}
 \lambda:\operatorname{Vert}(\widetilde{\mathcal T})\longrightarrow\Gamma,
 \qquad \lambda(\gamma\widetilde v_i)\coloneqq \gamma.
\end{equation}
Denote 
\begin{equation}\label{eq:label-scale}
 s_*\coloneqq \max\left\{1,\, \max_{\sigma\in\widetilde{\mathcal T}}
          \operatorname{diam}_{d_\Gamma}
          \lambda\bigl(\operatorname{Vert}(\sigma)\bigr)\right\}<\infty .
\end{equation}
We define a map 
\begin{equation}\label{eq:affine-rips-map}
 \prob_0:\widetilde M\longrightarrow P_{s_*} 
 \textup{ by } 
 \prob_0(x):=\sum_{j=0}^k t_j\lambda(w_j),
\end{equation}
if $x$ has
barycentric coordinates $t_0,\ldots,t_k$ at the lifted vertices 
$w_0,\ldots,w_k$. 

In the following, we will work with smooth coordinate functions. Let $U_i$ be the open star of
$v_i$, which is the union of the relative interiors of the simplices containing
$v_i$. Choose a smooth partition of unity $(\varphi_i)_{i\in I}$ on
$M$ with $\supp\varphi_i\subset U_i$. 

Let $\widetilde U_i$ be the component of $p^{-1}(U_i)$ containing
$\widetilde v_i$. Denote the lifted functions of $\varphi_i$  by
\begin{equation}\label{eq:lifted-probability-weights}
 \varphi_{\gamma i}(x)\coloneqq 
 \begin{cases}
  \varphi_i(p(x)),&x\in\gamma\widetilde U_i,\\
  0,&\text{otherwise}.
 \end{cases}
\end{equation}
We define 
\begin{equation}\label{eq:smooth-rips-map}
 \prob\colon \widetilde M \to  P_{s_*} \textup{ by } \prob(x)\coloneqq \sum_{\gamma\in\Gamma}\prob_\gamma(x)\gamma, 
\end{equation}
where $\prob_\gamma\coloneqq \sum_{i\in I}\varphi_{\gamma i}.$

\subsection{The parameter manifold and the Thom class}
\label{subsec:parameter-manifold}

In this subsection, we construct a closed oriented manifold $Y$ that plays the role of the parameter space $K$ in the introduction (Section~\ref{sec:introduction}).
We then use the Thom class of the graph section over $M$ to identify
the Poincar\'e duals of the classes $f_*(\Ahat_j(TM)\cap[M])$ in $Y$.

Choose the scales
\begin{equation}\label{eq:comparison-rips-scale}
	R_0:=s_*+1,\qquad R\ge R_0,\qquad \Lambda:=100R.
\end{equation}
The $\Gamma$-equivariant map $\prob\colon\widetilde M\to P_{s_*}$
descends to a map
\begin{equation}\label{eq:quotient-probability-map}
	\overline\prob\colon M\longrightarrow P_{s_*}/\Gamma
	\subset P_\Lambda/\Gamma.
\end{equation}
Embed $P_\Lambda/\Gamma$ in $\R^N$ and choose a compact smooth
neighborhood $W$ that retracts onto $P_\Lambda/\Gamma$. Doubling $W$
along its boundary gives a closed oriented $N$-manifold
\begin{equation}\label{eq:parameter-double}
	Y:=W\cup_{\partial W}W.
\end{equation}
Let 
\begin{equation}\label{eq:inclusion-map}
e\colon P_\Lambda/\Gamma\hookrightarrow Y
\end{equation}
 denote the
inclusion into the first copy of $W$. Folding $Y$ onto $W$ and then
applying the retraction gives a map $\rho\colon Y\to P_\Lambda/\Gamma$
with $\rho\circ e=\Id$. Define
\begin{equation}\label{eq:gl-present-factorization}
	f:=e\circ\overline\prob\colon M\longrightarrow Y.
\end{equation}

\begin{remark}
	The double $Y$ is diffeomorphic to the boundary of
	$W\times[-1,1]\subset\R^{N+1}$ after rounding the corners. The outward
	unit normal trivializes the normal line bundle of this hypersurface.
	Consequently,
	\begin{equation}\label{eq:parameter-stable-tangent}
		TY\oplus\underline\R\cong\underline\R^{N+1},
		\qquad w_2(TY)=0,\qquad \Ahat(TY)=1.
	\end{equation}
\end{remark}

Let $\pi_Y\colon\widetilde Y\to Y$ be the pullback of the covering
$P_\Lambda\to P_\Lambda/\Gamma$ along $\rho$. Since
$\rho\circ f=\overline\prob$, the map $\prob$ induces a
$\Gamma$-equivariant lift
$\widetilde f\colon\widetilde M\to\widetilde Y$ of $f$.
Set $E:=(\widetilde M\times\widetilde Y)/\Gamma$, where $\Gamma$ acts
diagonally. The coordinate projections induce maps
\begin{equation}\label{eq:diagonal-projections}
	p_M\colon E\longrightarrow M,\qquad p_Y\colon E\longrightarrow Y.
\end{equation}
The graph of $\widetilde f$ descends to a section of $p_M$ given by
\begin{equation}\label{eq:pullback-thom-section}
	\iota\colon M\longrightarrow E,\qquad
	x\longmapsto[\widetilde x,\widetilde f(\widetilde x)],
\end{equation}
where $\widetilde x$ is any lift of $x$. Thus
$p_M\circ\iota=\Id$ and $p_Y\circ\iota=f$.

\begin{definition}
	Let
	\[
	\tau\in H^N(E,E\setminus\iota(M);\R)
	\]
	be the Thom class of the normal bundle of $\iota(M)$ in $E$. 
\end{definition}

Let $n=\dim M$. The defining property of the Thom class gives
\begin{equation}\label{eq:graph-thom-evaluation}
	\int_E\alpha\cup\tau=\int_M\iota^*\alpha,
	\qquad \alpha\in H^n(E;\R).
\end{equation}
Integration along the oriented fibers of $p_Y$, each diffeomorphic
to $\widetilde M$, defines a map
\begin{equation}\label{eq:universal-cover-fiber-integration}
	p_{Y!}\colon H_c^k(E;\R)\longrightarrow H^{k-n}(Y;\R).
\end{equation}

\begin{proposition}\label{prop:top-duality}
	For each integer $j$ with $0\le 4j\le n$,
	\begin{equation}\label{eq:weighted-poincare-dual}
		p_{Y!}\bigl(\Ahat_j(TM)\cup\tau\bigr)
		=\PD_Y\bigl(f_*(\Ahat_j(TM)\cap[M])\bigr)
		\in H^{N-n+4j}(Y;\R).
	\end{equation}
	In particular, if this class vanishes, then
	$u_*(\Ahat_j(TM)\cap[M])=0$ in $H_{n-4j}(B\Gamma;\R)$.
\end{proposition}

\subsection{Distance coordinates}\label{subsec:distance-coordinates}

In this subsection, we introduce the finite family of distance coordinates used to construct
the map $\mathcal V\colon(\widetilde M\times\widetilde Y)/\Gamma\to\R^q$.

Let $\ell_\infty(\Gamma)$ denote the space of bounded real-valued
functions on $\Gamma$, equipped with the supremum norm. For each
$a\in\Gamma$, the Kuratowski embedding based at $a$ is given by
\begin{equation}\label{eq:distance-embedding}
	\zeta_a\colon\Gamma\hookrightarrow\ell_\infty(\Gamma),\qquad
	\zeta_a(\gamma)(z):=d_\Gamma(\gamma,z)-d_\Gamma(a,z).
\end{equation}
The triangle inequality gives
\[
|\zeta_a(\gamma)(z)-\zeta_a(\gamma')(z)|
\le d_\Gamma(\gamma,\gamma'),
\]
with equality at $z=\gamma$. Thus $\zeta_a$ is an isometric embedding.
Extend $\zeta_a$ linearly over each simplex of $P_\Lambda$ by setting
\[
\zeta_a(\mathbf t):=\sum_{\gamma\in\Gamma}t_\gamma\zeta_a(\gamma).
\]

Put $B:=B_\Gamma(1,1000\Lambda)$. For $a\in\Gamma$ and $b\in B$, set
\begin{equation}\label{eq:local-distance-coordinate}
	F_{a,b}(\mathbf t):=\zeta_a(\mathbf t)(ab)
	=\sum_{\gamma\in\Gamma}t_\gamma
	\bigl(d_\Gamma(\gamma,ab)-|b|\bigr),
\end{equation}
where $|b|=d_\Gamma(1,b)$. Write
\[
F_a\colon P_\Lambda\longrightarrow\R^{|B_\Gamma(1,1000\Lambda)|},\qquad
F_a(\mathbf t):=\bigl(F_{a,b}(\mathbf t)\bigr)_{b\in B},
\]
and equip $\R^B$ with the maximum norm.

\begin{lemma}\label{lemma:finite-distance-coordinates}
	Each $F_{a,b}$ is continuous, proper, and linear on each simplex.
	For every $\mathbf t\in P_\Lambda$,
	\begin{equation}\label{eq:finite-distance-norm}
		\|F_a(\mathbf t)\|_\infty
		=F_{a,1}(\mathbf t)
		=\sum_{\gamma\in\Gamma}t_\gamma d_\Gamma(\gamma,a)
		=\|\zeta_a(\mathbf t)\|_\infty.
	\end{equation}
	If $\mathbf t,\mathbf t'\in P_{s_*}$ and
	$F_{a,1}(\mathbf t)+s_*\le 1000\Lambda$, then
	\begin{equation}\label{eq:finite-distance-support-bound}
		d_\Gamma(\gamma,\gamma')
		\le 2s_*+\|F_a(\mathbf t)-F_a(\mathbf t')\|_\infty
		\qquad
		(\gamma\in\supp\mathbf t,\ \gamma'\in\supp\mathbf t').
	\end{equation}
\end{lemma}

\begin{proof}
	Continuity and linearity on each simplex follow from
	\eqref{eq:local-distance-coordinate}. For every $z\in\Gamma$, the
	triangle inequality gives
	\[
	|\zeta_a(\mathbf t)(z)|
	\le\sum_{\gamma\in\Gamma}t_\gamma d_\Gamma(\gamma,a).
	\]
	Equality holds at $z=a$, which is the coordinate indexed by $b=1$.
	This proves \eqref{eq:finite-distance-norm}.
	
	To prove properness, observe that for $\mathbf t\in P_s$ and
	$\gamma\in\supp\mathbf t$, the support of $\mathbf t$ has diameter at
	most $s$, so
	\[
	d_\Gamma(a,\gamma)
	\le\sum_{\eta\in\Gamma}t_\eta
	\bigl(d_\Gamma(a,\eta)+d_\Gamma(\eta,\gamma)\bigr)
	\le F_{a,1}(\mathbf t)+s.
	\]
	Moreover, $d_\Gamma(a,\eta)\le |b|+d_\Gamma(ab,\eta)$, and hence
	$F_{a,1}(\mathbf t)\le F_{a,b}(\mathbf t)+2|b|$. Taking $s=\Lambda$,
	we see that if $F_{a,b}(\mathbf t)\le C$, then every vertex of
	$\supp\mathbf t$ lies within distance $C+2|b|+\Lambda$ of $a$. This proves that $F_{a,b}$ is proper.
	
	Finally, fix $\gamma\in\supp\mathbf t$ and
	$\gamma'\in\supp\mathbf t'$. The preceding support estimate with
	$s=s_*$ gives
	\[
	d_\Gamma(a,\gamma)\le F_{a,1}(\mathbf t)+s_*\le 1000\Lambda.
	\]
	Thus $b:=a^{-1}\gamma$ belongs to $B_\Gamma(1,1000\Lambda)$. Since $ab=\gamma$,  we have 
	\[
	|F_{a,b}(\gamma)-F_{a,b}(\gamma')|=d_\Gamma(\gamma,\gamma').
	\]
	On the other hand,  we have 
	\[
	\|F_a(\gamma)-F_a(\mathbf t)\|_\infty
	\le\sum_{\eta\in\Gamma}t_\eta d_\Gamma(\gamma,\eta)
	\le s_*.
	\]
	The same bound holds for $\gamma'$ and $\mathbf t'$. The triangle
	inequality now gives
	\[
	d_\Gamma(\gamma,\gamma')
	\le \|F_a(\gamma)-F_a(\mathbf t)\|_\infty
	+\|F_a(\mathbf t)-F_a(\mathbf t')\|_\infty
	+\|F_a(\mathbf t')-F_a(\gamma')\|_\infty,
	\]
	which proves \eqref{eq:finite-distance-support-bound}.
\end{proof}

We now define the distance coordinates on $P_\Lambda\times\widetilde Y$.
Recall from Section~\ref{subsec:parameter-manifold} that $\pi_Y \colon \widetilde Y \to Y$
is the pullback of the covering space $P_\Lambda \to P_\Lambda/\Gamma$ along the  map $\rho\colon Y \to P_\Lambda/\Gamma$. Write $\widetilde\rho:\widetilde Y\to P_\Lambda$ for the lift of $\rho$ and $\widetilde e:P_\Lambda\hookrightarrow\widetilde Y$ for
the equivariant lift of $e$. 
For $y\in\widetilde Y$, write $t_\gamma(y)$ for the barycentric
coordinate of $\widetilde\rho(y)\in P_\Lambda$ at the vertex $\gamma$.
Thus
\begin{equation}\label{eq:parameter-barycentric-coefficients}
 \widetilde\rho(y)=\sum_{\gamma\in\Gamma}t_\gamma(y)\,\gamma,\qquad
 \supp\widetilde\rho(y)=\{\gamma\in\Gamma:t_\gamma(y)>0\}.
\end{equation}
Fix $y_0\in\widetilde Y$. Since the coordinates sum to one, we can
choose $\gamma_0$ with $t_{\gamma_0}(y_0)>0$. By continuity, we may
take an evenly covered neighborhood of $\pi_Y(y_0)$ small enough that
$t_{\gamma_0}$ is positive throughout the sheet containing $y_0$.

By compactness, finitely many such neighborhoods $U_1,\ldots,U_k$
cover $Y$. Denote the chosen sheet over $U_i$ by $\widetilde U_i$.
Its translates are all the sheets over $U_i$, so
\begin{equation}\label{eq:parameter-chart-sheets}
 \pi_Y|_{\widetilde U_i}:\widetilde U_i\xrightarrow{\cong}U_i,\qquad
 \pi_Y^{-1}(U_i)=\bigsqcup_{\eta\in\Gamma}\eta\widetilde U_i.
\end{equation}
Let $\gamma_i$ be the reference vertex selected for $\widetilde U_i$ as above.
Its coefficient $t_{\gamma_i}(y)$ is positive for every $y\in\widetilde U_i$.
Since $\widetilde\rho(\eta y)=\eta\widetilde\rho(y)$, comparison of
barycentric coordinates in \eqref{eq:parameter-barycentric-coefficients} gives
\begin{equation}\label{eq:parameter-positive-coordinate}
 t_{\eta\gamma_i}(\eta y)=t_{\gamma_i}(y)>0
 \qquad \forall y\in\widetilde U_i,\ \forall  \eta\in\Gamma.
\end{equation}
Thus $\eta\gamma_i$ serves as the reference vertex on
$\eta\widetilde U_i$.

Choose closed sets $Y_i\subset U_i$ covering $Y$ and smooth functions
$w_i:Y\to[0,1]$ supported in $U_i$ with $w_i=1$ on $Y_i$. Use the
same notation for the lifts of $w_i$ to $\widetilde Y$. For $b\in B$, define
\begin{equation}\label{eq:profile}
 \begin{aligned}
 V_{i,b}(\mathbf t,y)&:=
 \begin{cases}
 w_i(y)F_{\eta\gamma_i,b}(\mathbf t),& y\in\eta\widetilde U_i,\quad\eta\in\Gamma,\\
 0,&y\notin\pi_Y^{-1}(U_i).
 \end{cases}
 \end{aligned}
\end{equation}
The sheets $\eta\widetilde U_i$ are disjoint, so $y$ determines $\eta$
in the first line. We define the map 
\begin{equation}\label{eq:mapV}
	V\coloneqq (V_{i,b})_{i,b} \colon P_\Lambda\times \widetilde Y \to \R^q,  \qquad \textup{with }  q:=k\,|B_\Gamma(1,1000\Lambda)|.
\end{equation}
Left invariance of the word metric gives
\begin{equation}\label{eq:distance-extension-covariance}
 F_{\eta a,b}(\eta\mathbf t)=F_{a,b}(\mathbf t),\qquad
 V(\eta\mathbf t,\eta y)=V(\mathbf t,y)\qquad \forall \eta\in\Gamma.
\end{equation}
Thus $V$ descends to a map $(P_\Lambda\times \widetilde Y )/\Gamma \to \R^q$, which will still denoted by $V$. For fixed $y$, the map $V_y(\mathbf t):=V(\mathbf t,y)$
is linear on each simplex.

The equivariant map $\prob\times\Id_{\widetilde Y}\colon \widetilde M \times \widetilde Y \to P_\Lambda \times \widetilde Y $ induces $ \Phi_\prob\colon (\widetilde M \times \widetilde Y)/\Gamma\longrightarrow(P_\Lambda\times\widetilde Y)/\Gamma$. We define 
\begin{equation}\label{eq:probability-comparison-map}
 \mathcal V:=V\circ\Phi_\prob \colon (\widetilde M \times \widetilde Y)/\Gamma \to \R^q. 
\end{equation}

The map $(\Id, \widetilde e)\colon  P_\Lambda \to P_\Lambda \times \widetilde Y$ descends to the embedding $\varphi\colon P_\Lambda/\Gamma\longrightarrow(P_\Lambda\times\widetilde Y)/\Gamma$. We define 
\begin{equation}\label{eq:compact-graph}
 \Sigma:=\varphi(P_\Lambda/\Gamma).
\end{equation}
Note that $ \Phi_\prob^{-1}(\Sigma)=\iota(M).$

For later constructions in 
Section~\ref{subsec:compact-domain}, we consider   $p_R >0 $ such that
\begin{equation}\label{eq:normp}
	\|v\|_\infty\le\|v\|_{p_R}\le3\|v\|_\infty,
\end{equation}  where 
$\|v\|_{p_R}\coloneqq \Big(\sum_{j=1}^q |v_j|^{p_R}\Big)^{1/p_R}$
for $v=(v_1,\ldots,v_q)\in \R^q$. To be precise, let 
\[  p_R:=\min\{2j:j\ge1,\ j\in\Z,\ q^{1/(2j)}\le3\}.\]


\begin{lemma}\label{lemma:global-distance-supports}
The map $V:(P_\Lambda\times\widetilde Y)/\Gamma\to\R^q$
has the following properties.
\begin{enumerate}[label=\textup{(\roman*)},leftmargin=*]
\item $V$ is proper. On the set $\Sigma$ from \eqref{eq:compact-graph}, we have 
\begin{equation}\label{eq:profile-support-bound}
 \|V\|_\infty\le\Lambda,\qquad \|V\|_{p_R}\le3\Lambda .
\end{equation}
\item Fix $y\in\widetilde Y$. If $\mathbf t,\mathbf t'\in P_{s_*}$ satisfy
\[
 \max\{\|V_y(\mathbf t)\|_\infty,\|V_y(\mathbf t')\|_\infty\}
 \le121\Lambda \textup{ and } 
 \|V_y(\mathbf t)-V_y(\mathbf t')\|_\infty<14R ,
\]
then $\supp\mathbf t\cup\supp\mathbf t'$ has diameter less than $\Lambda$.
In particular, these vertices span a simplex of $P_\Lambda$.
\end{enumerate}
\end{lemma}
\begin{proof}
Let us denote 
	\[
	q_Y\colon (P_\Lambda\times\widetilde Y)/\Gamma\longrightarrow Y,
	\qquad q_Y([\mathbf t,y])=\pi_Y(y).
	\]
Over the set $Y_i\subset Y$, the sheet $\widetilde U_i$ identifies $q_Y^{-1}(Y_i)$
with $P_\Lambda\times Y_i$. Since $w_i=1$ on $Y_i$, the coordinate
$V_{i,1}$ equals $F_{\gamma_i,1}$. For $T\ge0$,  the part of
$\{\|V\|_\infty\le T\}$ over $Y_i$ is a closed subset of
$F_{\gamma_i,1}^{-1}([0,T])\times Y_i$. This product is compact
by properness of $F_{\gamma_i,1}$ and compactness of $Y_i$.
The finitely many $Y_i$ cover $Y$, proving properness of $V$.

Now let $[\mathbf t,y]\in\Sigma$, that is, $y = \widetilde e (\mathbf t)$. In particular,  $\widetilde\rho(y)= \widetilde \rho (\widetilde e(\mathbf t)) = \mathbf t$. Whenever
$w_i(y)>0$ and $y\in\eta\widetilde U_i$, the reference vertex
$a=\eta\gamma_i$ belongs to $\supp\mathbf t$ by
\eqref{eq:parameter-positive-coordinate}. By Lemma \ref{lemma:finite-distance-coordinates}, 
\[ \|F_a(\mathbf t)\|_\infty
 =\sum_{\gamma\in\Gamma}t_\gamma d_\Gamma(\gamma,a)\le\Lambda ,
\]
since $\mathbf t\in P_\Lambda$. Multiplying by $w_i(y)\le1$ and
using $\|V\|_{p_R}\le3\|V\|_\infty$ gives \eqref{eq:profile-support-bound}.

For \textup{(ii)}, choose $i$ with $\pi_Y(y)\in Y_i\subset U_i$, where $\pi_Y\colon \widetilde  Y \to Y$ is the covering map. By  \eqref {eq:parameter-chart-sheets}, we have 
$y\in\eta\widetilde U_i$. Set $a=\eta\gamma_i$. Since
$w_i(y)=1$, all the coordinates of $F_a$ occur in $V_y$. Thus
\[
 F_{a,1}(\mathbf t)+s_*\le121\Lambda+s_*<1000\Lambda,\qquad
 \|F_a(\mathbf t)-F_a(\mathbf t')\|_\infty<14R .
\]
By \eqref{eq:comparison-rips-scale} and  \eqref{eq:finite-distance-support-bound}, the distance between
a vertex of $\supp\mathbf t$ and a vertex of $\supp\mathbf t'$ is
less than $2s_*+14R<\Lambda$, since $s_*<R$ and $\Lambda=100R$. It follows that 
$\supp\mathbf t\cup\supp\mathbf t'$ has diameter less than $\Lambda$.
\end{proof}

\begin{corollary}\label{cor:distance-pullback}
The map $\mathcal V:(\widetilde M\times\widetilde Y)/\Gamma\to\R^q$
is smooth and proper. There is a constant $K_0>0$, independent of
$R$, $q$, and $N$, such that
\begin{equation}\label{eq:profile-derivative}
 \begin{aligned}
 & \|d_{\widetilde M}\mathcal V\|_{g,\infty}
 \coloneqq \max_{1\le j\le q}\|d_{\widetilde M}\mathcal V_j\|_{g,\infty}
 \le K_0 ,\\
 & \|d_{\widetilde M}\|\mathcal V\|_{p_R}\|_g
 \le3K_0.
 \end{aligned}
\end{equation}
Here $\|d_{\widetilde M}\mathcal V_j\|_{g,\infty}$ is the supremum norm of the differential form $d_{\widetilde M}\mathcal V_j$ with respect to the metric $g$ on $\widetilde M$.  
\end{corollary}
\begin{proof}
Properness of $\mathcal V=V\circ\Phi_\prob$ follows from the properness of $ \Phi_\prob\colon (\widetilde M \times \widetilde Y)/\Gamma\longrightarrow(P_\Lambda\times\widetilde Y)/\Gamma$ and  
Lemma~\ref{lemma:global-distance-supports}.

Each function $\gamma\mapsto d_\Gamma(\gamma,ab)-|b|$ is $1$-Lipschitz for the word metric. Its linear extension consequently has a uniformly bounded differential on every simplex of $P_{s_*}$, independently of $a$ and $b$. The fixed smooth equivariant map $\prob\colon \widetilde M \to P_{s_\ast}$ has uniformly bounded differential because $M$ is compact. Since $0\le w_i\le1$ and $w_i$ is constant along the fibers, the chain rule gives a constant $K_0$, independent of $R$ and $q$, such that
\[
\max_j\|d_{\widetilde M}\mathcal V_j\|_{g,\infty}\le K_0.
\]
The bound for $d_{\widetilde M}\|\mathcal V\|_{p_R}$ follows from the choice of $p_R$ such that $\|v\|_{p_R}\leq 3\|v\|_\infty$ for all $v\in \R^q$. 

\end{proof}

\subsection{Realizing the Thom class on $Y\times \R^q$}\label{subsec:compact-domain}
In this subsection, we construct an open pair $(\mathcal D,A_R)$
in $Y\times\R^q$ and a relative cohomology class whose pullback
recovers the Thom class $\tau$ from
Section~\ref{subsec:parameter-manifold}.

Let $V\colon (P_\Lambda\times \widetilde Y )/\Gamma \to \R^q$ be the map from Lemma \ref{lemma:global-distance-supports}.  For each $ (\bar y,v)\in Y\times\R^q$,  consider the distance $d_V(\bar y,v)$ from $v$ to the subset $V_y(P_{s_*})\subset\R^q$, where $\pi_Y(y)=\bar y$. More precisely, we define
\begin{equation}\label{eq:distance-to-coordinate-image}
 d_V(\bar y,v):=\inf_{\mathbf t\in P_{s_*}}
       \|v-V_y(\mathbf t)\|_\infty
\end{equation}
for each $ (\bar y,v)\in Y\times\R^q$.
Equivariance $V_{\gamma y}(\gamma\mathbf t)=V_y(\mathbf t)$ shows that $d_V(\bar y,v)$ is  independent of the lift $y$. It is clear that 
$d_V$ is continuous on $Y\times \R^q$. 

\begin{definition}\label{def:coordinate-neighborhood}
We define the following open subsets of $Y\times\R^q$: 
\begin{equation}\label{eq:compact-coordinate-domain}
 \begin{aligned}
 \mathcal D&:=\{(\bar y,v)\in Y\times\R^q:
          \|v\|_\infty<120\Lambda,\ d_V(\bar y,v)<R\},\\
 A_R&:=\{(\bar y,v)\in\mathcal D:\|v\|_\infty>20\Lambda\}.
 \end{aligned}
\end{equation}
\end{definition}

\begin{lemma}\label{lemma:coordinate-return-map}
There is a continuous map
\begin{equation}\label{eq:compact-domain-map}
 \psi \colon \mathcal D\to (P_\Lambda\times\widetilde Y)/\Gamma
\end{equation}
with relatively compact image such that  $ q_Y\circ  \psi(\bar y,v)=\bar y$ and 
\begin{equation}\label{eq:compact-domain-coordinate-error}
 \|V\psi(\bar y,v)-v\|_\infty<2R.
\end{equation}
Here $q_Y$ is the projection map $(P_\Lambda\times\widetilde Y)/\Gamma \to Y$.
\end{lemma}
\begin{proof}
The goal is to construct a continuous map
\[
\psi:\mathcal D\longrightarrow(P_\Lambda\times\widetilde Y)/\Gamma
\]
such that, if $\psi(\bar y,v)=[\mathbf t,y]$, then 
\[
\pi_Y(y)=\bar y,
\qquad
\|V_y(\mathbf t)-v\|_\infty<2R.
\]
The definition of $\mathcal D$ already guarantees  such a 
choice for each individual $(\bar y, v)$ by choosing   $\mathbf t\in P_{s_*}$. The task is to make
the choices continuous in $(\bar y,v)$, by allowing $\mathbf t$ to lie in $P_\Lambda$.

By properness of $V$, the set
\begin{equation}\label{eq:compact-return-centres}
 \{[\mathbf t,y]\in(P_{s_*}\times\widetilde Y)/\Gamma:
                  \|V_y(\mathbf t)\|_\infty\le121\Lambda\}
\end{equation}
is compact. Fix a point $[\mathbf t_0,y_0]$ in this set and put
$\bar y_0:=\pi_Y(y_0)$. Choose an evenly covered neighborhood
$\Omega_0$ of $\bar y_0$ and the local section 
\begin{equation}\label{eq:compact-return-local-section}
 s_0\colon \Omega_0\longrightarrow\widetilde Y,\qquad \textup{ with }
 \pi_Y\circ s_0=\Id_{\Omega_0},\qquad s_0(\bar y_0)=y_0.
\end{equation}
This section gives the  identification
\begin{equation}\label{eq:compact-return-product-chart}
 \begin{gathered}
 P_{s_*}\times\Omega_0\xrightarrow{\cong}
                  (P_{s_*}\times\pi_Y^{-1}(\Omega_0))/\Gamma,\\
 (\mathbf t,\bar y)\longmapsto[\mathbf t,s_0(\bar y)].
 \end{gathered}
\end{equation}
The difference
$V_{s_0(\bar y)}(\mathbf t)-V_{s_0(\bar y)}(\mathbf t_0)$ is
continuous in $(\mathbf t,\bar y)$ and vanishes at
$(\mathbf t_0,\bar y_0)$. We may therefore shrink $\Omega_0$ and
choose an open neighborhood $\mathcal W_0\subset P_{s_*}$ of
$\mathbf t_0$ such that
\begin{equation}\label{eq:compact-return-product-estimate}
 \|V_{s_0(\bar y)}(\mathbf u)-V_{s_0(\bar y)}(\mathbf t_0)\|_\infty<R/2, 
 \qquad \forall (\mathbf t,\bar y)\in\mathcal W_0\times\Omega_0.
\end{equation}

The images of these product neighborhoods cover the compact set from 
\eqref{eq:compact-return-centres}. Compactness gives a finite
subcover, which we index by $j=1,\ldots,L$. Thus we obtain open
sets $\mathcal W_j\subset P_{s_*}$ and $\Omega_j\subset Y$, with  a  map  $s_j\colon \Omega_j\to \widetilde Y$ such that $
\pi_Y\circ s_j=\Id_{\Omega_j}$, and a chosen point $\mathbf t_j\in\mathcal W_j$, 
and the estimate \eqref{eq:compact-return-product-estimate} holds
with the index $0$ replaced by $j$, for $ 1\le j\le L$.

To express the above discussion for any point
$[\mathbf t,y]$ in the set from \eqref{eq:compact-return-centres},
choose a product neighborhood containing it. Then
$\bar y:=\pi_Y(y)\in\Omega_j$, and the unique $\eta\in\Gamma$
with $y=\eta s_j(\bar y)$ satisfies
$\eta^{-1}\mathbf t\in\mathcal W_j$. Equivariance gives
\[
 V_y(\mathbf t)=V_{s_j(\bar y)}(\eta^{-1}\mathbf t).
\]
Applying \eqref{eq:compact-return-product-estimate} in this chart
therefore yields
\begin{equation}\label{eq:compact-return-local-approximation}
 \bar y\in\Omega_j,\qquad
 \|V_y(\mathbf t)-V_{s_j(\bar y)}(\mathbf t_j)\|_\infty<R/2.
\end{equation}
Roughly speaking, we should view $\mathbf t_j$ as an approximation of  $\eta^{-1}\mathbf t$.

Define
\begin{equation}\label{eq:compact-return-open-cover}
 \mathcal D_j:=\{(\bar y,v)\in\mathcal D:\bar y\in\Omega_j,
              \ \|v-V_{s_j(\bar y)}(\mathbf t_j)\|_\infty<2R\}.
\end{equation}
Given $(\bar y,v)\in\mathcal D$, choose $\mathbf t\in P_{s_*}$
with $\|v-V_y(\mathbf t)\|_\infty<R$. Since
\[
 \|V_y(\mathbf t)\|_\infty<\|v\|_\infty +R < 121\Lambda,
\]
we can apply \eqref{eq:compact-return-local-approximation}. The
triangle inequality then gives
\[
 \|v-V_{s_j(\bar y)}(\mathbf t_j)\|_\infty<R+R/2<2R.
\]
Thus the open sets $\mathcal D_j$ cover $\mathcal D$. Choose a
smooth partition of unity subordinate to this cover,
\begin{equation}\label{eq:compact-return-weights}
 \chi_j:\mathcal D\longrightarrow[0,1],\qquad
 \supp\chi_j\subset\mathcal D_j,\qquad
 \sum_{j=1}^{L}\chi_j=1.
\end{equation}

For each $j$, define the locally constant equivariant map $\beta_j:\pi_Y^{-1}(\Omega_j)\longrightarrow P_{s_*}$ by 
\begin{equation}\label{eq:transported-local-probability}
 \beta_j(\eta s_j(\bar y)):=\eta\mathbf t_j,
\end{equation}
for all $\bar y\in\Omega_j$ and $\eta\in\Gamma$.
This is well defined because every $y\in\pi_Y^{-1}(\Omega_j)$
has a unique expression $y=\eta s_j(\pi_Y(y))$.
Fix $(\bar y,v)\in\mathcal D$ and a lift $y$ of $\bar y$.
For every $j$ with $\bar y\in\Omega_j$, we have
\begin{equation}\label{eq:equivariant-choice}
	[\mathbf t_j,s_j(\bar y)]=[\beta_j(y),y] \textup{ and } 
	V_y(\beta_j(y))=V_{s_j(\bar y)}(\mathbf t_j).
\end{equation}
Whenever $\chi_j(\bar y,v)>0$, it follows from \eqref{eq:compact-return-open-cover} that 
\begin{equation}\label{eq:compact-return-approximation}
 \begin{gathered}
 \|v-V_y(\beta_j(y))\|_\infty<2R,\\
 \|V_y(\beta_j(y))\|_\infty<\|v\|_\infty+2R<121\Lambda.
 \end{gathered}
\end{equation}
If we also have $\chi_k(\bar y,v)>0$ for some $k$, then 
\begin{equation}\label{eq:compact-return-pairwise-distance}
\begin{aligned}
	\|V_y(\beta_j(y))-V_y(\beta_k(y))\|_\infty
	&\le
	\|V_y(\beta_j(y))-v\|_\infty
	+\|v-V_y(\beta_k(y))\|_\infty\\
	&<2R+2R=4R.
\end{aligned}
\end{equation} 
Lemma~\ref{lemma:global-distance-supports}\textup{(ii)} therefore
bounds the distance between any two vertices in the supports of
$\beta_j(y)$ and $\beta_k(y)$ by $\Lambda$. These vertices
span a single simplex of
$P_\Lambda$, in which we can take their convex combination.

For each $(\bar y,v)\in\mathcal D \subset Y\times \R^q$, we define
\begin{equation}\label{eq:interpolated-probability}
 \mathbf t(\bar y, v):=\sum_{j}
                   \chi_j(\bar y, v)\beta_j(y) \textup{ and  }
 \psi(\bar y, v)\coloneqq [\mathbf t(\bar y, v),y] \in (P_\Lambda\times \widetilde Y)/\Gamma 
\end{equation}
where $y \in \widetilde Y$ is a lift of $\bar y$. Note that, $\psi(\bar y, v)$ is independent of the lift $y$ of $\bar y$, since choosing another lift $\gamma y$ of $\bar y$
replaces every $\beta_j(y)$ by $\gamma\beta_j(y)$ and we have \eqref{eq:equivariant-choice}. 

Since $V_y$ is linear on each simplex, we have
\[
 \begin{aligned}
 \|V\psi(\bar y, v)-v\|_\infty
 \le\sum_{j}
        \chi_j(\bar y, v)\|V_y(\beta_j(y))-v\|_\infty <2R.
 \end{aligned}
\]
This proves \eqref{eq:compact-domain-coordinate-error}.

To show that $\psi$ has relative compact image, observe that 
$\|V\psi(\bar y, v)\|_\infty<\|v\|_\infty +2R<121\Lambda$, since by assumption $\|v\|_\infty <120\Lambda $. It follows that  the image of
$\psi$ lies in the compact set
$V^{-1}(\{w\in\R^q:\|w\|_\infty\le121\Lambda\})$.
It is therefore relatively compact.

\end{proof}

Consider the space $\Sigma$ defined in \eqref{eq:compact-graph}. We now pull back the Thom class of  $\Sigma$  in $(P_\Lambda\times\widetilde Y)/\Gamma$. A small tubular neighborhood
of $\Sigma$ can be naturally identified with the bundle  $e^*TY$, where $e\colon P_\Lambda/\Gamma \to Y$ is the inclusion map from \eqref{eq:inclusion-map}. Denote the Thom class of this bundle by 
\begin{equation}\label{eq:section-thom}
 \Theta_\Sigma\in H^N\bigl((P_\Lambda\times\widetilde Y)/\Gamma,
             ((P_\Lambda\times\widetilde Y)/\Gamma)\setminus\Sigma;\R\bigr).
\end{equation}
Since $\widetilde f=\widetilde e\circ\prob$, this bundle  pulls back
under $\Phi_\prob$ to the normal bundle of $M$ in $(\widetilde M \times \widetilde Y)/\Gamma$. Thus
\begin{equation}\label{eq:graph-diagonal-class}
 \Phi_\prob^*(\Theta_\Sigma)=\tau.
\end{equation}
where $\tau$ is the Thom class of  $M$ in $(\widetilde M \times \widetilde Y)/\Gamma$.

By compactness of $\Sigma$ and \eqref{eq:profile-support-bound},
choose a compact neighborhood $K_R$ of $\Sigma$ such that 
\begin{equation}\label{eq:compact-class-neighborhood}
 \Sigma\subset\operatorname{int}K_R\subset K_R
 \subset\{[\mathbf t,y]:\|V_y(\mathbf t)\|_\infty<8\Lambda\}.
\end{equation}
We use the same notation for the image of $\Theta_\Sigma$ in
\begin{equation}\label{eq:compact-class-support-pair}
 H^N\bigl((P_\Lambda\times\widetilde Y)/\Gamma,
             ((P_\Lambda\times\widetilde Y)/\Gamma)\setminus K_R;\R\bigr).
\end{equation}
For $(\bar y,v)\in A_R$, the estimate
\eqref{eq:compact-domain-coordinate-error} gives
$\|V\psi(\bar y,v)\|_\infty>20\Lambda-2R>8\Lambda$.
Hence $\psi(A_R)$ is disjoint from $K_R$, and we can define
\begin{equation}\label{eq:compact-domain-class}
 \mathcal U_{\mathcal D}:=\psi^*\Theta_\Sigma
                  \in H^N(\mathcal D,A_R;\R).
\end{equation}

To compare $\mathcal U_{\mathcal D}$ with $\tau$, choose a regular
value $100\Lambda<T_0<101\Lambda$ of $\|\mathcal V\|_{p_R}$ and set
\begin{equation}\label{eq:compact-source-domain}
	\mathcal N_0:=
	\{z\in(\widetilde M\times\widetilde Y)/\Gamma:
	\|\mathcal V(z)\|_{p_R}\le T_0\},
\end{equation}
which  is a compact smooth manifold with boundary.
Moreover, \eqref{eq:compact-class-neighborhood} and
\eqref{eq:normp} give
\[
\|\mathcal V(z)\|_{p_R}<24\Lambda
\qquad\text{for }z\in\Phi_\prob^{-1}(K_R).
\]
Thus $\Phi_\prob^{-1}(K_R)\subset\operatorname{int}\mathcal N_0$,
and pullback of $\Theta_\Sigma$ by $\Phi_\prob$ defines 
\begin{equation}\label{eq:relative-thom-on-source}
	\tau_{\mathcal N_0}\coloneqq 
	(\Phi_\prob|_{\mathcal N_0})^*\Theta_\Sigma
	\in H^N(\mathcal N_0,\partial\mathcal N_0;\R).
\end{equation}
By \eqref{eq:graph-diagonal-class}, $\tau_{\mathcal N_0}$ coincides with  $\tau$ in
$H_c^N((\widetilde M\times\widetilde Y)/\Gamma;\R)$.

\begin{lemma}\label{lemma:coordinate-thom-pullback}
	The map 
\begin{equation}\label{eq:compact-source-map}
	F_0:(\mathcal N_0,\partial\mathcal N_0)
\longrightarrow(\mathcal D,A_R), \qquad
 F_0([x,y]):=(\pi_Y(y),\mathcal V([x,y])),
\end{equation}
  	satisfies 
	\begin{equation}\label{eq:compact-relative-characteristic}
		F_0^*\mathcal U_{\mathcal D}=\tau_{\mathcal N_0}.
	\end{equation}
	Here $p_Y$ and $\mathcal V$ are the maps defined in
	\eqref{eq:diagonal-projections} and
	\eqref{eq:probability-comparison-map}.
\end{lemma}

\begin{proof}
We construct a homotopy from $\Phi_\prob|_{\mathcal N_0}$ to
$\psi\circ F_0$ that sends $\partial\mathcal N_0$ into the
complement of $K_R$ throughout, where $\psi \colon \mathcal D\to (P_\Lambda\times\widetilde Y)/\Gamma$ is the map from Lemma \ref{lemma:coordinate-return-map}. The equality \eqref{eq:compact-relative-characteristic} will then follow from homotopy invariance.

First we show the map $F_0$ is well-defined. 
Choose $(x,y)\in\widetilde M\times\widetilde Y$ with
$[x,y]\in\mathcal N_0$, and set $\bar y=\pi_Y(y)$.
Since $\prob(x)\in P_{s_*}$ and
$\mathcal V([x,y])=V_y(\prob(x))$, the definition
\eqref{eq:distance-to-coordinate-image} gives
\[
 d_V(\bar y,\mathcal V([x,y]))=0.
\]
Also, by \eqref{eq:compact-source-domain},
\[
 \|\mathcal V([x,y])\|_\infty
 \le\|\mathcal V([x,y])\|_{p_R}\le T_0<101\Lambda.
\]
Thus $F_0([x,y])\in\mathcal D$. If
$\|\mathcal V([x,y])\|_{p_R}>90\Lambda$, then
\eqref{eq:normp} gives
\[
 \|\mathcal V([x,y])\|_\infty
 \ge\tfrac13\|\mathcal V([x,y])\|_{p_R}>30\Lambda.
\]
Hence $F_0$ sends this neighborhood of $\partial\mathcal N_0$
into $A_R$.

By applying \eqref{eq:compact-return-approximation} and \eqref{eq:compact-return-pairwise-distance} to the point 
$F_0([x,y])=(\bar y,\mathcal V([x,y]))$,  
Lemma~\ref{lemma:global-distance-supports}\textup{(ii)} shows that 
$\prob(x)$ and all $\beta_j(y)$, for which
$\chi_j(F_0([x,y]))>0$, lie in a  single
simplex of $P_\Lambda$.

Recall that $\psi(F_0[x, y]) = \mathbf t(\bar y,\mathcal V([x,y]))$ in
\eqref{eq:interpolated-probability} is a convex combination of the points
$\beta_j(y)$ with $\chi_j(F_0([x,y]))>0$. A linear combination defines a homotopy of maps
\begin{equation}\label{eq:relative-pairing-homotopy}
 \Psi_s:\mathcal N_0\longrightarrow
              (P_\Lambda\times\widetilde Y)/\Gamma,  \qquad 0\le s\le1,
\end{equation}
by 
\[\Psi_s([x,y])\coloneqq 
[(1-s)\prob(x)+s\psi(F_0[x, y]),\, y ] \]
such that $
\Psi_0=\Phi_\prob|_{\mathcal N_0}$ and $
\Psi_1=\psi\circ F_0$.

Since $V_y$ is linear on each simplex of $P_\Lambda$, we have 
\[
 V\Psi_s([x,y])=(1-s)\mathcal V([x,y])+sV\psi(F_0([x,y])).
\]
Equation~\eqref{eq:compact-domain-coordinate-error} therefore gives
\begin{equation}\label{eq:relative-pairing-collar}
 \|V\Psi_s([x,y])-\mathcal V([x,y])\|_\infty<2R,\\
\end{equation}
which implies that 
\[  \|V\Psi_s([x,y])\|_\infty> \|\mathcal V([x,y])\|_\infty - 2R > 30\Lambda-2R>8\Lambda
\quad\text{if }\|\mathcal V([x,y])\|_{p_R}>90\Lambda. \]
Combined with \eqref{eq:compact-class-neighborhood}, this 
shows that $\Psi_s([x,y])\notin K_R$ for all points  $[x, y]$ in the neighborhood $ \{ [x, y]\in \mathcal N_0 : \|\mathcal V([x,y])\|_{p_R}>90\}$ of 
$\partial\mathcal N_0$ for every $s\in[0,1]$. Thus
\eqref{eq:relative-pairing-homotopy} is a homotopy of maps of pairs
\[
 (\mathcal N_0,\partial\mathcal N_0)\longrightarrow
 \bigl((P_\Lambda\times\widetilde Y)/\Gamma,
       ((P_\Lambda\times\widetilde Y)/\Gamma)\setminus K_R\bigr).
\]
By \eqref{eq:compact-domain-class},
\eqref{eq:relative-thom-on-source} and homotopy invariance, we have 
\[
 F_0^*\mathcal U_{\mathcal D}
 =F_0^*\psi^*\Theta_\Sigma
 =(\Phi_\prob|_{\mathcal N_0})^*\Theta_\Sigma
 =\tau_{\mathcal N_0}.
 \qedhere
\]

\end{proof}

\subsection{Bounded maps and the relative class }
\label{subsec:deformation-coordinate-data}
\label{subsec:bundle-coordinate-cutoff}
To prepare for the metric deformation step in Section \ref{sec:weighted-deformation}, we replace $\mathcal V$ by a bounded smooth map without changing
its values on $\mathcal N_0$. The conclusion of
Lemma~\ref{lemma:coordinate-thom-pullback} is then preserved under
small perturbations.

\begin{proposition}\label{prop:top-controlled}\label{prop:compact-pairing}
\label{prop:coordinate-perturbation} With the same notation as in Lemma \ref{lemma:coordinate-thom-pullback}, 
there is a compactly supported smooth map
\[ G=(G_1,\ldots,G_q)\colon 
(\widetilde M\times\widetilde Y)/\Gamma\to\R^q \] such that
\begin{equation}\label{eq:bundle-coordinates-on-source}
 G|_{\mathcal N_0}=\mathcal V|_{\mathcal N_0},
\end{equation}
and
\begin{equation}\label{eq:bundle-coordinate-derivative}
 \max_{1\le i\le q}\|d_{\widetilde M}G_i\|_{g,\infty}\le J_*,
\end{equation}
where $J_*>0$ is independent of $R,q$, and $N$.

For every smooth map
$\widehat G:(\widetilde M\times\widetilde Y)/\Gamma\to\R^q$
satisfying $ \|\widehat G-G\|_\infty\le R/4,$
the maps
\begin{equation}\label{eq:coordinate-perturbation-homotopy}
 F_s([x,y])\colon 
 \bigl(\pi_Y(y),(1-s)G([x,y])+s\widehat G([x,y])\bigr),
 \qquad 0\le s\le1,
\end{equation}
form a homotopy of maps of pairs
$(\mathcal N_0,\partial\mathcal N_0)\to(\mathcal D,A_R)$ and satisfy
\begin{equation}\label{eq:coordinate-perturbation-class}
 F_s^*\mathcal U_{\mathcal D}=\tau_{\mathcal N_0}
       \quad\text{in }H^N(\mathcal N_0,\partial\mathcal N_0;\R).
\end{equation}
Here $\|\widehat G-G\|_\infty$ is the uniform maximum norm.
All these $F_s$  have image in one compact subset of
$\mathcal D$ and send one fixed neighborhood of
$\partial\mathcal N_0$ into $A_R$, independently of $\widehat G$.
\end{proposition}
\begin{proof}
Choose a smooth cutoff function $\chi:[0,\infty)\to[0,1]$ such that  $\chi \equiv 1$
on $[0,1]$ and $\chi \equiv 0$ on $[2,\infty)$, and set
\begin{equation}\label{eq:bundle-bounded-coordinates}
 G([x,y]):=
 \chi\!\left(\frac{\|\mathcal V([x,y])\|_{p_R}}{110\Lambda}\right)
                  \mathcal V([x,y]).
\end{equation}
Properness of $\mathcal V$ together with the cutoff function $\chi$  shows that $G$ has compact support. And $T_0<101\Lambda$ implies that 
$G=\mathcal V$ on $\mathcal N_0$. By
\eqref{eq:profile-derivative} and the product rule, we have 
\[
 \max_i\|d_{\widetilde M}G_i\|_{g,\infty}
 \le(1+6\|\chi'\|_\infty)K_0=:J_*.
\]

Write $F_s([x,y])=(\bar y,v)$, where $\bar y=\pi_Y(y)$.
Since $G=\mathcal V$ on $\mathcal N_0$, we have
\begin{equation}\label{eq:bundle-pullback-displacement}
 \|v-\mathcal V([x,y])\|_\infty\le R/4.
\end{equation}
Using \eqref{eq:normp} and
$\mathcal V([x,y])=V_y(\prob(x))$, it follows that
\begin{equation}\label{eq:bundle-pullback-image}
 \|v\|_{p_R}\le T_0+3R/4,
 \qquad d_V(\bar y,v)\le R/4.
\end{equation}
Thus all $F_s$ have image in the compact set
\begin{equation}\label{eq:bundle-compact-target}
 \{(\bar y,v)\in Y\times\R^q:
       \|v\|_{p_R}\le T_0+R,\quad d_V(\bar y,v)\le R/4\}
       \subset\mathcal D.
\end{equation}
On the fixed neighborhood
\begin{equation}\label{eq:bundle-common-collar}
 \mathcal N_{\mathrm{col}} \coloneqq  \{[x,y]\in\mathcal N_0:
                  \|\mathcal V([x,y])\|_{p_R}>90\Lambda\}
\end{equation}
of $\partial\mathcal N_0$, the norm comparison
\eqref{eq:normp} gives
\begin{equation}\label{eq:bundle-collar-image}
 \|v\|_\infty>30\Lambda-R/4>25\Lambda.
\end{equation}
By Definition \ref{def:coordinate-neighborhood}, the image of this neighborhood therefore lies in
\begin{equation}\label{eq:bundle-trivialization-region}
 \{(\bar y,v)\in\mathcal D:\|v\|_\infty\ge25\Lambda\}
       \subset A_R.
\end{equation}
Finally, $F_0$ is the map in
Lemma~\ref{lemma:coordinate-thom-pullback}, so
\eqref{eq:coordinate-perturbation-class} follows from homotopy
invariance of cohomology classes.
\end{proof}

\subsection{Groups with torsion}
\label{subsec:torsion}

When $\Gamma$ has torsion, we must modify the parameter manifold $Y$
and the associated Thom class. In this subsection, we use a space
obtained by gluing ordered simplices, with a free $\Gamma$-action,
together with rational averaging to extend the parameter and relative-class
constructions to groups with torsion, preserving the characteristic
pairing identities and the perturbation estimates.

Recall that, in the torsion-free case, the class $\Theta_\Sigma$
in \eqref{eq:section-thom} is the Thom class of $\Sigma$ in
$(P_\Lambda\times\widetilde Y)/\Gamma$. Here $\Sigma$, defined
in \eqref{eq:compact-graph}, is the image of the map
$\varphi\colon P_\Lambda/\Gamma\longrightarrow
(P_\Lambda\times\widetilde Y)/\Gamma$.
When $\Gamma$ has torsion, however, points of $P_\Lambda$ may have
nontrivial stabilizers, in which case no equivariant map from
$P_\Lambda$ to the free $\Gamma$-space $\widetilde Y$ can exist.
To address this obstruction, we introduce the following variant of
$P_\Lambda$ with a free $\Gamma$-action.

\begin{definition}\label{def:ordered-rips-complex}
Let $O_\Lambda$ be the space obtained from all ordered simplices
\begin{equation}\label{eq:torsion-ordered-complex}
 (\gamma_0,\ldots,\gamma_k),\qquad
 \gamma_i\in\Gamma,\quad
 \gamma_i\ne\gamma_h\ (i\ne h),\quad
 \operatorname{diam}\{\gamma_0,\ldots,\gamma_k\}\le\Lambda
\end{equation}
by gluing faces with the same ordered list of vertices.
Different orderings give
distinct simplices. Left multiplication on the vertices induces
a free $\Gamma$-action on $O_\Lambda$.
Forgetting the ordering defines a $\Gamma$-equivariant map,
written in barycentric coordinates as
\begin{equation}\label{eq:torsion-forget-order}
 \pi\colon O_\Lambda\longrightarrow P_\Lambda,\qquad
 \pi((\gamma_0,\ldots,\gamma_k);t_0,\ldots,t_k)
       =\sum_{i=0}^k t_i\gamma_i.
\end{equation}
\end{definition}

Repeating the construction in Section~\ref{subsec:parameter-manifold}
with $O_\Lambda/\Gamma$ in place of $P_\Lambda/\Gamma$ gives a closed,
oriented, stably parallelizable manifold $Y^N$
(cf.~\eqref{eq:parameter-double}), for $N$ sufficiently large,
together with an inclusion and a retraction
\begin{equation}\label{eq:torsion-parameter-data}
	e\colon O_\Lambda/\Gamma\hookrightarrow Y,\qquad
	\rho\colon Y\longrightarrow O_\Lambda/\Gamma.
\end{equation}
Let $\widetilde Y\to Y$ be the pullback of the $\Gamma$-covering
$O_\Lambda\to O_\Lambda/\Gamma$ along $\rho$, and let
$\widetilde\rho\colon\widetilde Y\to O_\Lambda$ be the induced
$\Gamma$-equivariant map covering $\rho$. Composing with the map
$\pi$ from \eqref{eq:torsion-forget-order} gives
\begin{equation}\label{eq:new-rho-map}
	\pi\circ\widetilde\rho\colon
	\widetilde Y\longrightarrow O_\Lambda\longrightarrow P_\Lambda.
\end{equation}
The equivariant maps from Section~\ref{subsec:probability},
\begin{equation}\label{eq:torsion-source-rips-maps}
	\prob_0,\prob\colon\widetilde M\longrightarrow P_{s_*}\subset P_\Lambda,
\end{equation}
remain unchanged.

Replacing $\widetilde\rho$ in 
Section~\ref{subsec:distance-coordinates} by the above new map $\pi\circ\widetilde\rho$ in \eqref{eq:new-rho-map} yields a map
\[
V\colon(P_\Lambda\times\widetilde Y)/\Gamma\longrightarrow\R^q.
\]
Define
\begin{equation}\label{eq:torsion-comparison-maps}
	\begin{gathered}
		\Phi_\prob\colon(\widetilde M\times\widetilde Y)/\Gamma
		\longrightarrow(P_\Lambda\times\widetilde Y)/\Gamma,
		\qquad [x,y]\longmapsto[\prob(x),y],\\
		\mathcal V\colon(\widetilde M\times\widetilde Y)/\Gamma
		\longrightarrow\R^q,\qquad
		\mathcal V=V\circ\Phi_\prob.
	\end{gathered}
\end{equation}

For simplicity, assume that $N=\dim Y$ is even. This is always
possible by choosing the Euclidean embedding dimension in the
construction \eqref{eq:parameter-double} to be sufficiently large
and even.
Let $u_O\colon O_\Lambda/\Gamma\to B\Gamma$ be the classifying map for  the
$\Gamma$-covering $O_\Lambda\to O_\Lambda/\Gamma$, and write
$p:=p_Y\colon(\widetilde M\times\widetilde Y)/\Gamma\to Y$.
Integration along the fibers of $p$ defines
\begin{equation}\label{eq:torsion-fiber-integration}
 p_!:H_c^r((\widetilde M\times\widetilde Y)/\Gamma;\Q)
       \longrightarrow H^{r-n}(Y;\Q).
\end{equation}
 We have the
following analogue of Proposition~\ref{prop:top-duality}.
\begin{proposition}\label{prop:torsion-pairing}
\label{prop:torsion-compact-transfer}
Let $M^n$ be a closed connected oriented manifold. Set $\Gamma=\pi_1(M)$, and let
$u:M\to B\Gamma$.
There are a compact subcomplex $K_{\mathrm{supp}}$ of
$(P_\Lambda\times\widetilde Y)/\Gamma$ and a class
\begin{equation}\label{eq:torsion-transferred-class}
 \Theta_\Gamma\in H^N\bigl((P_\Lambda\times\widetilde Y)/\Gamma,
       ((P_\Lambda\times\widetilde Y)/\Gamma)\setminus K_{\mathrm{supp}};\Q\bigr)
\end{equation}
such that
\begin{equation}\label{eq:torsion-support-estimates}
 \|V\|_\infty\le2\Lambda,\qquad
 \|V\|_{p_R}\le6\Lambda\qquad\text{on }K_{\mathrm{supp}}
\end{equation}
and the pullback class
\begin{equation}\label{eq:torsion-source-class}
 \tau_\Gamma:=\Phi_\prob^*\Theta_\Gamma
       \in H_c^N((\widetilde M\times\widetilde Y)/\Gamma;\Q)
\end{equation}
satisfies
\begin{equation}\label{eq:torsion-fiber-identity}
 \begin{gathered}
 (u_O\circ\rho)_*\!\left(
 p_!\bigl(\Ahat_j(TM)\cup\tau_\Gamma\bigr)\cap[Y]
 \right)
 =u_*\bigl(\Ahat_j(TM)\cap[M]\bigr)
 \quad\text{in }H_{n-4j}(B\Gamma;\Q)
 \end{gathered}
\end{equation}
for every $j$ with $0\le4j\le n$. Here $\Ahat_j(TM)$ on the left
is pulled back along $p_M\colon(\widetilde M\times\widetilde Y)/\Gamma\to M$,
and $\rho$ is the retraction in \eqref{eq:torsion-parameter-data}.
In particular, if
$p_!(\Ahat_j(TM)\cup\tau_\Gamma)=0$, then
$u_*(\Ahat_j(TM)\cap[M])=0$.
\end{proposition}
\begin{proof}
Let $\widetilde e$ be the lift of the inclusion $e\colon O_\Lambda/\Gamma\hookrightarrow Y$:
\begin{equation}\label{eq:torsion-lifted-inclusion}
 \widetilde e:O_\Lambda\longrightarrow\widetilde Y,\qquad
 \widetilde\rho\circ\widetilde e=\Id.
\end{equation}
The normal bundle of
\begin{equation}\label{eq:torsion-ordered-section}
 \Sigma_O:=\{[z,\widetilde e(z)]:z\in O_\Lambda\} \subset (O_\Lambda\times\widetilde Y)/\Gamma
\end{equation}
is naturally isomorphic to $e^*TY$.
Let $\Theta_O$ be its Thom class.

Consider the averaging map between the cellular chain complexes:
\begin{equation}\label{eq:torsion-chain-average}
 \begin{gathered}
 s_\#\colon C_*(P_\Lambda;\Q)\longrightarrow C_*(O_\Lambda;\Q),\\
 s_\#[\gamma_0,\ldots,\gamma_k]
 =\frac1{(k+1)!}\sum_{\sigma\in S_{k+1}}\sgn(\sigma)
       (\gamma_{\sigma(0)},\ldots,\gamma_{\sigma(k)}).
 \end{gathered}
\end{equation}
This equivariant chain map satisfies $\pi_\#s_\#=\Id$. Choose a sufficiently fine triangulation of $Y$ as in
\eqref{eq:parameter-chart-sheets}, and equip $\widetilde Y$ with the lifted triangulation. The map $s_\#$ induces the following chain map on the cellular chain complexes of product cellular spaces:
\begin{equation}\label{eq:torsion-product-average}
 \begin{gathered}
 S_\#:C_*((P_\Lambda\times\widetilde Y)/\Gamma;\Q)
       \longrightarrow C_*((O_\Lambda\times\widetilde Y)/\Gamma;\Q),\\
 S_\#[\sigma\times \xi]=[s_\#\sigma\times\xi].
 \end{gathered}
\end{equation}
where $\xi$ is some cell in the given triangulation of $\widetilde Y$. 
Let $K_{\mathrm{supp}}$ be the
union of closed product cells that intersect nonemptily with $(\pi\times\Id)(\Sigma_O) \subset (P_\Lambda \times \widetilde Y)/\Gamma$.
The map $S_\#$ preserves vertex sets and  cells in $\widetilde Y$, so its dual map $S^\ast$ on the relative cochain complex 
defines the required relative class
\begin{equation}\label{eq:torsion-class-transfer}
 \Theta_\Gamma:=S^*\Theta_O.
\end{equation}
Since $S_\#$ acts as the identity map on cells in $\widetilde Y$, $S^*$ commutes
with cup products by classes pulled back from $Y$. Consequently,
for every $\beta\in H^r(Y;\Q)$ and every relative cellular
$(N+r)$-cycle $C$,
\begin{equation}\label{eq:torsion-evaluation-with-parameter}
 \bigl\langle q_Y^*\beta\cup\Theta_\Gamma,C\bigr\rangle
 =\bigl\langle q_Y^*\beta\cup\Theta_O,S_\#C\bigr\rangle.
\end{equation}
Here $q_Y$ denotes the projection to $Y$ on either space in
\eqref{eq:torsion-product-average}.

By construction, the class $\Theta_\Gamma$ is a rational class and $K_{\mathrm{supp}}$ is compact.
On each of the product cells $\sigma\times \xi$ of $(P_\Lambda \times \widetilde Y)/\Gamma$, $\sigma$ and $\xi$ share a vertex; both have diameter at most $\Lambda$.
Their vertices are therefore at distance at most $2\Lambda$.
Equations~\eqref{eq:local-distance-coordinate} and \eqref{eq:normp}
give \eqref{eq:torsion-support-estimates}.

Let $z_j$ be a rational simplicial cycle representing
$\Ahat_j(TM)\cap[M]$, and let
\[ z_{O,j} = s_\#\circ\prob_{0\#} (z_j)	\in H_{n-4j}(O_\Lambda/\Gamma;\Q) \] 
where $s_\#\circ\prob_{0\#}$ denotes the chain map $ 
C_*(M;\mathbb Q)
\to  C_*(O_\Lambda/\Gamma;\mathbb Q)$ obtained by passing the chain map $s_\#\circ\prob_{0\#}\colon C_*(\widetilde M;\Q)\to C_*(P_\Lambda; \Q) \to  C_*(O_\Lambda;\Q)$ to the $\Gamma$-quotients.
Note that $\prob_0$ and $\prob$ are homotopic via a linear path of maps, so we may use  $\prob_0$ instead of $\mu$.

We define 
\begin{equation}\label{eq:torsion-product-cycles}
 \begin{aligned}
 [Z_j]&:=p_M^*\Ahat_j(TM)\cap
       [(\widetilde M\times\widetilde Y)/\Gamma]_{\mathrm{lf}},\\
 Z_{O,j}&:=S_\#\circ (\Phi_{\prob_0})_\# [Z_j].
 \end{aligned}
\end{equation}
Here $\Phi_{\prob_0}$ is the map in
\eqref{eq:torsion-comparison-maps} with $\prob$ replaced by
$\prob_0$, so $\Phi_{\prob_0}([x,y])=[\prob_0(x),y]$.

Consider the maps
\begin{equation}\label{eq:torsion-graph-parameter}
 \begin{gathered}
 \iota_O:O_\Lambda/\Gamma\longrightarrow
       (O_\Lambda\times\widetilde Y)/\Gamma,
 \qquad [z]\longmapsto[z,\widetilde e(z)],\\
 q_Y:(O_\Lambda\times\widetilde Y)/\Gamma\longrightarrow Y,
 \qquad [z,y]\longmapsto\pi_Y(y).
 \end{gathered}
\end{equation}
Since the map $S_\#$ behaves as the identity map on cells in $\widetilde Y$,  the Thom isomorphism gives
\begin{equation}\label{eq:torsion-product-cap-identities}
 \Theta_O\cap[Z_{O,j}]=(\iota_O)_*[z_{O,j}].
\end{equation}

Thus, for every $\beta\in H^{n-4j}(Y;\Q)$,
\eqref{eq:torsion-product-cycles},
\eqref{eq:torsion-evaluation-with-parameter}, and
\eqref{eq:torsion-product-cap-identities} yield
\begin{equation}\label{eq:torsion-thom-integral}
 \begin{aligned}
\langle\beta, p_!(\Ahat_j(TM)\cup\tau_\Gamma)\cap[Y]   \rangle =  &\int_{(\widetilde M\times\widetilde Y)/\Gamma}
       p_M^*\Ahat_j(TM)\cup p_Y^*\beta\cup\tau_\Gamma \\
       &=\langle p_Y^*\beta\cup\tau_\Gamma,[Z_j]\rangle =\langle q_Y^*\beta\cup\Theta_O,[Z_{O,j}]\rangle\\
 & =\langle q_Y^*\beta, \Theta_O\cap [Z_{O,j}]\rangle=\langle q_Y^*\beta,(\iota_O)_*[z_{O,j}]\rangle\\
 &=\langle e^*\beta,[z_{O,j}]\rangle = \langle \beta, e_*[z_{O,j}]\rangle .
 \end{aligned}
\end{equation}
 Since this holds for every
$\beta$, we obtain
\begin{equation}\label{eq:torsion-homology-in-Y}
 p_!\bigl(\Ahat_j(TM)\cup\tau_\Gamma\bigr)\cap[Y]
       =e_*[z_{O,j}].
\end{equation}

By construction, 
$(u_O)_*[z_{O,j}]=u_*[z_j]=u_*(\Ahat_j(TM)\cap[M])$.
Applying $\rho\circ e=\Id$ to \eqref{eq:torsion-homology-in-Y}, we obtain
\begin{equation}\label{eq:torsion-final-pushforward}
 \begin{aligned}
 &(u_O\circ\rho)_*\!\left(
   p_!\bigl(\Ahat_j(TM)\cup\tau_\Gamma\bigr)\cap[Y]\right) =(u_O)_*[z_{O,j}]
       =u_*\bigl(\Ahat_j(TM)\cap[M]\bigr).
 \end{aligned}
\end{equation}
For $c\in H^{n-4j}(B\Gamma;\Q)$ and $c_Y:=(u_O\circ\rho)^*c$,
\eqref{eq:torsion-thom-integral} also gives
\begin{equation}\label{eq:torsion-total-pairing}
 \int_{(\widetilde M\times\widetilde Y)/\Gamma}
       p_M^*\Ahat_j(TM)\cup p_Y^*c_Y\cup\tau_\Gamma
       =\int_M\Ahat_j(TM)\cup u^*c.
\end{equation}
\end{proof}

The ordered simplicial complex $O_\Lambda$ supplies the parameter space $Y$ and the class $\Theta_\Gamma$.
All  constructions in Section~\ref{subsec:compact-domain} use $(P_\Lambda\times\widetilde Y)/\Gamma$.
Choose a compact neighborhood $K_R$ of $K_{\mathrm{supp}}$ in
$\{\|V\|_\infty<8\Lambda\}$. Section~\ref{subsec:compact-domain}
then gives the same maps of pairs
\begin{equation}\label{eq:torsion-return-source-maps}
 \begin{gathered}
 \psi:(\mathcal D,A_R)\longrightarrow
 \bigl((P_\Lambda\times\widetilde Y)/\Gamma,
       ((P_\Lambda\times\widetilde Y)/\Gamma)\setminus K_R\bigr),\\
 F_0:(\mathcal N_0,\partial\mathcal N_0)
             \longrightarrow(\mathcal D,A_R),\qquad
 F_0([x,y])=(\pi_Y(y),\mathcal V([x,y])).
 \end{gathered}
\end{equation}
 Lemma~\ref{lemma:coordinate-thom-pullback} and
Proposition~\ref{prop:top-controlled} apply with $\Theta_\Gamma$ in
place of $\Theta_\Sigma$, giving
\begin{equation}\label{eq:torsion-finite-realization}
 \mathcal U_{\mathcal D}=\psi^*\Theta_\Gamma,\qquad
 F_0^*\mathcal U_{\mathcal D}=(\tau_\Gamma)_{\mathcal N_0}.
\end{equation}

\section{Deformation preserving weighted scalar-curvature bound}\label{sec:weighted-deformation}

Let $G\colon(\widetilde M\times\widetilde Y)/\Gamma\to\R^q$
be the smooth map constructed in Proposition~\ref{prop:compact-pairing}.
In this section, we enlarge the metrics along the fibers
$\widetilde M$ and deform $G$ so that the differential of each
component becomes arbitrarily small on every fiber. The uniform distance between the deformed map and $G$, measured in
the maximum norm, is bounded by $R/4$, as required by
Proposition~\ref{prop:compact-pairing}, so the relative cohomology
class is preserved. We use a fiber density to control the
weighted scalar-curvature loss on each fiber independently of $q$
(Theorem~\ref{thm:an-flattening}). The construction treats one component
of $G$ at a time using a graph metric determined by a prescribed divergence
equation, and then iterates to obtain the full deformation.
The existence and uniqueness of solutions to the divergence equation (Proposition~\ref{prop:an-existence}) ensure that these constructions depend smoothly on the parameter in $Y$.

Recall that the initial fiberwise differentials satisfy
$\max_i\|d_{\widetilde M}G_i\|_{g,\infty}\le J_*$ by
\eqref{eq:bundle-coordinate-derivative}. Fix a
fiber $X\cong\widetilde M$ and use $G$ also for its restriction to
$X$. For the density $e^{\weight}\,d\mu_g$ with $\weight\in C^\infty(X)$,
the weighted scalar curvature is
\begin{equation}\label{eq:intro-weighted-scalar}
	\Sc_{\weight}(g)=\Sc(g)-2\Delta^g\weight-|d\weight|^2_g.
\end{equation}

We first give a regularity condition for the metrics on $X=\widetilde M$. We recall that the starting metric $g_{\rm ref}=\widetilde g$, lifted from the closed manifold $M$, has bounded geometry. We fix a uniformly discrete maximal net of $M$ whose geodesic normal neighborhoods under $g_{\rm ref}$ covers $M$. The space $C_b^\infty(M)$ is defined as the collection of uniformly bounded functions with uniformly bounded derivatives over these charts. For maps into $\R^q$ and tensor fields,
we impose the same condition on their components.

\begin{definition}\label{def:regularMetric}
Let $(X,g_{\rm ref})$ be complete and have bounded geometry.
A smooth Riemannian metric $g$ on $X$ is \emph{regular relative to
$g_{\rm ref}$} if its coefficients belong to $C_b^\infty$ in the
given geodesic  normal charts and there are constants
$0<C_1\le C_2<\infty$ such that
\begin{equation}\label{eq:regular-metric-comparison}
 C_1g_{\rm ref}\le g\le C_2g_{\rm ref}.
\end{equation}
\end{definition}

The main result of this section is the following.
\begin{theorem}\label{thm:an-flattening}
Let $(X^n,g)$ be a complete Riemannian manifold with bounded
geometry, and use $g$ as the reference metric. Suppose
$G\in C_b^\infty(X;\R^q)$ is $L$-Lipschitz with respect to $g$
and the $\ell^\infty$ norm on $\R^q$, where $L>0$.
For every $\varepsilon>0$ and $R>0$, there exist a regular metric
$\hat g\ge g$, a map $\hat G\in C_b^\infty(X;\R^q)$, and a
function $\weight\in C_b^\infty(X)$ with $-\infty<\inf_X\weight\le\weight\le0$, such that
\begin{enumerate}[label=\textup{(\roman*)},leftmargin=*]
 \item $\hat G$ is $\varepsilon$-Lipschitz with respect to
 $\hat g$ and the $\ell^\infty$ norm on $\R^q$;
 \item $\|\hat G-G\|_\infty\le R$;
 \item the weighted scalar curvature satisfies
 \begin{equation}\label{eq:flattening-scalar-bound}
  \Sc_{\weight}(\hat g)
    \ge\Sc(g)-10^{20}n^2\frac{L^2}{R^2}.
 \end{equation}
\end{enumerate}
Here $\|\hat G-G\|_\infty$ is the uniform distance measured in the $\ell^\infty$ norm.
\end{theorem}
Throughout this section, we work with regular metrics and
$C_b^\infty$ functions. The existence argument in
Appendix~\ref{app:solvability} supplies the required regularity
at each finite stage of the construction.

Smooth dependence on the parameter space follows from the invertibility of
the linearized operator \eqref{eq:solv-linearization}, established in the proof of
Proposition~\ref{prop:an-existence}, and the Banach implicit function
theorem in the uniform H\"older spaces. Invariance under the fiber
transition maps and uniqueness ensure that the constructions in
local bundle trivializations agree on overlaps. Therefore we have the following family version of 
Theorem~\ref{thm:an-flattening} with $L=J_*$ and displacement bound
$R/4$.

\begin{corollary}\label{cor:fiberFlatten}
Let $G\colon(\widetilde M\times\widetilde Y)/\Gamma\to\R^q$
be the map from Proposition~\ref{prop:compact-pairing}.
For every $\varepsilon>0$, there exist a smooth family of regular
fiber metrics $\hat g\ge g$, a smooth map
$\hat G\colon(\widetilde M\times\widetilde Y)/\Gamma\to\R^q$,
and a smooth function $\weight$ on $(\widetilde M\times\widetilde Y)/\Gamma$ with
$-\infty<\inf\weight\le\weight\le0$, such that
\begin{enumerate}[label=\textup{(\roman*)},leftmargin=*]
 \item $\displaystyle
 \max_{1\le i\le q}\|d_{\widetilde M}\hat G_i\|_{\hat g,\infty}
       \le\varepsilon$;
 \item $\|\hat G-G\|_\infty\le R/4$;
 \item the weighted scalar curvature satisfies
 \begin{equation}\label{eq:fiber-flattening-scalar-bound}
  \Sc_{\weight}(\hat g)
    \ge\Sc(g)-16\cdot10^{20}n^2\frac{J_*^2}{R^2}.
 \end{equation}
\end{enumerate}
All derivatives and scalar curvatures in these estimates are
computed along the fibers, and the norms are uniform over the
total space. 
\end{corollary}
\subsection{Reducing the Lipschitz constant of one component of $G$}

In this subsection, we reduce  the Lipschitz constant of one component of $G$. More precisely, in Theorem~\ref{thm:an-flattening}, the Lipschitz constant of a map to $\R^q$ with the $\ell^\infty$
norm is the maximum of the Lipschitz constants of its components.
We therefore begin with one component of $G$, which will be denoted by $G\colon X\to\R$.
The following lemma enlarges the metric $g$, modifies the exponent $\weight$ of the
density $e^{\weight}\,d\mu_g$, and replaces $G$ by a function $\hat G$ with
Lipschitz constant at most $L/4$. It controls both the distance
between $\hat G$ and $G$ and the change in weighted scalar
curvature. The reference metric $g_0$ remains fixed when the
construction is applied successively to the components.

\begin{lemma}\label{lemma:flattenone}
Let $(X^n,g_0)$ be complete and have bounded geometry, with $n\ge2$.
Let $g$ be regular relative to $g_0$, with $g\ge g_0$, and let
$G,\weight\in C_b^\infty(X)$ satisfy
\begin{equation}\label{eq:single-component-data}
 \|dG\|_{g_0,\infty}\le L,\qquad
 -\infty<\inf_X\weight\le\weight\le0,
 \qquad L>0.
\end{equation}
Fix $\delta>0$ and $0<\varepsilon\le1$, and set
\begin{equation}\label{eq:single-component-constants}
 K:=10^{10}n,\qquad \hat L:=L/4.
\end{equation}
Choose a smooth nondecreasing function
$\chi\colon[0,\infty)\to[\sqrt\varepsilon,1]$ such that
\begin{equation}\label{eq:single-component-cutoff}
 \chi(z)=\sqrt\varepsilon\quad(z\le1/4),\qquad
 \chi(z)=1\quad(z\ge1/2),\qquad 0\le\chi'\le5.
\end{equation}
Then there exists $f\in C_b^\infty(X)$ with the following
properties. Using the gradient with respect to $g$, define
\begin{equation}\label{eq:single-component-deformation}
 \begin{gathered}
 \hat G:=\hat L f,\qquad \hat g:=g+\chi(|\nabla f|)^2df\otimes df, \\
\hat\weight:=\weight-\tfrac12\log\bigl(1+\chi(|\nabla f|)^2 |\nabla f|^2\bigr), \\
 U:=\frac{\chi(|\nabla f|)}{\sqrt{1+\chi(|\nabla f|)^2 |\nabla f|^2}}\nabla f.
 \end{gathered}
\end{equation}
The metric $\hat g\ge g$ is regular relative to $g_0$, and
$\hat G,\hat\weight\in C_b^\infty(X)$ with
$-\infty<\inf_X\hat\weight\le\hat\weight\le\weight$.
Moreover,
\begin{enumerate}[label=\textup{(\roman*)},leftmargin=*]
 \item $\|df\|_{\hat g,\infty}\le1$, and hence
 $\|d\hat G\|_{\hat g,\infty}\le\hat L$;
 \item $\|\hat G-G\|_\infty<\pi \delta/40$;
 \item the weighted scalar curvatures satisfy the pointwise estimate
 \begin{equation}\label{eq:single-component-curvature-loss}
 \begin{aligned}
 &\left(\Sc_{\hat\weight}(\hat g)
       -\frac{\hat L^2}{\delta^2}(K-\hat\weight)^2\right)
  -\left(\Sc_{\weight}(g)
       -\frac{\hat L^2}{\delta^2}(K-\weight)^2\right)\\
 &\qquad\ge
 -\frac{\hat L^2}{\delta^2}
  \left(\frac{|U|_{g_0}^2}{8n}+100\varepsilon\right)
  (K-\hat\weight)^2.
 \end{aligned}
 \end{equation}
\end{enumerate}
\end{lemma}
\begin{proof}
We first compute the change in weighted scalar curvature. The function $G$
is $L$-Lipschitz with respect to the reference metric $g_0$. Since
$g\geq g_0$, it is also $L$-Lipschitz with respect to $g$. Let $\weight$
be the prescribed exponent of the density $e^{\weight}\,d\mu_g$.
Unless otherwise indicated, gradients, norms, and Laplacians are taken
with respect to $g$. With $\Delta=\operatorname{div}_g\nabla$, the
weighted scalar curvature is
\[
 \Sc_{\weight}(g)=\Sc(g)-2\Delta\weight-|d\weight|^2.
\]
Recall that the smooth nondecreasing function
$\chi\colon[0,\infty)\to[\sqrt\varepsilon,1]$ satisfies
\[
 \chi(z)=\sqrt\varepsilon\quad(z\leq1/4),\qquad
 \chi(z)=1\quad(z\geq1/2),\qquad 0\leq\chi'\leq5.
\]

\smallskip\noindent\emph{1. The graph metric and its weighted scalar curvature.}
For the moment let $f\colon X\to\R$ be any smooth function. Write
\[
 z:=|\nabla_g f|_g,\qquad v:=\frac{1}{\sqrt{1+\chi(z)^2z^2}}.
\]
The vector field $U$ in \eqref{eq:single-component-deformation} is
$U=\chi(z)v\nabla_g f$. We denote its length in the metric $g$ by $r$:
\[
 r:=|U|_g=\frac{\chi(z)z}{\sqrt{1+\chi(z)^2z^2}}.
\]
Thus $r^2+v^2=1$, and $r>0$ precisely where $df\ne0$.
With $t$ the coordinate on $\R$, the metric induced on the graph of $f$
in $(X\times\R,g+\chi(z)^2dt^2)$
is $\hat g=g+\chi(z)^2df\otimes df$. Its volume form is
$d\mu_{\hat g}=v^{-1}d\mu_g$. Thus the choice $\hat\weight=\weight+\log v$
preserves the density: $e^{\hat\weight}d\mu_{\hat g}=e^{\weight}d\mu_g$.
The inverse metric is
\begin{equation}\label{eq:single-component-inverse-metric}
 \hat g^{-1}=g^{-1}-U\otimes U.
\end{equation}
In particular, $|df|_{\hat g}=vz=z/\sqrt{1+\chi(z)^2z^2}\leq1$:
for $z\leq1/2$ the quotient is at most $z$, and for $z\geq1/2$ we
have $\chi(z)=1$. Hence $\hat G=\hat Lf$ satisfies \textup{(i)}
for any choice of $f$.

To see how to choose $f$, let $\mathcal H$ be the negative divergence of
$U$ with respect to the density $e^{\weight}\,d\mu_g$. Explicitly,
\[
 \mathcal H:=-e^{-\weight}\operatorname{div}_g(e^{\weight}U)
            =-\operatorname{div}_g U-U(\weight).
\]
Applying the Gauss equation to the graph and using
$\hat\weight=\weight+\log v$ gives the following inequality on
$\{df\ne0\}$:
\begin{equation}\label{eq:one-component-graph-bound}
\begin{aligned}
 \Sc_{\hat\weight}(\hat g)-\Sc_{\weight}(g)
 &\geq \mathcal H^2-2U(\mathcal H)
       +\left(\frac{U(r)}r\right)^2\\
 &\quad+\frac1{n-1}
       \left(\mathcal H+U(\weight)+\frac{U(r)}r\right)^2 .
\end{aligned}
\end{equation}
The geometric computation is given in Appendix~\ref{subsec:weighted-scalar-curvature},
\eqref{eq:weighted-scalar-difference}--\eqref{eq:scalarhat}; its expression
in terms of $r$ is \eqref{eq:weighted-scalar-curvature-difference}.
We choose $f$ by prescribing $\mathcal H$ in terms of $f$ and $df$. This gives
a nonlinear divergence equation for $f$. We use the equation first to bound
$\|\hat G-G\|_\infty$ and then, by differentiating it along $U$, to put
the weighted scalar curvature inequality in the form \eqref{eq:single-component-curvature-loss}.

\smallskip\noindent\emph{2. Choice of $f$ and the displacement bound.}
Recall that $\hat G=\hat Lf$, where $\hat L=L/4$. We measure the difference
between $G$ and $\hat G$ by
setting $\theta:=(G-\hat Lf)/\delta$. The expression
$\mathcal H^2-2U(\mathcal H)$ in \eqref{eq:one-component-graph-bound}
suggests prescribing $\mathcal H$ using of the function $\tan(\theta)$.
More precisely,  fixing $A=20$, we have
\[
 U\bigl(\tan(A\theta)\bigr)=A\bigl(1+\tan^2(A\theta)\bigr)U(\theta).
\]
Thus both the square of the tangent and its derivative involve
$\tan^2(A\theta)$. To obtain the weighted scalar curvature bound even when
$|\tan(A\theta)|$ is large, we include a fifth power with a coefficient
depending on $\weight$; its contribution is estimated in
\eqref{eq:large-tangent-positive-term}--\eqref{eq:large-tangent-curvature}.
For $|\theta|<\pi/(2A)$ and $\weight\leq0$, set
\[
 \Phi(\theta,\weight)
 :=(K-\weight)\tan(A\theta)+\frac{K^2}{K-\weight}\tan^5(A\theta),
 \qquad K=10^{10}n.
\]
We now prescribe $\mathcal H$ by requiring $f$ to solve
\begin{equation}\label{eq:one-component-prescription}
 -e^{-\weight}\operatorname{div}_g(e^{\weight}U)
 =\frac{\hat L}{\delta}\sqrt{r^2+\varepsilon}\,\Phi(\theta,\weight).
\end{equation}
Here $U$ and $r=|U|_g$ depend on $df$, while $\theta$ depends on $f$ itself.
Proposition~\ref{prop:an-existence} supplies a solution $f\in C_b^\infty(X)$
with $|\theta(x)|<\pi/(2A)$ for every $x\in X$.
The uniform bound \eqref{eq:solv-strip} gives
$\|\hat G-G\|_\infty=\delta\|\theta\|_\infty<\pi\delta/40$, proving
\textup{(ii)}. Since $f\in C_b^\infty(X)$ and $\chi$ is constant near
zero, \eqref{eq:single-component-deformation} gives
$\hat G,\hat\weight\in C_b^\infty(X)$ and a regular metric $\hat g\geq g$.
Moreover $z= |\nabla_g f|_g$ is bounded, so $v$ is bounded away from zero and
$-\infty<\inf_X\hat\weight\leq\hat\weight\leq\weight$.

\smallskip\noindent\emph{3. The weighted scalar curvature bound for this choice of $f$.}
Work first on $\{df\ne0\}$, where $r>0$. Since
$U(f)=\chi(z)v|\nabla_g f|_g^2=rz$, we have 
\[
 U(\theta)=\frac{U(G)-\hat Lrz}{\delta}
\]
with $\theta =(G-\hat Lf)/\delta$ from above. 
In the following estimates, $\Phi$, $\Phi_\theta$, and $\Phi_{\weight}$ denote
the function and its two partial derivatives, all evaluated at
$(\theta(x),\weight(x))$. Differentiating \eqref{eq:one-component-prescription} along
$U$ gives
\[
 \begin{aligned}
 U(\mathcal H)
 &=\frac{\hat L}{\delta}\frac{rU(r)}{\sqrt{r^2+\varepsilon}}\,\Phi(\theta,\weight)+\frac{\hat L}{\delta}\sqrt{r^2+\varepsilon}
       \bigl(\Phi_\theta U(\theta)+\Phi_{\weight}U(\weight)\bigr).
 \end{aligned}
\]
Substituting this into \eqref{eq:one-component-graph-bound}, a rearrangement gives (see \eqref{eq:square-completion-bound} for details) 

\[
\begin{aligned}
 &\frac{\delta^2}{\hat L^2}
   \bigl(\Sc_{\hat\weight}(\hat g)-\Sc_{\weight}(g)\bigr)\\
 &\quad\geq (r^2+\varepsilon)\Phi^2
   -\left(\frac{r^2\Phi}{\sqrt{r^2+\varepsilon}}
             -\sqrt{r^2+\varepsilon}\,\Phi_{\weight}\right)^2\\
 &\qquad -(n-1)(r^2+\varepsilon)\Phi_{\weight}^2
          +2(r^2+\varepsilon)\Phi_{\weight}\Phi
          +2\sqrt{r^2+\varepsilon}\,\Phi_\theta
             \left(rz-\frac{U(G)}{\hat L}\right).
\end{aligned}
\]
Since $\Phi_\theta>0$ and
$|U(G)|\leq L|U|_{g_0}=4\hat L|U|_{g_0}$,  we have 
\[
 2\sqrt{r^2+\varepsilon}\,\Phi_\theta
             \left(rz-\frac{U(G)}{\hat L}\right) > 2r^2z\Phi_\theta-8\sqrt{r^2+\varepsilon}\,|U|_{g_0}\Phi_\theta.
\]
Set $a:=|U|_{g_0}/r$. Since $r=|U|_g>0$ and $g_0\leq g$, we have
$0\leq a\leq1$. Expanding the remaining square and collecting the
terms with factors $\varepsilon$ and $r^2$ gives
\begin{equation}\label{eq:one-component-collected-curvature}
\begin{aligned}
 &\frac{\delta^2}{\hat L^2}
   \bigl(\Sc_{\hat\weight}(\hat g)-\Sc_{\weight}(g)\bigr)\\
 &\quad\geq
 \varepsilon\bigl(\Phi^2+2\Phi_{\weight}\Phi-n\Phi_{\weight}^2-4\Phi_\theta\bigr)\\
 &\qquad +r^2\bigl(4\Phi_{\weight}\Phi-n\Phi_{\weight}^2-8a\Phi_\theta\bigr)
            +2r^2z\Phi_\theta .
\end{aligned}
\end{equation}
Here the term $-4\varepsilon\Phi_\theta$ comes from the estimate
$8(\sqrt{r^2+\varepsilon}-r)|U|_{g_0}\leq4\varepsilon$.
For the derivation of
\eqref{eq:one-component-collected-curvature}, see Appendix~\ref{subsec:weighted-scalar-loss},
\eqref{eq:weightedScLoss}--\eqref{eq:weighted-scalar-difference-estimate}.

Now let us prove \textup{(iii)}. Write  $T:=K-\weight\geq K$. We have (see \eqref{eq:exponent-square-increase})
\[
 0\leq (K-\hat\weight)^2-T^2\leq 6r^2zT+\frac{\varepsilon}{8}T.
\]
Moreover,  we have (see \eqref{eq:solv-pressure} and \eqref{eq:r-square-z-bound})
\[
 2r^2z\Phi_\theta-6r^2zT
 \geq r^2z\Phi_\theta
 \geq \left(\frac{r^2}{4}-\frac{\varepsilon}{64}\right)\Phi_\theta.
\]
Using $4+1/64\leq5$ and $T/8\leq T$, we have (see 
\eqref{eq:L>=2})
\begin{equation}\label{eq:weighted-scalar-differerence-proof}
    \begin{aligned}
    &\frac{\delta^2}{\hat L^2}
   \bigl(\Sc_{\hat\weight}(\hat g)-\Sc_{\weight}(g)\bigr)
    -\bigl((K-\hat\weight)^2-T^2\bigr)\\
 &\quad\geq\varepsilon
   \bigl(\Phi^2+2\Phi_{\weight}\Phi-n\Phi_{\weight}^2-5\Phi_\theta-T\bigr)\\
 &\qquad +r^2\bigl(4\Phi_{\weight}\Phi-n\Phi_{\weight}^2
                     +(\tfrac14-8a)\Phi_\theta\bigr).
    \end{aligned}
\end{equation}
It remains to bound the two coefficients on the right. For $|\theta|<\pi/(2A)$, the estimates
\eqref{eq:epsilon-curvature-estimate}, \eqref{eq:bounded-tangent-curvature},
and \eqref{eq:large-tangent-curvature} in Appendix~\ref{subsec:weighted-scalar-loss}
give 
\[
\begin{aligned}
 \Phi^2+2\Phi_{\weight}\Phi-n\Phi_{\weight}^2-5\Phi_\theta-T
   &\geq -101T\geq -100T^2,\\
 4\Phi_{\weight}\Phi-n\Phi_{\weight}^2+(\tfrac14-8a)\Phi_\theta
   &\geq -\frac{T^2a^2}{8n}.
\end{aligned}
\]
Plugging these inequalities to \eqref{eq:weighted-scalar-differerence-proof} and using $r^2a^2=|U|_{g_0}^2$,
we conclude that
\[
\begin{aligned}
 &\frac{\delta^2}{\hat L^2}
   \bigl(\Sc_{\hat\weight}(\hat g)-\Sc_{\weight}(g)\bigr)
    -\bigl((K-\hat\weight)^2-T^2\bigr)\\
 &\quad\geq -\left(100\varepsilon+\frac{|U|_{g_0}^2}{8n}\right)T^2.
\end{aligned}
\]
Since $0<T\leq K-\hat\weight$, replacing $T^2$ on the right by
$(K-\hat\weight)^2$ and multiplying both sides by
$\hat L^2/\delta^2$ now proves \eqref{eq:single-component-curvature-loss}
on $\{df\ne0\}$, and continuity gives the inequality on its closure.
On the interior of $\{df=0\}$, the function $f$ is locally constant;
there $\hat g=g$, $\hat\weight=\weight$, and $U=0$, so the inequality
holds on all of $X$.
\end{proof}

The following equivalent formulation of Lemma~\ref{lemma:flattenone} will be more convenient for later use.

\begin{lemma}\label{lemma:flattenone2}
Let $(X^n,g_0)$ be complete and of bounded geometry, with $n\geq2$,
and let $g\geq g_0$ be regular relative to $g_0$. Fix $L,\delta>0$,
$0<\varepsilon\leq1$, and a smooth nondecreasing cutoff $\chi$ as in
\eqref{eq:single-component-cutoff}. Set $K=10^{10}n$ and
$\hat L=L/4$. Suppose $G,\weight\in C_b^\infty(X)$ satisfy
\[
 \|dG\|_{g_0,\infty}\leq L,\qquad
 -\infty<\inf_X\weight\leq\weight\leq-K.
\]
Then there exists $f\in C_b^\infty(X)$ with the following properties.
Define $\hat G=\hat Lf$ and $\hat g,\hat\weight,U$ by
\eqref{eq:single-component-deformation}. The metric $\hat g\geq g$ is regular relative to $g_0$ and satisfies
$\hat g^{-1}=g^{-1}-U\otimes U$. The functions $\hat G$ and
$\hat\weight$ belong to $C_b^\infty(X)$, with
$-\infty<\inf_X\hat\weight\leq\hat\weight\leq\weight$. Moreover,
\begin{enumerate}[label=\textup{(\roman*)},leftmargin=*]
 \item $f$ is $1$-Lipschitz with respect to $\hat g$, and hence
 $\hat G$ is $\hat L$-Lipschitz with respect to $\hat g$.
 \item $\|\hat G-G\|_\infty<\pi\delta/40$.
 \item The weighted scalar curvatures satisfy
 \[
  \begin{aligned}
  &\left(\Sc_{\hat\weight}(\hat g)-\frac{L^2}{16\delta^2}\hat\weight^2\right)
   -\left(\Sc_{\weight}(g)-\frac{L^2}{16\delta^2}\weight^2\right)\\
  &\qquad\geq
  -\frac{L^2}{16\delta^2}
   \left(\frac{|U|_{g_0}^2}{8n}+100\varepsilon\right)\hat\weight^2 .
  \end{aligned}
 \]
\end{enumerate}
\end{lemma}
\subsection{Reducing the Lipschitz constant of the full map $G$}

In this subsection, we reduce the Lipschitz constant of every component of $G$. We first reduce the Lipschitz constant of $G\colon X\to\R^q$ from
$L$ to $L/4$ by applying Lemma~\ref{lemma:flattenone2} once to each
component. Since the metric increases at each step,   the Lipschitz bound for every component
already treated remains valid.  To control the curvature
loss independently of the dimension $q$ of $\mathbb R^q$, we take the trace of the change in the
inverse metric. We then iterate the resulting estimate to prove
Theorem~\ref{thm:an-flattening}.

\begin{lemma}\label{lemma:flattenRN}
Let $(X^n,g)$ be complete and of bounded geometry, with $n\geq2$.
Fix $L,\delta>0$ and set $K=10^{10}n$. Suppose
$G=(G_1,\ldots,G_q)\in C_b^\infty(X;\R^q)$ is $L$-Lipschitz
with respect to $g$ and the $\ell^\infty$ norm on $\R^q$, and suppose
$\weight\in C_b^\infty(X)$ satisfies
$-\infty<\inf_X\weight\leq\weight\leq-K$.
There exist a metric $\hat g\geq g$ regular relative to $g$ (in the sense of Definition \ref{def:regularMetric}), a map
$\hat G\in C_b^\infty(X;\R^q)$, and a function
$\hat\weight\in C_b^\infty(X)$ with
$-\infty<\inf_X\hat\weight\leq\hat\weight\leq\weight$ such that
\begin{enumerate}[label=\textup{(\roman*)},leftmargin=*]
 \item $\hat G$ is $L/4$-Lipschitz with respect to $\hat g$ and the
 $\ell^\infty$ norm on $\R^q$.
 \item $\|\hat G-G\|_\infty<\pi\delta/40$.
 \item The weighted scalar curvatures satisfy
 \begin{equation}\label{eq:all-component-curvature}
  \Sc_{\hat\weight}(\hat g)-\frac{L^2}{32\delta^2}\hat\weight^2
  \geq \Sc_{\weight}(g)-\frac{L^2}{16\delta^2}\weight^2.
 \end{equation}
\end{enumerate}
\end{lemma}

\begin{proof}
Set $g_0=g$ and $\weight_0=\weight$. For each $j=1,\ldots,q$, apply
Lemma~\ref{lemma:flattenone2} to $G_j$ with metric $g_{j-1}$,
exponent $\weight_{j-1}$, and 
$\varepsilon=1/(1000q)$. Use the same reference metric $g_0$ for
all $q$ applications of Lemma \ref{lemma:flattenone2}, so that $\|dG_j\|_{g_0,\infty}\leq L$ at
every step. Denote the resulting data by $\hat G_j$, $g_j$, $\weight_j$,
and $U_j$. Each $g_j$ is regular relative to $g_0$, and
\begin{equation}\label{eq:coordinate-iteration-metrics}
 g_j\geq g_{j-1},\qquad
 g_j^{-1}=g_{j-1}^{-1}-U_j\otimes U_j,\qquad
 \weight_j\leq\weight_{j-1}\leq-K.
\end{equation}
Set $\hat g=g_q$, $\hat\weight=\weight_q$, and
$\hat G=(\hat G_1,\ldots,\hat G_q)$. Since $g_q\geq g_j$,
\[
 \|d\hat G_j\|_{g_q,\infty}\leq\|d\hat G_j\|_{g_j,\infty}\leq L/4.
\]
This proves \textup{(i)}. Each component is changed only once, by
less than $\pi\delta/40$. Taking the maximum over $j$ proves
\textup{(ii)}.

For the curvature estimate, write $c=L^2/(16\delta^2)$.
Lemma~\ref{lemma:flattenone2}\textup{(iii)} gives
\begin{equation}\label{eq:coordinate-iteration-curvature}
 \begin{aligned}
 \Sc_{\weight_j}(g_j)-\Sc_{\weight_{j-1}}(g_{j-1})
 \geq{}&c(\weight_j^2-\weight_{j-1}^2)-c\left(\frac{|U_j|_{g_0}^2}{8n}+\frac{1}{10q}\right)\weight_j^2.
 \end{aligned}
\end{equation}
To sum the last terms, first sum the inverse-metric identities in
\eqref{eq:coordinate-iteration-metrics} and take the trace with
respect to $g_0$. Since $g_q^{-1}$ is positive definite,
\begin{equation}\label{eq:coordinate-iteration-trace}
 \sum_{j=1}^q|U_j|_{g_0}^2
 =\operatorname{tr}_{g_0}(g_0^{-1}-g_q^{-1})\leq n.
\end{equation}
Since $\weight_q\leq\weight_j<0$, we have $\weight_j^2\leq\weight_q^2$.
Thus \eqref{eq:coordinate-iteration-trace} gives the  bound
\[
 \begin{aligned}
 c\sum_{j=1}^q
 \left(\frac{|U_j|_{g_0}^2}{8n}+\frac{1}{10q}\right)\weight_j^2
 &\leq c\weight_q^2
 \left(\frac{1}{8n}\sum_{j=1}^q|U_j|_{g_0}^2+\frac{q}{10q}\right)\\
 &\leq c\left(\frac18+\frac1{10}\right)\weight_q^2.
 \end{aligned}
\]
Summing \eqref{eq:coordinate-iteration-curvature} over $j$ and using
the above bound, we obtain
\[
 \begin{aligned}
 \Sc_{\weight_q}(g_q)-\Sc_{\weight_0}(g_0)
 &\geq c\sum_{j=1}^q(\weight_j^2-\weight_{j-1}^2)
       -c\left(\frac18+\frac1{10}\right)\weight_q^2\\
 &=c(\weight_q^2-\weight_0^2)
       -c\left(\frac18+\frac1{10}\right)\weight_q^2.
 \end{aligned}
\]
It follows that 
\begin{equation}\label{eq:coordinate-iteration-sum}
 \Sc_{\weight_q}(g_q)-\frac{31}{40}c\weight_q^2
 \geq \Sc_{\weight_0}(g_0)-c\weight_0^2.
\end{equation}
Since $31/40\geq1/2$ and  $c/2=L^2/(32\delta^2)$, this proves
\eqref{eq:all-component-curvature}.
\end{proof}

Now let us prove Theorem \ref{thm:an-flattening}. 
\begin{proof}[Proof of Theorem~\ref{thm:an-flattening}]
Start with $g_0=g$, $G^{(0)}=G$, and the constant exponent
$\weight_0=-K$, where $K=10^{10}n$. For the $k$th application of
Lemma~\ref{lemma:flattenRN}, choose the Lipschitz bounds and
displacement scales
\begin{equation}\label{eq:flatten-iteration-scales}
 L_k=4^{-k}L\quad(k\geq0),\qquad
 \delta_k=2^{-k/2}R\quad(k\geq1).
\end{equation}
At step $k$, apply Lemma \ref{lemma:flattenRN} to $G^{(k-1)}$ with reference metric
$g_{k-1}$, exponent $\weight_{k-1}$, and constants 
$L_{k-1},\delta_k$. The resulting metric $g_k\geq g_{k-1}$ is
regular relative to $g_{k-1}$, and $G^{(k)}$ is $L_k$-Lipschitz
with respect to $g_k$.  

At step $k$, we define 
\begin{equation}\label{eq:flatten-iteration-coefficients}
 c_k:=\frac{L_{k-1}^2}{16\delta_k^2}
     =\frac{4^{-2(k-1)}}{16\cdot 2^{-k}}\frac{L^2}{R^2}
     =8^{-k}\frac{L^2}{R^2},
 \qquad k\geq1.
\end{equation}
 To apply the estimate at
step $k+1$, we need a lower bound for
$\Sc_{\weight_k}(g_k)-c_{k+1}\weight_k^2$. Since
$c_{k+1}=c_k/8\leq c_k/2$, the estimate at step $k$ gives
\[
 \begin{aligned}
 \Sc_{\weight_k}(g_k)-c_{k+1}\weight_k^2
 &\geq \Sc_{\weight_k}(g_k)-\frac{c_k}{2}\weight_k^2\\
 &\geq \Sc_{\weight_{k-1}}(g_{k-1})-c_k\weight_{k-1}^2,
 \end{aligned}
\]
where the second inequality is \eqref{eq:all-component-curvature}.
Thus $\Sc_{\weight_k}(g_k)-c_{k+1}\weight_k^2$ is pointwise
nondecreasing in $k$. Its value at $k=0$ is
$\Sc(g)-c_1K^2$, since $g_0=g$ and $\weight_0\equiv -K$ is  constant.
Consequently, for every $k\geq1$,
\begin{equation}\label{eq:flatten-iteration-curvature}
 \Sc_{\weight_k}(g_k)-c_{k+1}\weight_k^2
 \geq \Sc(g)-c_1K^2
 =\Sc(g)-\frac{K^2L^2}{8R^2}.
\end{equation}
This implies \eqref{eq:flattening-scalar-bound}, after plugging in $K^2=10^{20}n^2$.

It remains to prove item (ii). Since $G^{(0)}=G$,
the triangle inequality and Lemma~\ref{lemma:flattenRN}\textup{(ii)}
give
\begin{equation}\label{eq:flatten-iteration-displacement}
 \begin{aligned}
 \|G^{(k)}-G\|_\infty
 &\leq \sum_{j=1}^k\|G^{(j)}-G^{(j-1)}\|_\infty
 \leq \frac{\pi}{40}\sum_{j=1}^k\delta_j\\
 &\leq \frac{\pi R}{40}\sum_{j=1}^{\infty}2^{-j/2}
 =\frac{\pi(1+\sqrt{2})}{40}R<R,
 \end{aligned}
\end{equation}
where we used $\delta_j=2^{-j/2}R$ from \eqref{eq:flatten-iteration-scales}.

Choose $k\geq1$ such that $4^{-k}L\leq\varepsilon$, and set
$\hat g=g_k$, $\hat G=G^{(k)}$, and $\weight=\weight_k$.
Then $\hat G$ is $\varepsilon$-Lipschitz with respect to $\hat g$,
and \eqref{eq:flatten-iteration-displacement} and
\eqref{eq:flatten-iteration-curvature} give the required bounds on
the displacement and weighted scalar curvature, respectively. This finishes the proof.
\end{proof}

\section{Proof of the higher $\widehat{A}$-genera vanishing theorem}
\label{sec:bundle-comparison}

In this section, we prove the main Theorem \ref{thm:main} when the manifold $M$ is spin.
The modifications needed for the more general case when its universal cover is spin is given  in Appendix \ref{app:universal-spin}.

Recall that the metric $g$ on $M$ satisfies 
\begin{equation}\label{eq:psc-bound}
 \Scal_g\ge\sigma^2>0
\end{equation}
for some $\sigma >0$. 
We use the same notation for its lift to $\widetilde M$. Choose
\begin{equation}\label{eq:bundle-scale-choice}
 R\ge R_0,\qquad
 \frac{16C_nJ_*^2}{R^2}\le\frac{\sigma^2}{2},\qquad
 C_n=10^{20}n^2,
\end{equation}
where $J_*$ is the bound in \eqref{eq:bundle-coordinate-derivative}.
Set $\Lambda=100R$ and use the construction of
Section~\ref{sec:compact-pairing}, with $N$ even.
Write $\mathcal K_R$ for the compact target set in
\eqref{eq:bundle-compact-target}, and $\mathcal N_{\mathrm{col}}$
for the boundary neighborhood in \eqref{eq:bundle-common-collar}.
We use $\Theta_\Sigma,\tau$ in the torsion-free case and
$\Theta_\Gamma,\tau_\Gamma$ from Section~\ref{subsec:torsion}
when $\Gamma$ has torsion.

\subsection{The relative twisting bundle}
\label{subsec:relative-bundle-realization}

Let $K_R$ be the compact neighborhood of the support chosen in
Section~\ref{subsec:compact-domain} or Section~\ref{subsec:torsion}. Set
\begin{equation}\label{eq:bundle-target-trivialization}
 A'_R:=\{(\bar y,v)\in\mathcal D:\|v\|_\infty\geq25\Lambda\}\subset A_R.
\end{equation}

The following lemma is an immediate consequence of the Chern character isomorphism of Atiyah and Hirzebruch
\cite[\S\S1.10 and~2.4]{AtiyahHirzebruch}. 
\begin{lemma}\label{lemma:relative-twisting-bundle}
Let $\Theta$ be a relative rational cohomology class of positive even
degree with support in $\operatorname{int}K_R\subset(P_\Lambda\times\widetilde Y)/\Gamma$.
There exist positive integers $b_R,N_R$ and a smooth Hermitian bundle
$E\to\mathcal D$ of rank $N_R$ with a unitary trivialization $\beta_R$
on a neighborhood of $A'_R$ such that
\begin{equation}\label{eq:bundle-annular-class}
 \begin{gathered}
 \xi_R:=[E,\underline{\C}^{N_R},\beta_R]\in K^0(\mathcal D,A'_R),\\
 \ch(\xi_R)=b_R\psi^*\Theta
       \quad\text{in }H^{\mathrm{even}}(\mathcal D,A'_R;\Q).
 \end{gathered}
\end{equation}
The bundle admits a unitary connection $\nabla^E$ equal to the trivial 
connection in this trivialization.
\end{lemma}

Fix a metric $g_Y$ on $Y$ and set $|(u,a)|_*:=|u|_{g_Y}+\|a\|_\infty$
on $T_{\bar y}Y\oplus\R^q$. Since $\mathcal K_R$ is compact, we have
\begin{equation}\label{eq:bundle-target-curvature}
 B_R:=1+\sup_{z\in\mathcal K_R}\ \sup_{|u|_*,|w|_*\leq1}
       \|R^E_z(u,w)\|_{\mathrm{op}}<\infty,
\end{equation}
where $R^E=(\nabla^E)^2$ is
the curvature of the bundle $E$. 

\subsection{Deformation and a conformal change}

The fiberwise curvature of the pullback bundle is bounded by $B_R$ times the square of the
vertical differential norm. With $B_R$ fixed, choose $\varepsilon>0$ so that
\begin{equation}\label{eq:bundle-final-curvature-choice}
 \frac{n(n-1)}2 B_R\varepsilon^2<\frac{\sigma^2}{16}.
\end{equation}
Apply Corollary~\ref{cor:fiberFlatten} to $G$ with this
$\varepsilon$, and denote the resulting fiber metric, density exponent,
and map by $h,\weight,\widehat G$, respectively.
By \eqref{eq:fiber-flattening-scalar-bound} and the choice of $R$ in
\eqref{eq:bundle-scale-choice},
\begin{equation}\label{eq:bundle-fiber-shortening}
 \begin{gathered}
 \Scal_{h,\weight}\geq\sigma^2/2,\qquad
 -\infty<\inf\weight\leq\weight\leq0,\\
 \|\widehat G-G\|_\infty\leq R/4,\qquad
 \max_{1\leq i\leq q}\|d_{\widetilde M}\widehat G_i\|_{h,\infty}
       \leq \varepsilon.
 \end{gathered}
\end{equation}
The metric $h$ is regular relative to $g$ in the sense of Definition \ref{def:regularMetric} and hence complete. The
smooth dependence in the uniform H\"older spaces used in
Corollary~\ref{cor:fiberFlatten} and compactness of $Y$ give
uniform bounds on all mixed fiber and parameter derivatives of
$h,\weight,\widehat G$ in local product charts.

The new map $\widehat G$ preserves the relative vector bundle.  Indeed,
consider the homotopy
\begin{equation}\label{eq:bundle-pullback-homotopy}
 F_s:=\bigl(p_Y,(1-s)G+s\widehat G\bigr)\big|_{\mathcal N_0},
 \qquad 0\leq s\leq1,\qquad F:=F_1.
\end{equation}
At $s=0$ this agrees with the map $F_0$ in \eqref{eq:compact-source-map},
since $G=\mathcal V$ on $\mathcal N_0$.
By \eqref{eq:bundle-compact-target} and \eqref{eq:bundle-collar-image},
each $F_s$ maps $\mathcal N_0$ into $\mathcal K_R$ and
$\mathcal N_{\mathrm{col}}$ into $A'_R$. On this boundary neighborhood, the map 
$F^*\beta_R$ identifies the bundle $F^*(E,\nabla^E)$ with the trivial bundle
and its product connection. Extending by this identification trivially outside of $\mathcal N_0$ gives
a bundle $E_F$ with connection on $(\widetilde M\times\widetilde Y)/\Gamma$
and an exterior trivialization $\beta$. Its relative class is
\begin{equation}\label{eq:bundle-global-relative-class}
 \xi:=[E_F,\underline{\C}^{N_R},\beta]
       \in K^0((\widetilde M\times\widetilde Y)/\Gamma).
\end{equation}
The homotopy gives $F^*\xi_R=F_0^*\xi_R$ relative to
$\mathcal N_{\mathrm{col}}$. Thus \eqref{eq:bundle-annular-class},
\eqref{eq:coordinate-perturbation-class}, and \eqref{eq:torsion-finite-realization}
give
\begin{equation}\label{eq:bundle-preserved-thom}
 \ch_c(\xi)=
 \begin{cases}
 b_R\tau,&\Gamma\text{ torsion-free},\\
 b_R\tau_\Gamma,&\Gamma\text{ with torsion}.
 \end{cases}
\end{equation}

Since $F=(p_Y,\widehat G)$ and $p_Y$ is constant on each fiber,
\eqref{eq:bundle-fiber-shortening} gives
\begin{equation}\label{eq:bundle-vertical-differential}
 d_{\widetilde M}F=(0,d_{\widetilde M}\widehat G),\qquad
 \|d_{\widetilde M}F\|_{h,\mathrm{op},\infty}\leq\varepsilon.
\end{equation}
On $\mathcal N_0$ the curvature is $R^{E_F}=F^*R^E$, and it vanishes
outside $\mathcal N_0$. Since $F(\mathcal N_0)\subset\mathcal K_R$,
taking the supremum over $h$-orthonormal vectors along the fiber $\widetilde M$ and using
\eqref{eq:bundle-target-curvature} gives
\begin{equation}\label{eq:bundle-vertical-curvature}
 \|R^{E_F}\|_{h,\infty}
 \leq B_R\,\|d_{\widetilde M}F\|_{h,\mathrm{op},\infty}^2
 \leq B_R\varepsilon^2.
\end{equation}

It remains to compare this estimate with the ordinary scalar curvature
in the Lichnerowicz formula. We apply the following conformal change on each fiber.

\begin{lemma}\label{lemma:final-conformal-change}
Let $(X^n,h)$ be complete, $n\geq2$, and let $\weight$ be smooth with
$-T\leq\weight\leq0$ for some $T<\infty$. Then
\begin{equation}\label{eq:final-conformal-metric}
 \bar h:=e^{2\weight/(n-1)}h
\end{equation}
is complete and 
\begin{equation}\label{eq:final-conformal-curvatures}
 \begin{aligned}
 \Scal_{\bar h}
 &=e^{-2\weight/(n-1)}
   \left(\Scal_{h,\weight}+\frac{|d\weight|_h^2}{n-1}\right)
\end{aligned}
\end{equation}
Moreover, for any Hermitian bundle $E\to X$ with unitary connection, we have
\[  |R^E|_{\bar h} =e^{-2\weight/(n-1)}|R^E|_h.
 \]
\end{lemma}
\begin{proof}
    Since $e^{-2T/(n-1)}h\leq\bar h\leq h$ and $h$ is complete, $\bar h$ is complete.
The conformal change formula of scalar curvature is 
\[
 e^{2\weight/(n-1)}\Scal_{\bar h}
 =\Scal_h-2\Delta_h\weight-\frac{n-2}{n-1}|d\weight|_h^2.
\]
It follows from the weighted scalar curvature formula \eqref{eq:intro-weighted-scalar} that 
\[  \Scal_{\bar h}
 =e^{-2\weight/(n-1)}
   \left(\Scal_{h,\weight}+\frac{|d\weight|_h^2}{n-1}\right). \] 
\end{proof}

On each fiber set
\begin{equation}\label{eq:bundle-conformal-metric}
 \bar h:=e^{2\weight/(n-1)}h.
\end{equation}
 By \eqref{eq:bundle-fiber-shortening},
\eqref{eq:bundle-vertical-curvature}, and our choice of $\varepsilon$
in \eqref{eq:bundle-final-curvature-choice}, the complete fiber metric
$\bar h$ satisfies
\begin{equation}\label{eq:bundle-conformal-positivity}
 \begin{aligned}
 \frac{\Scal_{\bar h}}4-\frac{n(n-1)}2|R^{E_F}|_{\bar h}
 &\geq e^{-2\weight/(n-1)}
     \left(\frac{\sigma^2}{8}-\frac{n(n-1)}2 B_R\varepsilon^2\right)\\
 &\geq\frac{\sigma^2}{16}.
 \end{aligned}
\end{equation}
Here the last inequality uses $\weight\leq0$. The lower bound on
$\weight$ ensures that $\bar h$ is uniformly equivalent to $h$.

\subsection{Vanishing of the relative family index}
\begin{proof}[Proof of Theorem~\ref{thm:main} when $M$ is spin]
 On each fiber $\widetilde M$ of the projection $p_Y\colon (\widetilde M \times \widetilde Y)/\Gamma \to Y$,
the Lichnerowicz formula gives
\begin{equation}\label{eq:fi-lichnerowicz}
 (D^{E_F})^2=\nabla^*\nabla+\frac{\Scal_{\bar h}}4
       +\mathcal R^{E_F},\qquad
 |\mathcal R^{E_F}|\le\frac{n(n-1)}2|R^{E_F}|_{\bar h}.
\end{equation}
By \eqref{eq:bundle-conformal-positivity},  Both the squares of the Dirac operators twisted by $E_F$ and the trivial bundle  are bounded below by $\sigma^2/16$.

It follows from the relative index theorem of Gromov-Lawson  that the corresponding relative
index  vanishes in $K^{-n}(Y)$ \cite[Section 13]{GLComplete}. Applying
the families index formula \cite{AtiyahSingerIV}, we obtain
\begin{equation}\label{eq:fi-relative-index-formula}
 0=\ch\operatorname{Ind}_{p_Y}(\xi)
   =(p_Y)_!\bigl(p_M^*\Ahat(TM)\cup\ch_c(\xi)\bigr).
\end{equation}

If $\Gamma$ is torsion-free, substitute $\ch_c(\xi)=b_R\tau$ from
\eqref{eq:bundle-preserved-thom} and apply Proposition~\ref{prop:top-duality}
to obtain
\begin{equation}\label{eq:bundle-family-index-zero}
 0=b_R\sum_{j=0}^{\lfloor n/4\rfloor}
       \PD_Y\!\left(f_*\bigl(\Ahat_j(TM)\cap[M]\bigr)\right).
\end{equation}
The summands have distinct degrees $N-n+4j$, so
$f_*(\Ahat_j(TM)\cap[M])=0$ for every $j$.
Since $u\simeq\bar u\circ\rho\circ f$, this proves \eqref{eq:main}.

If $\Gamma$ has torsion, we replace $\tau$ by $\tau_\Gamma$ as in Section \ref{subsec:torsion} and the same argument applies. This finishes the proof.
\end{proof}

\section{Positive scalar curvature on a bordism multiple}
\label{sec:bordism}

In this section, we prove that, for a closed connected spin manifold
of dimension at least five, all higher $\widehat A$-genera vanish
if and only if a positive integer multiple of its spin bordism
class over $B\Gamma$ has a representative with positive scalar
curvature. We also arrange that the representative is connected
and that its map to $B\Gamma$ induces an isomorphism on
fundamental groups.

\begin{theorem}[Positive scalar curvature on a bordism multiple]
\label{thm:bordism-criterion}
Let $M^n$ be closed, connected, and spin, with $n\ge5$. Set
$\Gamma:=\pi_1(M)$, and let $u:M\to B\Gamma$ classify the
universal cover. The following conditions are equivalent:
\begin{enumerate}[label=\textup{(\roman*)},leftmargin=*]
 \item All higher $\widehat A$-genera of $(M,u)$ vanish.
 \item For some integer $k>0$,
 \begin{equation}\label{eq:bordism-positive-multiple}
  k[M,u]\in\Omega_n^{\operatorname{Spin},+}(B\Gamma).
 \end{equation}
\end{enumerate}
The representative $(N,f)$ in \textup{(ii)} can be chosen
connected, with $f_*:\pi_1(N)\to\Gamma$ an isomorphism.
\end{theorem}

\begin{proof}
We first prove \textup{(i)}$\Rightarrow$\textup{(ii)} using the
Atiyah--Bott--Shapiro orientation
\begin{equation}\label{eq:bordism-spin-orientation}
 D_*:\Omega_n^{\operatorname{Spin}}(B\Gamma)
       \longrightarrow ko_n(B\Gamma),
\end{equation}
where $ko_n$ denotes connective real $K$-homology. The Chern character map 
\begin{equation}\label{eq:bordism-pontryagin-character}
 \operatorname{ch}\colon ko_n(B\Gamma)\otimes\Q
   \xrightarrow{\, \cong\, }
   \bigoplus_{0\le4j\le n}H_{n-4j}(B\Gamma;\Q)
\end{equation}
is an isomorphism and 
satisfies 
\[ \operatorname{ch}\bigl(D_*[M,u]\otimes1\bigr)=\mathcal A(M,u).\]
Here the Chern character denotes the Chern character of the corresponding complex $K$-homology class of a class in $ko_n(B\Gamma)$.
If \textup{(i)} holds, then $D_*[M,u]$ is torsion, and some integer
$k>0$ satisfies $D_*(k[M,u])=0$. Recall that the spin bordism theorem of
Jung and Stolz implies 
\begin{equation}\label{eq:bordism-psc-kernel}
 \ker D_*\subseteq\Omega_n^{\operatorname{Spin},+}(B\Gamma);
\end{equation}
see \cite[Theorem 3.7 and its proof]{RS}.
This proves \textup{(ii)}.

Conversely, let $(N,f)$ be a positive-scalar-curvature
representative of $k[M,u]$. The restriction of $f$ to each
connected component factors up to homotopy through the
classifying map of that component. Theorem~\ref{thm:main} therefore implies that all higher $\widehat A$-genera of $(N,f)$ vanish. By bordism invariance and additivity of higher $\widehat A$-genera,
we know that all higher $\widehat A$-genera of $(M,u)$ vanish, because the coefficients are rational.
This  proves \textup{(i)}.

It remains to arrange the fundamental group of the
representative. Join its components by connected sums over
$B\Gamma$; if the representative is empty, start with the
round $\mathbb S^n$ and the constant map. Add finitely many
summands $\mathbb S^1\times\mathbb S^{n-1}$ whose maps factor
through the first factor and represent generators of $\Gamma$.
Each such summand bounds $\mathbb S^1\times D^n$ over $B\Gamma$,
so the bordism class is unchanged and $f_*$ is now surjective.
Since $\pi_1(N)$ and $\Gamma$ are finitely presented, its kernel
is finitely normally generated. Represent these generators by
disjoint embedded circles and perform surgeries with framings
for which the spin structure extends. Their images in
$B\Gamma$ are nullhomotopic, so $f$ extends over the surgery
traces. These surgeries preserve the bordism class and make
$f_*$ an isomorphism. The connected sums and circle surgeries
have codimensions $n$ and $n-1$, respectively, so positive
scalar curvature is preserved by the Gromov--Lawson surgery
theorem \cite[Theorem A]{GL}. The resulting manifold
is connected, as required.
\end{proof}

\section{Stable existence of positive scalar curvature and the Dirac class vanishing }
\label{sec:proper-dirac}

In this section, we prove an integral vanishing result in real $K$-homology of the Dirac class  on the classifying space for proper actions and prove that this vanishing is a necessary and sufficient condition for existence of positive scalar curvature after Bott stabilization. See Theorem \ref{thm:proper-completion-criterion} below for the precise statement. 

Let $M^n$ be a closed connected spin manifold, set
$\Gamma=\pi_1(M)$, and let $u\colon M\to B\Gamma$ classify its
universal cover. Write $\underline E\Gamma$ for the classifying
space for proper $\Gamma$-actions. There is a natural map $E\Gamma \to \underline E\Gamma$. We denote the induced classifying map from $\widetilde M$ to $\underline E\Gamma$ by  
\[ \widetilde u\colon \widetilde M \to \underline E\Gamma. \]
We denote the corresponding $KO$ class of the $\Gamma$-equivariant Dirac operator $\widetilde D$ on $\widetilde M$ by
\begin{equation}\label{eq:proper-comparison}
 \widetilde u_*[D_{\widetilde M}]
 \in KO_n^\Gamma(\underline E\Gamma).
\end{equation}
Here $KO_n^\Gamma$ denotes the equivariant real $K$-homology.
For torsion-free $\Gamma$, we have $KO_n^\Gamma(\underline E\Gamma) = KO_n^\Gamma(E\Gamma) = KO_n(B\Gamma)$, so the above class $\widetilde u_*[D_{\widetilde M}]$ coincides with the $KO$ class of the Dirac operator $D$ of $M$ in $KO_n(B\Gamma)$ in this case.

\begin{theorem}\label{thm:proper-completion-criterion}
Let $M^n$ be a closed connected spin manifold with  $\pi_1(M) = \Gamma$, and let $u\colon M\to B\Gamma$
classify its universal cover. Let $B$ be a Bott manifold, that is, a closed simply connected
spin manifold of dimension $8$ with $\Ahat(B)=1$. Then $\widetilde u_*[D_{\widetilde M}]=0$ in $KO_n^\Gamma(\underline E\Gamma)$ if and only if $M\times B^k$ admits positive scalar curvature for some $k\geq  0$.
\end{theorem}

The proof follows the same strategy of
Theorem~\ref{thm:main}. We will mainly focus on the modifications needed for proving Theorem \ref{thm:proper-completion-criterion}.

\subsection{A proper spin parameter manifold}
\label{subsec:proper-spin-parameter}

The first modification we need is to replace the parameter space $\widetilde Y$ from Section \ref{sec:compact-pairing} by an appropriate parameter space that carries a proper cocompact $\Gamma$-action. Recall that $P_\Lambda$ is the Rips complex defined in  Section \ref{subsec:probability}.

\begin{lemma}\label{lemma:proper-spin-retract}
There are a smooth proper cocompact $\Gamma$-manifold
$\widetilde Y$ without boundary and $\Gamma$-maps
\begin{equation}\label{eq:proper-parameter-retract}
 \widetilde e\colon P_\Lambda\hookrightarrow\widetilde Y,
 \qquad\widetilde\rho\colon\widetilde Y\to P_\Lambda,
 \qquad\widetilde\rho\circ\widetilde e=\Id.
\end{equation}
We may arrange that $\dim\widetilde Y$ is divisible by eight
and that $T\widetilde Y$ has a $\Gamma$-equivariant spin structure.
Moreover, $\widetilde Y$ has finite proper $\Gamma$-CW homotopy type.
\end{lemma}

\begin{proof}
Note that $P_\Lambda$ is a finite proper
$\Gamma$-CW complex, meaning that it has finitely many orbits
of cells. There is a
rank-$r$ complex $\Gamma$-vector bundle $E\to P_\Lambda$
whose fiber at each point is a positive multiple of the regular
representation of its stabilizer \cite[Corollary~2.8]{LOCompletion}. In particular, these stabilizer representations
are faithful. Equip this bundle $E$ an $\Gamma$-invariant
Hermitian metric and denote its unitary frame bundle by $F$. The action of $\Gamma$ on $E$
induces an action on $F$, which commutes with the left $U(r)$-action on $F$.  Both actions are free.

The quotient $F/\Gamma$ is a compact finite $U(r)$-CW complex. Each $\Gamma$-cell $\Gamma/H\times D^j$ of $P_\Lambda$
gives a $U(r)$-cell $U(r)/H\times D^j$ in $F/\Gamma$, where
$H$ is identified with a subgroup of $U(r)$ through its faithful
representation on the bundle fiber.

Let us now thicken $F/\Gamma$ to a compact smooth $U(r)$-manifold with
boundary that admits an equivariant retraction onto $F/\Gamma$.
By Mostow's embedding theorem
\cite[Theorem~6.1]{MostowEmbedding}, we may identify $F/\Gamma$
with a closed invariant subset of a finite-dimensional orthogonal
representation $V$ of $U(r)$. Since $F/\Gamma$ is a finite
$U(r)$-CW complex, it follows from 
\cite[Corollary~12.4]{MurayamaANR}  that there exists a $U(r)$-invariant open
neighborhood $\mathcal N$ of $F/\Gamma$ in $V$ and a  $U(r)$-equivariant retraction
\[
 \rho\colon \mathcal N\longrightarrow F/\Gamma,
 \qquad \rho|_{F/\Gamma}=\operatorname{id}.
\]
Choose a smooth $U(r)$-invariant approximation of the distance function from
$F/\Gamma$. A sufficiently small regular level set gives a
compact $U(r)$-invariant smooth manifold with boundary $W$ satisfying
\[
 F/\Gamma\subset\operatorname{int}(W)\subset W\subset \mathcal N.
\]
The restriction $\rho|_W$ is the desired equivariant retraction.

Let $\widetilde W \to W$ be the pullback  $\Gamma$-covering space of $F\to F/\Gamma$ induced by the retraction map $\rho|_W\colon W \to F/\Gamma$.  Set
\begin{equation}\label{eq:proper-frame-thickening}
 \widetilde Y_0:=\widetilde W/U(r).
\end{equation}
 The lifted
$U(r)$-action on $\widetilde W$ is smooth and free, so $\widetilde Y_0$ is smooth.
The $\Gamma$-action on $\widetilde Y_0$ is proper and
$\widetilde Y_0/\Gamma=W/U(r)$ is compact. The inclusion of $F$ in $\widetilde W$ 
and the retraction of $\widetilde W$ onto $F$ induce a retraction of
$\widetilde Y_0$ onto $P_\Lambda=F/U(r)$.

Let $\widetilde Y_1$ be the double of $\widetilde Y_0$, of
dimension $m$. We view $P_\Lambda = F/U(r)$ as a subspace of $\widetilde Y_1$ through its inclusion in one copy of $\widetilde Y_0$. Composing the fold map
$\widetilde Y_1\to\widetilde Y_0$ with the retraction
$\widetilde Y_0\to P_\Lambda$ gives a $\Gamma$-equivariant
retraction of $\widetilde Y_1$ onto $P_\Lambda$. Choose a $\Gamma$-invariant Riemannian metric on
$\widetilde Y_1$ and define the unit sphere bundle
\begin{equation}\label{eq:proper-spin-parameter}
 \widetilde Y:=
 \mathbb S\bigl((T\widetilde Y_1)^{\oplus7}\oplus\R\bigr),
 \textup{ with the projection map }
 \pi\colon\widetilde Y\longrightarrow\widetilde Y_1.
\end{equation} 
The positive unit vector in the trivial line bundle defines
a $\Gamma$-equivariant section of $\pi$. This section includes
$P_\Lambda$ in $\widetilde Y$, and composing $\pi$ with the
retraction $\widetilde Y_1\to P_\Lambda$ gives a
$\Gamma$-equivariant retraction $\widetilde Y\to P_\Lambda$.

We have $\dim\widetilde Y=8m$ and an $\Gamma$-equivariant bundle  isomorphism
\begin{equation}\label{eq:proper-spin-stable-tangent}
 T\widetilde Y\oplus\R
 \cong\pi^*\bigl((T\widetilde Y_1)^{\oplus8}\oplus\R\bigr).
\end{equation}
Note that the diagonal
homomorphism $O(m)\to SO(8m)$ lifts to
$\operatorname{Spin}(8m)$. Applying this lift to the orthonormal
frame bundle of $T\widetilde Y_1$ gives a spin structure on
$(T\widetilde Y_1)^{\oplus8}$. Since the $\Gamma$-action on the
frame bundle commutes with the right $O(m)$-action, it induces
an action on the spin frame bundle. Thus the bundle $(T\widetilde Y_1)^{\oplus8}$ admits a
$\Gamma$-equivariant spin structure. Consequently,  by
\eqref{eq:proper-spin-stable-tangent}, $T\widetilde Y$ admits a $\Gamma$-equivariant spin structure. 
Finally, a $\Gamma$-equivariant triangulation on $\widetilde Y$ 
 gives the asserted finite proper
$\Gamma$-CW homotopy type.
\end{proof}

\subsection{A vanishing criterion in equivariant \texorpdfstring{$KO$}{KO}-theory}
\label{subsec:proper-completion}
We will use the following lemma (Lemma \ref{lemma:proper-completion-detection}) to prove the vanishing of certain
equivariant $KO$-homology classes in
Theorem~\ref{thm:proper-completion-criterion}. The lemma is formulated
in equivariant $KO$-theory. For the manifold $\widetilde Y$
of Lemma~\ref{lemma:proper-spin-retract}, equivariant Poincar\'e duality
converts the conclusion of Lemma \ref{lemma:proper-completion-detection} into the required $KO$-homology vanishing.

Let $\widetilde Y$ be a $\Gamma$-space of finite proper
$\Gamma$-CW homotopy type (for example, the space $\widetilde Y$ from Lemma \ref{lemma:proper-spin-retract}), and set
$Y_\Gamma:=(\widetilde Y\times E\Gamma)/\Gamma$. For each finite
subcomplex $K\subset Y_\Gamma$, let
$\pi_K\colon\widetilde K\to K$ be the pullback $\Gamma$-cover
induced by $\widetilde Y\times E\Gamma\to Y_\Gamma$.
View $\widetilde K$ as the inverse image of $K$ in
$\widetilde Y\times E\Gamma$, and let
$\widetilde r_K\colon\widetilde K\to\widetilde Y$ be the
restriction of the first projection.

Since $\pi_K$ is a free $\Gamma$-cover, the map
$\pi_K^*\colon KO^j(K)\to KO_\Gamma^j(\widetilde K)$ is an
isomorphism for every $j\in\Z$, where $KO_\Gamma^j$ denotes
equivariant real $K$-theory. Define
\begin{equation}\label{eq:proper-finite-borel-comparison}
 c_K:=(\pi_K^*)^{-1}\circ\widetilde r_K^*\colon
       KO_\Gamma^j(\widetilde Y)\longrightarrow KO^j(K).
\end{equation}

\begin{lemma}\label{lemma:proper-completion-detection}
Let $\widetilde Y$ have finite proper $\Gamma$-CW homotopy type,
and let $j\in\Z$. Define the ideal
\begin{equation}\label{eq:proper-rank-zero-ideal}
 I:=\left\{\beta\in KO_\Gamma^0(\widetilde Y):
       \operatorname{rank}(\beta_y)=0
       \text{ for every }y\in\widetilde Y\right\}.
\end{equation}
Here, if $\beta=[E]-[F]$ for $\Gamma$-equivariant vector
bundles $E,F$, its ordinary rank at $y$ is
\begin{equation}\label{eq:proper-ordinary-rank}
 \operatorname{rank}(\beta_y):=\dim_{\R}E_y-\dim_{\R}F_y.
\end{equation}
Suppose $\alpha\in KO_\Gamma^j(\widetilde Y)$ satisfies\footnote{$I^s\alpha$ is a $KO_\Gamma^0(\widetilde Y)$-submodule of $KO_\Gamma^j(\widetilde Y)$. }
$I^s\alpha=0$ for some integer $s\ge1$. If $c_K(\alpha)=0$ for every
finite subcomplex $K\subset Y_\Gamma$, then $\alpha=0$.
\end{lemma}

\begin{proof}
Choose a CW model for $Y_\Gamma$ with finite skeleta and set
\begin{equation}\label{eq:proper-finite-borel-skeleta}
 K_k:=Y_\Gamma^{(k)},\qquad c_k:=c_{K_k},\qquad
 A:=KO_\Gamma^j(\widetilde Y).
\end{equation}

In the notation of \cite[Theorem~6.5]{LOCharacters}, take
\begin{equation}\label{eq:proper-completion-data}
 F=\R,\qquad G=\Gamma,\qquad \mathcal F=\{1\},\qquad
 X=Z=\widetilde Y,\qquad f=\Id_{\widetilde Y}.
\end{equation}
Here $F$ is the coefficient field and $\mathcal F$ is the family
consisting of the trivial subgroup, so $E_{\mathcal F}(\Gamma)=E\Gamma$.
The ideal  in \cite[Theorem~6.5]{LOCharacters} is given by
\begin{equation}\label{eq:proper-completion-ideal}
 \begin{gathered}
 I^{\R}_{\{1\},\widetilde Y}
 =\ker\!\left(KO_\Gamma^0(\widetilde Y)\longrightarrow
                   \prod_{y\in\widetilde Y^{(0)}}\Z\right),\\
 \beta\mapsto 
       \bigl(\operatorname{rank}(\beta_y)\bigr)_{y\in\widetilde Y^{(0)}}
 \end{gathered}
\end{equation}
where $\widetilde Y^{(0)}$ is the zero-skeleton. This coincides with the ideal  
$I$ from \eqref{eq:proper-rank-zero-ideal}. By
\cite[Theorem~6.5]{LOCharacters}, there is  an isomorphism of
inverse systems in the category of pro-groups,
\begin{equation}\label{eq:proper-completion-isomorphism}
 \{A/I^{k+1}A\}_{k\ge0}
 \longrightarrow\{KO^j(K_k)\}_{k\ge0},
\end{equation}
induced by the maps $c_k\colon KO_\Gamma^j(\widetilde Y)\longrightarrow KO^j(K_k)$. Fix $r\ge1$, and let
$q_r\colon A\to A/I^rA$ be the quotient map. The inverse of
\eqref{eq:proper-completion-isomorphism} gives, for sufficiently
large $k$, a homomorphism
\begin{equation}\label{eq:proper-completion-factorization}
 h_{r,k}\colon KO^j(K_k)\longrightarrow A/I^rA
 \textup{ such that } h_{r,k}\circ c_k=q_r.
\end{equation}
Consequently,
\begin{equation}\label{eq:proper-finite-completion-kernel}
 \ker c_k\subseteq\ker q_r=I^rA.
\end{equation}
Since $K_k$ is finite,  $c_k(\alpha)=0$ by hypothesis of the lemma,
and hence $q_r(\alpha)=0$. As $r$ is arbitrary,
\begin{equation}\label{eq:proper-completion-kernel}
 \alpha\in\bigcap_{r\ge1}I^rA.
\end{equation}

Note that 
$R_Y:=KO_\Gamma^0(\widetilde Y)$ and $A$ are finitely generated
abelian groups. Thus $R_Y$ is noetherian and $A$ is a finite
$R_Y$-module. By applying Artin--Rees
\cite[Corollary~10.10]{AtiyahMacdonald} to $R_Y\alpha\subset A$, there exists some integer $c_0\ge0$ such that 
\begin{equation}\label{eq:proper-artin-rees}
 I^kA\cap R_Y\alpha = I^{k-c_0}\bigl(I^{c_0}A\cap R_Y\alpha\bigr) \subseteq I^{k-c_0}(R_Y\alpha)=0,
\end{equation}
for all $k\ge c_0+s$, where the last equality follows from $I^s \alpha=0$. Equation
\eqref{eq:proper-completion-kernel} implies that  $\alpha\in I^kA\cap R_Y\alpha$,
so $\alpha=0$.
\end{proof}

\subsection{Proof of Theorem \ref{thm:proper-completion-criterion}}
\label{subsec:proper-vanishing}
Let us now prove Theorem \ref{thm:proper-completion-criterion}.
\begin{proof}[Proof of Theorem~\ref{thm:proper-completion-criterion}]
We divide the proof into several steps. For simplicity, let us first assume that $M$ has positive scalar curvature. 

\textbf{Expressing $KO$-class of the Dirac operator as a relative family index.}
Choose $g$ with $\Scal_g\ge\sigma^2>0$, and choose $R$ as in
\eqref{eq:bundle-scale-choice}. Set $\Lambda=100R$, and let
$\widetilde Y^N$ be the smooth proper cocompact $\Gamma$-manifold
with equivariant spin structure supplied by
Lemma~\ref{lemma:proper-spin-retract}, where $N = \dim \widetilde Y$.
Using $\prob\colon\widetilde M\to P_{s_*}$ from
\eqref{eq:smooth-rips-map}, define
\begin{equation}\label{eq:proper-completion-family-class}
 \widetilde f:=\widetilde e\circ\prob\colon
       \widetilde M\to\widetilde Y,
 \qquad \alpha:=\widetilde f_!(1)\in KO_\Gamma^{N-n}(\widetilde Y).
\end{equation}
Here $\widetilde f_!$ is the pushforward map in equivariant real
$K$-theory, and $1$ denotes the class of the trivial real line
bundle on $\widetilde M$. Note that  $\widetilde f_!$ can be defined by applying equivariant spin
Poincar\'e duality on $\widetilde M$, pushing forward by
$\widetilde f_*$ in real $K$-homology, and applying inverse
Poincar\'e duality on $\widetilde Y$. In particular, we have 
\begin{equation}\label{eq:proper-dirac-poincare-duality}
 \alpha\cap[D_{\widetilde Y}]
       =\widetilde f_*[D_{\widetilde M}]
       \quad\text{in }KO_n^\Gamma(\widetilde Y).
\end{equation}

To express $\alpha$ as a relative family index, consider the space 
\begin{equation}\label{eq:proper-completion-graph}
 \Sigma:=\{(\mathbf t,\widetilde e(\mathbf t)):
                          \mathbf t\in P_\Lambda\}
       \subset P_\Lambda\times\widetilde Y.
\end{equation}
A neighborhood of $\Sigma$ is isomorphic to a neighborhood of the zero section in
$\widetilde e^*T\widetilde Y$ under the expoential map. 
The $\Gamma$-equivariant spin structure on $\widetilde e^*T\widetilde Y$ defines the real Thom class
\begin{equation}\label{eq:proper-equivariant-thom-class}
 \Theta_\Sigma\in KO_\Gamma^N
 \bigl(P_\Lambda\times\widetilde Y,
       (P_\Lambda\times\widetilde Y)\setminus\Sigma\bigr).
\end{equation}
The pullback $\tau:=(\prob\times\Id_{\widetilde Y})^*\Theta_\Sigma$
is the corresponding Thom class of $\widetilde M$ in $\widetilde M \times \widetilde Y$, where $\widetilde M$ is viewed as a subspace  $\widetilde M \times \widetilde Y$ via the embedding $\Id_{\widetilde M}\times \widetilde f$. The support of $\tau$ is
proper over $\widetilde Y$ and compact modulo $\Gamma$. Let $p_Y\colon\widetilde M\times\widetilde Y\to\widetilde Y$ be the projection onto $\widetilde Y$. It follows from Poincar\'e duality that 
\begin{equation}\label{eq:proper-completion-duality}
\alpha=(p_Y)_!\tau 
\end{equation}

\textbf{Realizing pullbacks of $\alpha$ as family indices over closed manifolds.}
Let $r\colon Z\to Y_\Gamma$ be a map from a closed smooth manifold $Z$.
Pulling back the cover $\widetilde Y\times E\Gamma\to Y_\Gamma$ along $r$
gives a free $\Gamma$-cover $\pi_Z\colon\widetilde Z\to Z$ and an equivariant map
\begin{equation}\label{eq:proper-free-parameter-cover}\widetilde r\colon\widetilde Z\to\widetilde Y.
\end{equation}
Define
\begin{equation}\label{eq:proper-borel-comparison}
 \begin{gathered}
 c_r:=(\pi_Z^*)^{-1}\circ\widetilde r^*\colon
       KO_\Gamma^{N-n}(\widetilde Y)\longrightarrow KO^{N-n}(Z).
 \end{gathered}
\end{equation}
where $\widetilde r^*\colon KO_\Gamma^{N-n}(\widetilde Y)
       \to KO_\Gamma^{N-n}(\widetilde Z)$ is induced by $\widetilde r$ and $
 \pi_Z^*\colon KO^{N-n}(Z)
       \xrightarrow{\cong}KO_\Gamma^{N-n}(\widetilde Z)$
is an isomorphism, because $\pi_Z$ is a free
$\Gamma$-cover.

We will prove that $c_r(\alpha)=0$ for every such $r\colon Z\to Y_\Gamma$.
We may replace $\widetilde r$ by a homotopic smooth equivariant
map. Pull back $\Theta_\Sigma$ along
$\Id_{P_\Lambda}\times\widetilde r\colon P_\Lambda \times \widetilde 
Z \to P_\Lambda \times \widetilde Y$ and descend to the free
quotient $(P_\Lambda\times\widetilde Z)/\Gamma$. We obtain 
\[ \Theta_{\Sigma,Z}\in KO_\Gamma^N
 \bigl((P_\Lambda\times\widetilde Z)/\Gamma,
       (P_\Lambda\times\widetilde Z)/\Gamma\setminus\Sigma_Z\bigr) \]
where 
\begin{equation}\label{eq:proper-parameter-thom-support}
 \Sigma_Z:=\{[\mathbf t,z]\in(P_\Lambda\times\widetilde Z)/\Gamma:
                      \widetilde r(z)=\widetilde e(\mathbf t)\}.
\end{equation}
 Define
\begin{equation}\label{eq:proper-parameter-base-change}
 \begin{gathered}
 \Phi_\prob\colon(\widetilde M\times\widetilde Z)/\Gamma
       \to(P_\Lambda\times\widetilde Z)/\Gamma \textup{ by } \Phi_\prob([x,z])=[\prob(x),z],\\
 p_Z\colon(\widetilde M\times\widetilde Z)/\Gamma\to Z
 \textup{ by } p_Z([x,z])=\pi_Z(z), \\
 \qquad\textup{ and }\tau_Z:=\Phi_\prob^*\Theta_{\Sigma,Z}.
 \end{gathered}
\end{equation}

By the above construction, we have 
\begin{equation}\label{eq:proper-base-change-index}
 c_r(\alpha)=(p_Z)_!\tau_Z\in KO^{N-n}(Z).
\end{equation}

\textbf{Vanishing of the pulled-back indices by metric deformation.}
In Section~\ref{subsec:distance-coordinates}, replace the parameter
cover $\pi_Y\colon\widetilde Y\to Y$ by
$\pi_Z\colon\widetilde Z\to Z$, and the map
$\widetilde\rho\colon\widetilde Y\to P_\Lambda$ by
$\widetilde\rho\circ\widetilde r\colon\widetilde Z\to P_\Lambda$.
The maps in \eqref{eq:mapV} and
\eqref{eq:probability-comparison-map} then become
\begin{equation}\label{eq:proper-parameter-distance-map}
 \begin{gathered}
 V\colon(P_\Lambda\times\widetilde Z)/\Gamma\longrightarrow\R^q,\\
 \mathcal V:=V\circ\Phi_\prob\colon
       (\widetilde M\times\widetilde Z)/\Gamma\longrightarrow\R^q,
 \end{gathered}
\end{equation}
where $\Phi_\prob$ is defined in
\eqref{eq:proper-parameter-base-change}.
In Lemmas~\ref{lemma:coordinate-return-map} and
\ref{lemma:coordinate-thom-pullback} and
Proposition~\ref{prop:compact-pairing}, replace $Y\times\R^q$
by $Z\times\R^q$ and use
$\Sigma_Z,\Theta_{\Sigma,Z},\tau_Z$ in place of
$\Sigma,\Theta_\Sigma,\tau$, respectively.
On $\Sigma_Z$ from \eqref{eq:proper-parameter-thom-support}, the identity
$\widetilde\rho(\widetilde r(z))=\mathbf t$ gives the same
support bound as in \eqref{eq:profile-support-bound}.
The construction gives the relative class
\begin{equation}\label{eq:proper-parameter-relative-class}
 \psi^*\Theta_{\Sigma,Z}\in KO^N(\mathcal D,A_R),
 \qquad A_R\subset\mathcal D\subset Z\times\R^q,
\end{equation}
where $(\mathcal D,A_R)$ and $\psi$ are constructed as in
\eqref{eq:compact-coordinate-domain} and \eqref{eq:compact-domain-map}
but with  $\widetilde Z$ in place of $\widetilde Y$.
Since $N$ is a multiple of $8$,  Bott periodicity allows
us to represent $\psi^*\Theta_{\Sigma,Z}$, near the compact target set, by a relative
pair of real vector bundles. The
homotopies in \eqref{eq:relative-pairing-homotopy} and
\eqref{eq:coordinate-perturbation-homotopy} preserve its pullback
$\tau_Z$ in real $K$-theory throughout the deformation.

The bound \eqref{eq:bundle-coordinate-derivative} is independent
of $Z$, and the curvature loss in Theorem~\ref{thm:an-flattening}
is independent of $q$. Thus $R$, $\widetilde Y$, and $\alpha$ remain
fixed as $Z$ varies. For each $Z$, fix the target bundle
connection and then choose a  sufficiently
small  $\varepsilon$. In the argument of Section~\ref{sec:bundle-comparison},
replace $p_Y\colon(\widetilde M\times\widetilde Y)/\Gamma\to Y$
by $p_Z\colon(\widetilde M\times\widetilde Z)/\Gamma\to Z$
from \eqref{eq:proper-parameter-base-change} and use the  above 
relative bundle pair representing $\tau_Z$. The same argument of Section~\ref{sec:bundle-comparison} implies that the corresponding relative index vanishes. Consequently, 
\begin{equation}\label{eq:proper-parameter-index-zero}
 c_r(\alpha)=(p_Z)_!\tau_Z=0.
\end{equation}

\textbf{Vanishing of the $KO$ class.}
Every finite subcomplex $K\subset Y_\Gamma$ is a homotopy retract
of a closed smooth manifold $Z$. For example, replace $K$ by a homotopy
equivalent finite simplicial complex, embed it in Euclidean space,
and double a smooth regular neighborhood. Apply
\eqref{eq:proper-parameter-index-zero} to the composite
$Z\to K\hookrightarrow Y_\Gamma$. Pulling back along the
corresponding map $K\to Z$ and using homotopy invariance gives
$c_K(\alpha)=0$, where $c_K$ is defined in
\eqref{eq:proper-finite-borel-comparison}.

It remains to verify the other hypothesis of
Lemma~\ref{lemma:proper-completion-detection}. Let $I$ be the ideal
defined in \eqref{eq:proper-rank-zero-ideal}. Since $\Gamma$ acts
freely on $\widetilde M$, the pullback
\begin{equation}\label{eq:proper-augmentation-pullback}
 \widetilde f^*\colon KO_\Gamma^0(\widetilde Y)
       \to KO_\Gamma^0(\widetilde M)\cong KO^0(M)
\end{equation}
sends $I$ into the rank-zero ideal $J\subset KO^0(M)$.
For a finite triangulation of $M$, let $M^{(p)}$ denote its
$p$-skeleton and define the skeletal filtration by
\begin{equation}\label{eq:proper-skeletal-filtration}
 F^pKO^0(M):=\ker\!\left(KO^0(M)\longrightarrow
                              KO^0(M^{(p-1)})\right),\qquad p\ge1.
\end{equation}
Restriction to the vertices keeps track of the rank, so $J=F^1KO^0(M)$.
The filtration is multiplicative,
$F^pKO^0(M)\cdot F^qKO^0(M)\subseteq F^{p+q}KO^0(M)$, cf. \cite[Section~2.6, formula~(5)]{AtiyahHirzebruch}.
Since $M^{(n)}=M$, we obtain
\begin{equation}\label{eq:proper-rank-ideal-nilpotence}
 J^{n+1}\subseteq F^{n+1}KO^0(M)=0.
\end{equation}
Since $\alpha=\widetilde f_!(1)$, it follows that 
\begin{equation}\label{eq:proper-nilpotent-family-class}
 \beta\alpha
 =\beta\,\widetilde f_!(1)
 =\widetilde f_!(\widetilde f^*\beta)
 =0,
 \qquad \forall \beta\in I^{n+1},
\end{equation}
where the last equality follows from
$\widetilde f^*\beta\in J^{n+1}=0$.
Together with $c_K(\alpha)=0$ for every finite subcomplex $K$, this proves
$\alpha=0$ by Lemma~\ref{lemma:proper-completion-detection}. Equation
\eqref{eq:proper-dirac-poincare-duality} gives
$\widetilde f_*[D_{\widetilde M}]=0$. Pushing forward along
$\widetilde\rho$ and a classifying map
$P_\Lambda\to\underline E\Gamma$, and using
$\widetilde\rho\circ\widetilde f=\prob$, yields
\begin{equation}\label{eq:proper-equivariant-vanishing}
 \widetilde u_*[D_{\widetilde M}]=0
       \quad\text{in }KO_n^\Gamma(\underline E\Gamma).
\end{equation}

\textbf{Conclusion.}
Let $b:=\operatorname{ind}_{\R}(D_B)\in KO_8(\mathrm{pt})$
be the real Bott element. Since $B$ is simply connected, the
universal cover of $M\times B^k$ is $\widetilde M\times B^k$.
The product formula gives
\begin{equation}\label{eq:proper-stable-product}
 (\widetilde u\circ\operatorname{pr}_{\widetilde M})_*
       [D_{\widetilde M\times B^k}]
 =b^k\widetilde u_*[D_{\widetilde M}]
       \quad\text{in }KO_{n+8k}^\Gamma(\underline E\Gamma),
\end{equation}
where $\operatorname{pr}_{\widetilde M}$ is the projection onto
$\widetilde M$. If $M\times B^k$ has positive scalar curvature,
the left side vanishes by the preceding argument. Since $b$ is
invertible, \eqref{eq:proper-equivariant-vanishing} follows.

For the converse, we have 
\begin{equation}\label{eq:proper-stolz-kernel}
 \ker j_{\Gamma,n}\subseteq\operatorname{Pos}KO_n(B\Gamma).
\end{equation}
where the map $j_{\Gamma,n}$ is 
\begin{equation}\label{eq:proper-kernel-comparison}
 j_{\Gamma,n}:KO_n(B\Gamma)\cong KO_n^\Gamma(E\Gamma)
       \longrightarrow KO_n^\Gamma(\underline E\Gamma).
\end{equation}
The proof of \eqref{eq:proper-stolz-kernel} is outlined in  \cite[pp.~25--27, proofs of Theorems~3.10 and~3.11]{StolzProper}. See Appendix~\ref{app:proper-stolz-kernel} for more details. 

The map $j_{\Gamma,n}$ in \eqref{eq:proper-kernel-comparison} sends
$u_*[D_M]$ to
$\widetilde u_*[D_{\widetilde M}]$. If the latter vanishes, then
$u_*[D_M]\in\operatorname{Pos}KO_n(B\Gamma)$. The spin bordism
criterion \cite[Corollary~4.5]{RS} now gives a metric of positive
scalar curvature on $M\times B^k$ for some $k\ge0$. When $n<5$,
first take a Bott product to reach dimension at least five.
This proves Theorem~\ref{thm:proper-completion-criterion}.
\end{proof}

\appendix
\section{Higher
\texorpdfstring{$\widehat A$}{A-hat}-genera vanishing
for spin universal cover}
\label{app:universal-spin}

In this appendix, we prove Theorem~\ref{thm:main} in the
general case where only the universal cover $\widetilde M$
is spin. Following Rosenberg's construction
\cite[Section~3(B), pp.~209--211]{Rosenberg1983}, we tensor
the lifted spinor bundle with twisted group $C^*$-algebra
coefficients so that the tensor product carries a genuine
$\Gamma$-action.

Let $
    Z=(\widetilde M\times\widetilde Y)/\Gamma $
be the total space of the family over $Y$.
We adapt the proof of Section~\ref{sec:bundle-comparison} as follows:
we introduce twisted group $C^*$-algebra coefficients,
use a numerical relative index on $Z$, and enlarge the
metric in the parameter directions.
The tensor product described above defines a Clifford
bundle on $Z$, on which the corresponding Dirac operator
acts. Locally, the coefficient factor carries the trivial
connection and therefore contributes no additional
curvature term to the Lichnerowicz formula. We apply the canonical trace to the relative index of the
Dirac operators on $Z$ to obtain a numerical relative
index formula that encodes the higher $\widehat A$-genera
of $M$. We first apply the deformation technique from Section~\ref{sec:bundle-comparison}
to enlarge the metrics along the fibers $\widetilde M$
and make the twisting curvature small in the fiber
directions. We then enlarge the metric in the parameter
directions so that the twisting curvature is small in
all directions on $Z$, while preserving a positive
weighted scalar-curvature bound. 
After a conformal change, the Lichnerowicz formula
shows that both Dirac operators are uniformly invertible,
so their relative index vanishes. The numerical index
formula then proves the vanishing of the higher
$\widehat A$-genera of $M$ when only its universal cover
is spin.

\subsection{The relative class for the numerical index}

In this subsection, we construct a compactly supported
relative complex $K$-theory class whose Chern character
incorporates a prescribed cohomology class from $B\Gamma$,
so that the associated numerical relative index encodes
the corresponding higher $\widehat A$-genus.

We first fix $j$ with $0\le4j\le n$ and
$c\in H^{n-4j}(B\Gamma;\Q)$. We incorporate $c$ into the relative
twisting class so that the numerical index on the total space
encodes $\langle\Ahat_j(TM)\cup u^*c,[M]\rangle$.
Choose $R$ as in \eqref{eq:bundle-scale-choice} and construct
a connected parameter manifold $Y$ of sufficiently large dimension
$N$ with $N\equiv n\pmod2$. Write $Z$ for the total space of the
projection $p_Y$ in \eqref{eq:diagonal-projections}, so that
\begin{equation}\label{eq:us-total-space}
 Z:=(\widetilde M\times\widetilde Y)/\Gamma,\qquad
 n_Z:=\dim Z=n+N\ge4.
\end{equation}
Thus $Z$ is even-dimensional. Pull $c$ back to $Y$ by setting
\begin{equation}\label{eq:us-testing-class}
 c_Y:=
 \begin{cases}
 (\bar u\circ\rho)^*c,&\Gamma\text{ torsion-free},\\
 (u_O\circ\rho)^*c,&\Gamma\text{ with torsion},
 \end{cases}
 \qquad c_Y\in H^{n-4j}(Y;\Q).
\end{equation}

Let $q_Y\colon(P_\Lambda\times\widetilde Y)/\Gamma\to Y$ be the
projection. If $\Gamma$ is torsion-free, use the rational Thom classes
$\Theta_\Sigma$ and $\tau$ determined by the orientations in
\eqref{eq:section-thom} and \eqref{eq:graph-thom-evaluation}.
Apply Lemma~\ref{lemma:relative-twisting-bundle} to
$q_Y^*c_Y\cup\Theta_\Sigma$ in this case and to
$q_Y^*c_Y\cup\Theta_\Gamma$ when $\Gamma$ has torsion.
Both products have even degree $N+n-4j$ and are supported in $K_R$.
Their pullbacks by $\psi$ are relative to $A_R$. On restriction to
$(\mathcal D,A'_R)$, the lemma realizes a positive integer multiple of
the pullback as the Chern character of $\xi_R=[E,\underline{\C}^{N_R},\beta_R]$
in \eqref{eq:bundle-annular-class}. Let $B_R$ be the curvature bound
for $(E,\nabla^E)$ in
\eqref{eq:bundle-target-curvature}. For this numerical index the Dirac
operator acts on the $n_Z$-dimensional space $Z$, so choose
$\varepsilon>0$ with
\begin{equation}\label{eq:us-vertical-tolerance}
 \frac{n_Z(n_Z-1)}2 B_R\varepsilon^2<\frac{\sigma^2}{64}.
\end{equation}
Apply Corollary~\ref{cor:fiberFlatten} with this $\varepsilon$.
Since $q_Y\circ\psi$ is the projection to $Y$ and $F$ has first
component $p_Y$, the pullback and extension in
\eqref{eq:bundle-global-relative-class} give
\begin{equation}\label{eq:us-preserved-class}
 \begin{gathered}
 \xi=[E_F,\underline{\C}^{N_R},\beta]\in K^0(Z),\\
 \ch_c(\xi)=b_Rp_Y^*c_Y\cup
 \begin{cases}
 \tau,&\Gamma\text{ torsion-free},\\
 \tau_\Gamma,&\Gamma\text{ with torsion},
 \end{cases}
 \qquad b_R\in\Z_{>0}.
 \end{gathered}
\end{equation}
Here $K^0(Z)$ denotes complex $K$-theory with compact supports.
The construction of $\Theta_\Gamma$ and its support
bounds remain valid for either parity of $N$.
The pairing argument in the proof of Proposition~\ref{prop:torsion-pairing}
also applies, with the factors ordered as in \eqref{eq:us-preserved-class}.

The tangent bundle splits into the two factor directions. Since
$Y$ is stably parallelizable,
\begin{equation}\label{eq:us-tangent-classes}
 \begin{gathered}
 TZ\cong p_M^*TM\oplus p_Y^*TY,\\
 \Ahat(TZ)=p_M^*\Ahat(TM),\qquad
 w_2(TZ)=p_M^*w_2(TM).
 \end{gathered}
\end{equation}
The map from the universal cover of $Z$ to $M$ lifts to
$\widetilde M$. Since $\widetilde M$ is spin, the pullback of
$w_2(TZ)$ to that cover vanishes, so the universal cover of $Z$
is spin.

Finally, \eqref{eq:us-preserved-class} and \eqref{eq:us-tangent-classes},
together with the Thom identity \eqref{eq:graph-thom-evaluation}
or Proposition \ref{prop:torsion-pairing}, imply 
\begin{equation}\label{eq:us-testing-integral}
 \int_Z\Ahat(TZ)\cup\ch_c(\xi)
   =b_R\int_M\Ahat_j(TM)\cup u^*c.
\end{equation}
Only the term $\Ahat_j(TM)$ contributes, because
$\ch_c(\xi)$ has degree $N+n-4j$. Thus the numerical relative
index formula will recover precisely the chosen higher
$\widehat A$-genus.

\subsection{The coefficient spinor bundle}

In this subsection, we tensor the lifted spinor bundle with
twisted group $C^*$-algebra coefficients so that the tensor
product carries a genuine $\Gamma_Z$-action, here
$\Gamma_Z:=\pi_1(Z)$. We then construct
the resulting Clifford bundle on the quotient and state
the numerical relative index formula, which is an analogue
of Gromov--Lawson's relative index theorem.

Since $p_Y$ has simply connected fiber
$\widetilde M$, it induces an isomorphism
$\Gamma_Z\cong\pi_1(Y)$.
Choose spin lifts $U_\gamma$ of the deck transformations of
$\widetilde Z$, with $U_1=1$. Their failure to form a group
action is measured by the sign cocycle
\begin{equation}\label{eq:us-multiplier}
 \alpha:\Gamma_Z\times\Gamma_Z\longrightarrow\{1,-1\},
 \qquad
 U_\gamma U_\delta=\alpha(\gamma,\delta)U_{\gamma\delta}.
\end{equation}
Use the reduced twisted group $C^*$-algebra and its
canonical unitaries
\begin{equation}\label{eq:us-algebra}
 A:=C_r^*(\Gamma_Z,\alpha^{-1}),
 \qquad
 u_\gamma u_\delta
   =\alpha(\gamma,\delta)^{-1}u_{\gamma\delta}.
\end{equation}
Since the two multiplier factors have product $1$,
we have a well-defined action
$ \gamma\cdot(s\otimes a)
  =U_\gamma s\otimes u_\gamma a.$
Consequently, the spinor bundle $S_{\widetilde Z}$ defines
\begin{equation}\label{eq:us-spinor-bundle}
 \mathcal S_A:=(S_{\widetilde Z}\otimes A)/\Gamma_Z
       \longrightarrow Z,
\end{equation}
a graded Clifford bundle of right Hilbert $A$-modules.
The coefficient factor is locally flat, so the
Lichnerowicz formula \eqref{eq:fi-lichnerowicz}
remains true, with $n_Z:=\dim Z$ in place of $n$.

We define the canonical normalized trace by:
\begin{equation}\label{eq:us-trace}
 \operatorname{tr}_A:A\longrightarrow\mathbb C,
 \qquad
 \operatorname{tr}_A\!\left(
   \sum_\gamma a_\gamma u_\gamma
 \right)=a_1,
 \qquad
 \operatorname{tr}_A(1)=1.
\end{equation}
The formula on finite sums extends continuously to $A$.

Recall that
\[
 \xi=[E_F,\mathbb C^{N_R},\beta]\in K_c^0(Z)
\]
is the compactly supported relative complex $K$-theory
class constructed in \eqref{eq:us-preserved-class}. Outside a compact subset
of $Z$, the trivialization $\beta$ identifies $E_F$
with $\mathbb C^{N_R}$, including their connections.

For a complete Riemannian metric on $Z$, let
$D_{E_F}$ and $D_0$ denote the Dirac operators on
the $A$-Clifford bundles $ \mathcal S_A\otimes E_F$ and 
$
 \mathcal S_A\otimes\mathbb C^{N_R}$
respectively. These operators agree outside a
compact subset of $Z$.

When the operators are uniformly invertible outside
a compact subset, we can define a relative index $
 \operatorname{Ind}_A(\xi)\in K_0(A). $

The relative index theorem of Gromov--Lawson extends
to this setting with coefficients in the twisted group
$C^*$-algebra $A$. The relative index is computed by
the same cut-and-paste argument, using $A$-linear
Dirac operators. Applying the canonical trace gives
the corresponding numerical relative index formula.
Since the coefficient factor is locally flat and
$\operatorname{tr}_A(1)=1$, its traced local index
density is the ordinary $\widehat A$-form multiplied
by the Chern character of the relative twisting class.
Consequently,
\begin{equation}\label{eq:us-relative-index}
 (\operatorname{tr}_A)_*\operatorname{Ind}_A(\xi)
 =
 \left\langle
 \widehat A(TZ)\smile\operatorname{ch}_c(\xi),
 [Z]_{\mathrm{lf}}
 \right\rangle.
\end{equation}
Here $\operatorname{ch}_c(\xi)$ is the compactly
supported Chern character, $[Z]_{\mathrm{lf}}$
is the locally finite fundamental class of $Z$,
and
$
 (\operatorname{tr}_A)_*:K_0(A)\longrightarrow\mathbb R
$
is the homomorphism induced by the canonical trace.
The pairing is well defined because
$\operatorname{ch}_c(\xi)$ has compact support.

\subsection{Vanishing of the higher $\widehat{A}$-genera}

In this subsection, we prove the vanishing of the higher
$\widehat A$-genera of $M$ when $M$ has positive scalar
curvature and its universal cover is spin.
We combine the enlargement of the fiber metrics from
Section~\ref{sec:bundle-comparison} with an additional enlargement in the parameter
directions. These deformations make the twisting curvature uniformly
small in all directions on the total space $Z$, while
preserving a positive lower bound for weighted scalar
curvature. After a conformal change, the Lichnerowicz
formula implies that both Dirac operators are uniformly
invertible, so their relative index vanishes.
By applying the canonical trace and using the numerical
relative index formula, we then the desired vanishing
of the higher $\widehat A$-genera.

We use the fiber metric $h$, density exponent $\weight$,
and map $\widehat G$ from
\eqref{eq:bundle-fiber-shortening}, with $\varepsilon$
chosen as in \eqref{eq:us-vertical-tolerance}.
The fiber deformation already makes the twisting curvature
small along the fibers. To control the curvature involving
the parameter directions, we keep these data fixed and
enlarge the metric in those directions. Using the horizontal
distribution induced by $T\widetilde Y$ and the metric $g_Y$
from Section~\ref{subsec:relative-bundle-realization}, we set
\begin{equation}\label{eq:us-final-metric}
  H_\lambda:=h+\lambda^2p_Y^*g_Y,\qquad \lambda\ge1.
\end{equation}
Since $h$ dominates the original fiber metric and
$\lambda\ge1$, the metric $H_\lambda$ dominates the complete
metric that the original product metric on
$\widetilde M\times\widetilde Y$ induces on $Z$.
Hence $H_\lambda$ is complete.

For the density $e^{\weight}\,d\mu_{H_\lambda}$, we write
\[
  \Scal_{H_\lambda,\weight}
  =
  \Scal(H_\lambda)
  -2\Delta_{H_\lambda}\weight
  -|d\weight|_{H_\lambda}^2.
\]
We obtain the following estimates, with a constant $C\ge1$
independent of $\lambda$:
\begin{equation}\label{eq:us-parameter-estimates}
  \begin{aligned}
    \Scal_{H_\lambda,\weight}
      &\ge \sigma^2/2-C\lambda^{-2},\\
    \|R^{E_F}\|_{H_\lambda,\infty}
      &\le B_R\left(\varepsilon+C\lambda^{-1}\right)^2.
  \end{aligned}
\end{equation}
In the curvature norm, we take the supremum over all
$H_\lambda$-orthonormal pairs in $TZ$.

To prove the first estimate, we work in flat product
charts and separate the fiber expression from the terms
involving horizontal derivatives. Every remaining term
contains an inverse horizontal metric and therefore
contributes a factor $\lambda^{-2}$.
The uniform mixed derivative bounds for $h$ and $\weight$
control its coefficient. Combining these bounds with
$\Scal_{h,\weight}\ge\sigma^2/2$ gives the first inequality.

For the second estimate, we use
\[
  R^{E_F}=F^*R^E
  \quad\text{on }\mathcal N_0,
  \qquad
  F=(p_Y,\widehat G)|_{\mathcal N_0},
\]
as in \eqref{eq:bundle-pullback-homotopy}.
We measure $dF$ in the norm fixed in
\eqref{eq:bundle-target-curvature}.
Equation~\eqref{eq:bundle-vertical-differential} bounds
its vertical differential by $\varepsilon$.
On horizontal $H_\lambda$-unit vectors, the uniform
parameter derivative bounds give
\[
  |dF(v)|_*\le C\lambda^{-1};
\]
this estimate includes the contribution from $dp_Y$.
Decomposing an arbitrary $H_\lambda$-unit vector into
its vertical and horizontal parts, we therefore obtain
\[
  |dF(v)|_*\le\varepsilon+C\lambda^{-1}.
\]
The curvature bound in
\eqref{eq:bundle-target-curvature} now gives the second
inequality in \eqref{eq:us-parameter-estimates} on
$\mathcal N_0$. Outside $\mathcal N_0$, the connection
has zero curvature.

Using \eqref{eq:us-vertical-tolerance} and
\eqref{eq:us-parameter-estimates}, we now choose $\lambda$
large enough that
\begin{equation}\label{eq:us-final-choices}
  \Scal_{H_\lambda,\weight}\ge\sigma^2/4,
  \qquad
  \frac{n_Z(n_Z-1)}2
  \|R^{E_F}\|_{H_\lambda,\infty}
  <\sigma^2/32.
\end{equation}
We then apply Lemma~\ref{lemma:final-conformal-change}
in dimension $n_Z$ and define
\begin{equation}\label{eq:us-final-conformal-metric}
  \bar H_\lambda
  :=e^{2\weight/(n_Z-1)}H_\lambda.
\end{equation}
Recall from \eqref{eq:bundle-fiber-shortening} that
$ -\infty<\inf_Z\weight\le\weight\le0. $
The lower bound for $\weight$ gives
\[
  \bar H_\lambda
  \ge e^{2\inf_Z\weight/(n_Z-1)}H_\lambda,
\]
so $\bar H_\lambda$ is complete.

As in \eqref{eq:bundle-conformal-positivity}, we compare
the scalar curvature and twisting curvature under this
conformal change:
\begin{equation}\label{eq:us-final-conformal-positivity}
  \begin{aligned}
    \frac{\Scal_{\bar H_\lambda}}4
    -\frac{n_Z(n_Z-1)}2
       |R^{E_F}|_{\bar H_\lambda}
    &\ge
    e^{-2\weight/(n_Z-1)}
    \left(
      \frac{\Scal_{H_\lambda,\weight}}4
      -\frac{n_Z(n_Z-1)}2
         |R^{E_F}|_{H_\lambda}
    \right)\\
    &\ge
    e^{-2\weight/(n_Z-1)}\frac{\sigma^2}{32} 
    \ge \frac{\sigma^2}{32}.
  \end{aligned}
\end{equation}
Here we use \eqref{eq:us-final-choices} in the second
inequality and $\weight\le0$ in the last.

The Lichnerowicz formula now bounds the squares of both
Dirac operators below by $\sigma^2/32$.
Thus both operators are uniformly invertible, and
$\operatorname{Ind}_A(\xi)=0$.
Applying the canonical trace and using
\eqref{eq:us-relative-index} together with
\eqref{eq:us-testing-integral}, we obtain
\begin{equation}\label{eq:us-final-pairing}
  0
  =(\operatorname{tr}_A)_*\operatorname{Ind}_A(\xi)
  =b_R
   \left\langle
     \Ahat_j(TM)\cup u^*c,[M]
   \right\rangle.
\end{equation}
Since $b_R>0$ and $j$ and $c$ were arbitrary, this proves
Theorem~\ref{thm:main}.

\section{Computations for the deformation of one component}
\label{app:single-component-computations}

This appendix contains the detailed computations for the deformation described in Section~\ref{sec:weighted-deformation}.
\subsection{Weighted scalar curvature of the graph metric}\label{subsec:weighted-scalar-curvature}

We first compute the change in weighted scalar curvature.
Let $G$ be an $L$-Lipschitz function with respect to the
reference metric $g_0$, and let $\weight$ be the prescribed smooth
exponent of the density $e^{\weight}\,d\mu_g$. Since $g\geq g_0$, the function $G$ is also
$L$-Lipschitz with respect to $g$. Unless otherwise indicated,
all gradients, norms, and Laplacians below are taken with
respect to $g$. The weighted scalar curvature is given by
\begin{equation}
	\Sc_{\weight}(g)
	=\Sc(g)-2\Delta\weight-|d\weight|^2.
\end{equation}
Recall that $\chi\colon[0,\infty)\to[\sqrt{\varepsilon},1]$
is a smooth nondecreasing function satisfying
\begin{equation*}
	\chi(z)=\sqrt{\varepsilon}\quad(z\leq1/4),
	\qquad
	\chi(z)=1\quad(z\geq1/2),
	\qquad
	0\leq\chi'\leq5.
\end{equation*}

For a smooth function $f$ to be chosen later, equip the
ambient space $X\times\R$ with the metric
\begin{equation}
	\overbar g=g+\chi(|\nabla f|)^2\,dt^2.
\end{equation}
The induced metric on the graph
$\{(p,f(p)):p\in X\}$ is then
\begin{equation}
	\hat g=g+\chi(|\nabla f|)^2\,df\otimes df.
\end{equation}
Where $|\nabla f|\leq1/4$, we have
$\hat g-g=\varepsilon\,df\otimes df$, so $\hat g$ is a small
perturbation of $g$. Where $|\nabla f|$ is large, the added
term stretches the metric in the gradient direction,
thereby flattening $f$. In fact, $f$ is $1$-Lipschitz with
respect to $\hat g$, as we will verify in
\eqref{eq:nablaHatF}.

Write $z=|\nabla f|$ and abbreviate $\chi=\chi(z)$.
A tangent vector to the graph has the form
$Y+Y(f)\partial_t$, where $Y\in TX$, and is orthogonal to
$-\nabla f+\chi^{-2}\partial_t$ with respect to $\overbar g$.
Thus the upward-pointing unit normal to the graph is
\begin{equation*}
	\mathbf{n}
	=\frac{-\nabla f+\chi^{-2}\partial_t}
	{\sqrt{\chi^{-2}+|\nabla f|^2}}.
\end{equation*}
Set
\begin{equation}
	v\coloneqq\frac{1}{\sqrt{1+\chi^2|\nabla f|^2}}
\end{equation}
and
\begin{equation}
	U\coloneqq v\chi\nabla f.
\end{equation}
Then
\begin{equation}\label{eq:normal-decompostion}
	\mathbf{n}
	=-v\chi\nabla f+v\chi^{-1}\partial_t
	=-U+v\chi^{-1}\partial_t.
\end{equation}
In particular, $-U$ is the horizontal component of
$\mathbf{n}$, and
\[
|\mathbf{n}|_{\overbar g}^2=|U|_g^2+v^2=1.
\]

For vector fields $V,W$ on $X$, viewed as $t$-independent
horizontal vector fields on $X\times\R$, the Levi-Civita
connection of $\overbar g$ satisfies
\begin{equation}
	\begin{aligned}
		\overbar\nabla_V W
		&=\nabla_V W,\\
		\overbar\nabla_V\partial_t
		=\overbar\nabla_{\partial_t}V
		&=V(\log\chi)\partial_t,\\
		\overbar\nabla_{\partial_t}\partial_t
		&=-\chi\nabla\chi.
	\end{aligned}
\end{equation}
We use the sign convention
\[
\II(A,B)=\overbar g(\overbar\nabla_A\mathbf{n},B)
\]
for vectors $A,B$ tangent to the graph. Pulling $\II$ back
to $X$, we obtain
\begin{equation*}
	\begin{aligned}
		\II(V,W)=-v\chi\Big(
		&\nabla^2f(V,W)
		+V(\log\chi)W(f)+V(f)W(\log\chi)\\
		&+\chi\langle\nabla f,\nabla\chi\rangle
		V(f)W(f)\Big).
	\end{aligned}
\end{equation*}

For the scalar curvature computation, we follow
\cite[Section~2]{SYMassII}.
Let $H=\operatorname{tr}_{\hat g}\II$ denote the mean
curvature of the graph. Extend $\mathbf{n}$ to $X\times\R$
as a $t$-independent unit vector field. Then
\[
H=\operatorname{div}_{\overbar g}(\mathbf{n})
=-\chi^{-1}\operatorname{div}_g(\chi U).
\]
Consequently,
\begin{equation}
	-\operatorname{div}_g(U)=H+U(\log\chi).
\end{equation}

We now compute the weighted scalar curvature of $\hat g$.
As above, write $z=|\nabla f|$ and abbreviate $\chi=\chi(z)$.
The scalar curvature of the warped product metric
$\overbar g$ on $X\times\R$ is
\begin{equation}
    \Sc(\overbar g)=\Sc(g)-2\chi^{-1}\Delta^g\chi.
\end{equation}
The Gauss equation therefore gives
\begin{align*}
    \Sc(\hat g)
    &=\Sc(\overbar g)
    -2\operatorname{Ric}_{\overbar g}(\mathbf{n},\mathbf{n})
    +H^2-|\II|_{\hat g}^2\\
    &=\Sc(g)
    -2\operatorname{Ric}_{\overbar g}(\mathbf{n},\mathbf{n})
    +H^2-|\II|_{\hat g}^2
    -2\chi^{-1}\Delta^g\chi.
\end{align*}
Applying the first variation formula for mean curvature
to vertical translations of the graph yields
\begin{equation}
    \chi v\,U(H)
    =\Delta^{\hat g}(\chi v)
    +\Big(
        |\II|_{\hat g}^2
        +\operatorname{Ric}_{\overbar g}(\mathbf{n},\mathbf{n})
    \Big)\chi v.
\end{equation}
Dividing by $\chi v$ and substituting into the Gauss
equation, we obtain
\begin{align*}
    \Sc(\hat g)
    &=\Sc(g)+H^2-2U(H)+|\II|_{\hat g}^2
    -2\chi^{-1}\Delta^g\chi
    +2(\chi v)^{-1}\Delta^{\hat g}(\chi v)\\
    &=\Sc(g)+H^2-2U(H)+|\II|_{\hat g}^2\\
    &\qquad
    -2\Delta^g\log\chi-2|d\log\chi|_g^2
    +2\Delta^{\hat g}\log(\chi v)
    +2|d\log(\chi v)|_{\hat g}^2.
\end{align*}
Since $\hat\weight=\weight+\log v$, we have
$\log(\chi v)-\hat\weight=\log\chi-\weight$.
Using this identity and the definition of weighted scalar
curvature, we find
\begin{equation}
\begin{aligned}
    &\Sc_{\hat\weight}(\hat g)
    -\Sc_{\weight}(g)\\
    &\quad=
    \Sc(\hat g)-\Sc(g)
    -2\Delta^{\hat g}\hat\weight
    +2\Delta^g\weight
    -|d\hat\weight|_{\hat g}^2
    +|d\weight|_g^2\\
    &\quad=
    H^2-2U(H)+|\II|_{\hat g}^2
    +2(\Delta^{\hat g}-\Delta^g)
    (\log\chi-\weight)\\
    &\qquad
    -|d\hat\weight|_{\hat g}^2
    +2|d\log(\chi v)|_{\hat g}^2
    +|d\weight|_g^2
    -2|d\log\chi|_g^2.
\end{aligned}
\end{equation}

We next express the $g$-norms in terms of the
$\hat g$-norms. Since
$\hat g=g+\chi^2\,df\otimes df$, its inverse satisfies
\begin{equation}\label{eq:single-component-inverse-metric2}
    \hat g^{-1}=g^{-1}-U\otimes U.
\end{equation}
Consequently,
\begin{equation}
\begin{aligned}
    |d\log\chi|_g^2
    &=|d\log\chi|_{\hat g}^2
    +\big(U(\log\chi)\big)^2,\\
    |d\weight|_g^2
    &=|d\weight|_{\hat g}^2
    +\big(U(\weight)\big)^2.
\end{aligned}
\end{equation}
Using $\hat\weight=\weight+\log v$,
the gradient terms combine as
\begin{align*}
    &-|d\hat\weight|^2_{\hat g}+2|d\log(\chi v)|^2_{\hat g}+|d\weight|^2_g-2|d\log\chi|^2_g\\
	=&-2(U(\log\chi))^2+(U(\weight))^2+2\langle d(2\log\chi-\weight), d\log v\rangle_{\hat g}+|d\log v|_{\hat g}^2
\end{align*}

To compare the Laplacians, note that the volume forms
satisfy $d\mu_{\hat g}=v^{-1}d\mu_g$. In particular, $e^{\hat\weight}\,d\mu_{\hat g}=e^{\weight}\,d\mu_g$.
Together with the identity \eqref{eq:single-component-inverse-metric2}, this gives
\begin{equation*}
	\begin{split}
		&(\Delta^{\hat g}-\Delta^g)(\log\chi-\weight)\\
		=&-U(U(\log\chi-\weight))+(-\operatorname{div}(U))U(\log\chi-\weight)-\langle d(\log\chi-\weight), d\log v\rangle_{\hat g}\\
		=&-U(U(\log\chi-\weight))+(H+U(\log\chi))U(\log\chi-\weight)-\langle d(\log\chi-\weight), d\log v\rangle_{\hat g}.
	\end{split}
\end{equation*}
where the last equality follows from
$-\operatorname{div}_g(U)=H+U(\log\chi)$.

These identities suggest introducing
\begin{equation}\label{eq:weighted-mean-curvature}
\begin{aligned}
    \mathcal H
    &\coloneqq H+U(\log\chi-\weight)\\
    &=-\operatorname{div}_g(U)-U(\weight)\\
    &=-e^{-\weight}\operatorname{div}_g(e^{\weight}U).
\end{aligned}
\end{equation}
Thus $\mathcal H$ is the negative weighted divergence
of $U$ with respect to the measure $e^{\weight}\,d\mu_g$.
Equivalently, since $\weight$ and $\chi$ are indepednent of the $t$-direction, it follows from \eqref{eq:normal-decompostion} that 
\[
    \mathcal H = H + U(\log\chi-\weight)
    =H+\mathbf{n}\big(\weight-\log\chi\big),
\]
where the latter is   the weighted mean curvature of the graph for the
ambient density $e^{\weight}/\chi$ relative to
$d\mu_{\overbar g}$.
Note that 
\begin{equation*}
	H^2-2U(H)=\mathcal H^2-2U(\mathcal H)-(U(\log\chi-\weight))^2-2HU(\log\chi-\weight)+2U(U(\log\chi-\weight)).
\end{equation*}

Combining the preceding identities, we obtain
\begin{equation}\label{eq:weighted-scalar-difference}
\begin{aligned}
    &\Sc_{\hat\weight}(\hat g)
    -\Sc_{\weight}(g)\\
    &\quad=
    \mathcal H^2-2U(\mathcal H)+|\II|_{\hat g}^2
    -\bigl(U(\log\chi-\weight)\bigr)^2\\
    &\qquad
    +2U(\log\chi)\,U(\log\chi-\weight)
    -2\bigl\langle
        d(\log\chi-\weight),d\log v
    \bigr\rangle_{\hat g}\\
    &\qquad
    -2\bigl(U(\log\chi)\bigr)^2
    +\bigl(U(\weight)\bigr)^2
    +2\bigl\langle
        d(2\log\chi-\weight),d\log v
    \bigr\rangle_{\hat g}
    +|d\log v|_{\hat g}^2\\
    &\quad=
    \mathcal H^2-2U(\mathcal H)+|\II|_{\hat g}^2
    -\bigl(U(\log\chi)\bigr)^2
    +2\langle d\log\chi,d\log v\rangle_{\hat g}
    +|d\log v|_{\hat g}^2.
\end{aligned}
\end{equation}

To estimate $|\II|_{\hat g}^2$, we first compute
$\II(\nabla f,Y)$ for an arbitrary vector field $Y$ on $X$.
The formula for $\II$ gives
\begin{equation*}
\begin{aligned}
    \II(\nabla f,Y)=-v\chi\Bigl(
    &\nabla^2f(\nabla f,Y)
    +(\nabla f)(\log\chi)\,Y(f)
    +z^2Y(\log\chi)\\
    &+\chi z^2
    \langle\nabla f,\nabla\chi\rangle_g\,Y(f)
    \Bigr).
\end{aligned}
\end{equation*}
Using the symmetry of the Hessian, we have
\begin{equation}
    \nabla^2f(\nabla f,Y)
    =\langle\nabla_Y\nabla f,\nabla f\rangle_g
    =\frac12Y(|\nabla f|^2)
    =\frac12Y(z^2).
\end{equation}
Moreover,
\begin{equation}
\begin{aligned}
    (\nabla f)(\log\chi)
    &=\chi^{-1}\langle\nabla f,\nabla\chi\rangle_g,\\
    Y(\log\chi)&=\chi^{-1}Y(\chi).
\end{aligned}
\end{equation}
Substituting these identities yields
\begin{equation}
\begin{aligned}
    \II(\nabla f,Y)
    ={}&-\frac{v\chi}{2}Y(z^2)-vz^2Y(\chi)-v(1+\chi^2z^2)
    \langle\nabla f,\nabla\chi\rangle_g\,Y(f).
\end{aligned}
\end{equation}
Since $v^{-2}=1+\chi^2z^2$, the first two terms combine as
\begin{equation*}
\begin{aligned}
    -\frac{v\chi}{2}Y(z^2)-vz^2Y(\chi)
    &=-\frac{v}{2\chi}Y(\chi^2z^2) =-\frac{v}{2\chi}Y(v^{-2})=\frac{1}{\chi v^2}Y(v).
\end{aligned}
\end{equation*}
Consequently,
\begin{equation}
    \II(\nabla f,Y)
    =\frac{1}{\chi v^2}Y(v)
    -\frac1v\langle\nabla f,\nabla\chi\rangle_g
    \langle\nabla f,Y\rangle_g.
\end{equation}

The definition of $\hat g$ also gives
\begin{equation}
\begin{aligned}
    \hat g(\nabla f,Y)
    &=\langle\nabla f,Y\rangle_g
    +\chi^2z^2Y(f)=(1+\chi^2z^2)\langle\nabla f,Y\rangle_g=v^{-2}\langle\nabla f,Y\rangle_g.
\end{aligned}
\end{equation}
In particular,
\[
    |\nabla f|_{\hat g}=\frac{z}{v}.
\]

The same identity yields the required Lipschitz bound
for $f$. Indeed,
\begin{equation}
    Y(f)=\langle\nabla f,Y\rangle_g
    =\hat g(v^2\nabla f,Y),
\end{equation}
so the gradient of $f$ with respect to $\hat g$ is
$\hat\nabla f=v^2\nabla f$. It follows that
\begin{equation}\label{eq:nablaHatF}
    |\hat\nabla f|_{\hat g}
    =vz
    =\frac{z}{\sqrt{1+\chi(z)^2z^2}}.
\end{equation}
By the choice of the cutoff function $\chi$:
\begin{itemize}
    \item If $z\leq1/2$, then
    \[
        \frac{z}{\sqrt{1+\chi(z)^2z^2}}
        \leq z\leq\frac12.
    \]
    \item If $z>1/2$, then $\chi(z)=1$, and hence
    \[
        \frac{z}{\sqrt{1+\chi(z)^2z^2}}
        =\frac{z}{\sqrt{1+z^2}}<1.
    \]
\end{itemize}
Thus $|\hat\nabla f|_{\hat g}\leq1$ everywhere, and $f$
is $1$-Lipschitz with respect to $\hat g$.

The following computations involving $z^{-1}$ are carried out
on $\{df\neq0\}$. The curvature estimate at points where $df=0$
will be established at the end of the proof.

Choose a local $\hat g$-orthonormal frame $\{E_1,\ldots,E_n\}$
with $E_1=vz^{-1}\nabla f$. Since $\II$ is symmetric, the Hilber-Schmidt norm of $\II$ is 
\begin{equation}
    |\II|_{\hat g}^2
    =\II(E_1,E_1)^2
    +2\sum_{j=2}^n\II(E_1,E_j)^2
    +\sum_{i,j=2}^n\II(E_i,E_j)^2.
\end{equation}
Our preceding computation gives
\begin{equation*}
    \II(E_1,Y)
    =\frac{Y(v)}{\chi vz}
    -v\langle\nabla f,\nabla\chi\rangle_g
    \langle E_1,Y\rangle_{\hat g}.
\end{equation*}
In particular,
\begin{equation}\label{eq:second-fundemantal-form-formula}
    \II(E_1,E_1)
    =\frac{E_1(v)}{\chi vz}
    -v\langle\nabla f,\nabla\chi\rangle_g,
    \qquad
    \II(E_1,E_j)=\frac{E_j(v)}{\chi vz}
    \quad(j\geq2).
\end{equation}
Using
\[
    E_1(\chi)=\frac{v}{z}\langle\nabla f,\nabla\chi\rangle_g,
    \qquad
    U(\log\chi)=v\langle\nabla f,\nabla\chi\rangle_g,
\]
we obtain
\begin{equation}
\begin{split}
    &|\II|_{\hat g}^2-\bigl(U(\log\chi)\bigr)^2
    +2\langle d\log\chi,d\log v\rangle_{\hat g}\\
    &\quad=
    \frac{E_1(v)^2}{\chi^2v^2z^2}
    +\frac{2}{\chi^2v^2z^2}
    \sum_{j=2}^n
    \Bigl(E_j(v)^2+\chi vz^2E_j(v)E_j(\chi)\Bigr)
    +\sum_{i,j=2}^n\II(E_i,E_j)^2.
\end{split}
\end{equation}

We claim that each  term $E_j(v)^2+\chi vz^2E_j(v)E_j(\chi)$ is nonnegative.
Since $v=(1+\chi(z)^2z^2)^{-1/2}$, for any vector field $Y$,
\begin{equation}
    Y(v)=-v^3\chi z(\chi+z\chi')Y(z),
    \qquad
    Y(\chi)=\chi'(z)Y(z).
\end{equation}
\ Using
$v^2-1=-v^2\chi^2z^2$, we find
\begin{equation*}
    Y(v)^2+\chi vz^2Y(v)Y(\chi)
    =v^6\chi^3z^2(\chi+z\chi')
    (1-z^3\chi\chi')Y(z)^2.
\end{equation*}
Here $\chi+z\chi'>0$ because $\chi>0$ and $\chi'\geq0$.
Moreover, $\chi'=0$ for $z\geq1/2$, while $\chi\leq1$
and $\chi'\leq5$, so
\[
    0\leq z^3\chi\chi'
    \leq\left(\frac12\right)^3\cdot5
    =\frac58<1.
\]
This proves the claimed nonnegativity.

For $n\geq2$, the Cauchy--Schwarz inequality gives
\begin{equation}
    \sum_{i,j=2}^n\II(E_i,E_j)^2
    \geq\frac{1}{n-1}
    \left(\sum_{j=2}^n\II(E_j,E_j)\right)^2
    =\frac{\bigl(H-\II(E_1,E_1)\bigr)^2}{n-1}.
\end{equation}
By the definition of $\mathcal H$ from \eqref{eq:weighted-mean-curvature} and the formula for
$\II(E_1,E_1)$ from \eqref{eq:second-fundemantal-form-formula}, we have
\begin{equation*}
    H-\II(E_1,E_1)
    =\mathcal H+U(\weight)
    -\frac{E_1(v)}{\chi vz}.
\end{equation*}
Combining these estimates with the preceding weighted scalar
curvature identity \eqref{eq:weighted-scalar-difference}, we conclude that
\begin{equation}\label{eq:scalarhat}
\begin{split}
    \Sc_{\hat\weight}(\hat g)-\Sc_{\weight}(g)
    \geq{}&
    \mathcal H^2-2U(\mathcal H)
    +\frac{E_1(v)^2}{\chi^2v^2z^2}\\
    &+\frac{1}{n-1}
    \left(
        \mathcal H+U(\weight)
        -\frac{E_1(v)}{\chi vz}
    \right)^2.
\end{split}
\end{equation}

\subsection{Weighted scalar curvature loss}\label{subsec:weighted-scalar-loss}

In this subsection, we prescribe a nonlinear divergence equation
for the unknown function $f$ and show that its solutions yield the estimates in Lemma~\ref{lemma:flattenone}. 

Recall that $\hat G=\hat Lf$, where $\hat L=L/4$. We measure the difference
between $G$ and $\hat G$ by
setting $\theta:=(G-\hat Lf)/\delta$. The expression
$\mathcal H^2-2U(\mathcal H)$ in \eqref{eq:scalarhat}
suggests prescribing $\mathcal H$ using of the function $\tan(\theta)$.
More precisely,  fixing $A=20$, we have
\[
 U\bigl(\tan(A\theta)\bigr)=A\bigl(1+\tan^2(A\theta)\bigr)U(\theta).
\]
Thus both the square of $\tan(A\theta)$ and its derivative involve
$\tan^2(A\theta)$. To obtain the weighted scalar curvature bound even when
$|\tan(A\theta)|$ is large, we include a fifth power with a coefficient
depending on $\weight$; its contribution is estimated in
\eqref{eq:large-tangent-positive-term}--\eqref{eq:large-tangent-curvature}.

Recall that 
\begin{equation*}
    U=\chi v\nabla f,
    \qquad
    \mathcal H=-e^{-\weight}\operatorname{div}_g(e^{\weight} U)
    =-\operatorname{div}_g(U)-U(\weight),
\end{equation*}
where $\chi=\chi(|\nabla f|)$ and
$v=(1+\chi^2|\nabla f|^2)^{-1/2}$.
The cutoff function
$\chi\colon[0,\infty)\to[\sqrt{\varepsilon},1]$
is smooth and nondecreasing, equals $\sqrt{\varepsilon}$ on
$[0,1/4]$ and $1$ on $[1/2,\infty)$, and satisfies
$0\leq\chi'\leq5$.

We require $f$ to satisfy
\begin{equation}\label{eq:div}
    \begin{cases}
        \displaystyle
        \mathcal H
        =\frac{\hat L}{\delta}\sqrt{|U|^2+\varepsilon}
        \Big(
            (K-\weight)
            \tan(A\frac{G-\hat Lf}{\delta})
            +\frac{K^2}{K-\weight}
            \tan^5 (A\frac{G-\hat Lf}{\delta})
        \Big),\\[3ex]
        \displaystyle
        \left|\frac{G-\hat Lf}{\delta}\right|<\frac{\pi}{2A},
    \end{cases}
\end{equation}
where $K=10^{10}n$ and $A=20$.
Existence and uniqueness of solutions to \eqref{eq:div}
will be proved in Appendix~\ref{app:solvability}.

We first rewrite \eqref{eq:scalarhat} in terms of $U$ and its
$g$-norm. Again, here we work on the set $\{df\neq0\}$. Let
\begin{equation}\label{eq:g-norm-U}
	r:=|U|_g.
\end{equation}
Recall that $U=\chi v\nabla f=\chi zE_1$, $r=\chi vz$,
and $v^2+r^2=1$. Thus
\begin{equation}
    \frac{E_1(v)}{\chi vz}
    =\frac{E_1(v^2)}{2\chi v^2z}
    =-\frac{E_1(r^2)}{2\chi v^2z}
    =-\frac{E_1(r)}{v}
    =-\frac{U(r)}{r}.
\end{equation}
Consequently, \eqref{eq:scalarhat} becomes
\begin{equation}\label{eq:weighted-scalar-curvature-difference}
    \Sc_{\hat\weight}(\hat g)-\Sc_{\weight}(g)
    \geq\mathcal H^2-2U(\mathcal H)
    +\left(\frac{U(r)}{r}\right)^2
    +\frac{1}{n-1}
    \left(\mathcal H+U(\weight)+\frac{U(r)}{r}\right)^2.
\end{equation}

We now use the prescribed equation \eqref{eq:div}.
Set $\theta:=(G-\hat Lf)/\delta$ and define
\begin{equation}
    \Phi(\theta,\weight)
    :=(K-\weight)\tan(A\theta)
    +\frac{K^2}{K-\weight}\tan^5(A\theta).
\end{equation}
 Since $U(f)=rz$, we have
\begin{equation}
    U(\theta)=\frac{U(G)-\hat L\,U(f)}{\delta}
    =\frac{U(G)-\hat Lrz}{\delta}.
\end{equation}
Differentiating
$\mathcal H=\hat L\delta^{-1}\sqrt{r^2+\varepsilon}\,\Phi$
along $U$ gives
\begin{align*}
    U(\mathcal H)
    ={}&\hat L\delta^{-1}\frac{r^2}{\sqrt{r^2+\varepsilon}}
    \frac{U(r)}{r}\,\Phi\\
    &+\hat L\delta^{-1}\sqrt{r^2+\varepsilon}
    \left(
        \Phi_\theta\frac{U(G)-\hat Lrz}{\delta}
        +\Phi_{\weight}\,U(\weight)
    \right).
\end{align*}

Substituting this into \eqref{eq:weighted-scalar-curvature-difference} and rearrange the terms involving $\Phi_{\weight}$, we obtain
\begin{align*}
    &\Sc_{\hat\weight}(\hat g)-\Sc_{\weight}(g)\\
    \geq{}&
    \hat L^2\delta^{-2}(r^2+\varepsilon)\Phi^2\\
    &+\left(\frac{U(r)}{r}\right)^2
    -2\hat L\delta^{-1}\frac{r^2}{\sqrt{r^2+\varepsilon}}
    \Phi\,\frac{U(r)}{r}
    +2\hat L\delta^{-1}\sqrt{r^2+\varepsilon}
    \Phi_{\weight}\,\frac{U(r)}{r}\\
    &+\frac{1}{n-1}
    \left(\mathcal H+U(\weight)+\frac{U(r)}{r}\right)^2
    -2\hat L\delta^{-1}\sqrt{r^2+\varepsilon}\,
    \Phi_{\weight}
    \left(\mathcal H+U(\weight)+\frac{U(r)}{r}\right)\\
    &+2\hat L\delta^{-1}\sqrt{r^2+\varepsilon}\,
    \Phi_{\weight}\mathcal H
    -2\hat L\delta^{-2}\sqrt{r^2+\varepsilon}\,
    \Phi_\theta\bigl(U(G)-\hat Lrz\bigr).
\end{align*}
We complete the squares in $U(r)/r$ and in
$\mathcal H+U(\weight)+U(r)/r$  and drop these squares from the inequality to  obtain
\begin{equation}\label{eq:square-completion-bound}
\begin{aligned}
 &\frac{\delta^2}{\hat L^2}
   \bigl(\Sc_{\hat\weight}(\hat g)-\Sc_{\weight}(g)\bigr)\\
 &\quad\geq (r^2+\varepsilon)\Phi^2
   -\left(\frac{r^2}{\sqrt{r^2+\varepsilon}}\Phi
           -\sqrt{r^2+\varepsilon}\,\Phi_\weight\right)^2\\
 &\qquad -(n-1)(r^2+\varepsilon)\Phi_\weight^2
   +2(r^2+\varepsilon)\Phi_\weight\Phi
   -2\sqrt{r^2+\varepsilon}\,\Phi_\theta
       \left(\frac{U(G)}{\hat L}-rz\right).
\end{aligned}
\end{equation}
Since $\Phi_\theta>0$ and
$|U(G)|\leq L|U|_{g_0}=4\hat L|U|_{g_0}$, expanding the square gives
\begin{equation}\label{eq:weightedScLoss}
\begin{aligned}
 &\frac{\delta^2}{\hat L^2}
   \bigl(\Sc_{\hat\weight}(\hat g)-\Sc_{\weight}(g)\bigr)\\
 &\quad\geq
   \left(r^2+\varepsilon-\frac{r^4}{r^2+\varepsilon}\right)\Phi^2
   +2(2r^2+\varepsilon)\Phi_\weight\Phi
   -n(r^2+\varepsilon)\Phi_\weight^2\\
 &\qquad +2\sqrt{r^2+\varepsilon}\,rz\Phi_\theta
   -8\sqrt{r^2+\varepsilon}\,|U|_{g_0}\Phi_\theta .
\end{aligned}
\end{equation}
The coefficient of $\Phi^2$ is
$\varepsilon+\varepsilon r^2/(r^2+\varepsilon)\geq\varepsilon$.
Also, $\sqrt{r^2+\varepsilon}\,rz\geq r^2z$ since $z\geq0$.
For the last term of \eqref{eq:weightedScLoss}, the bound
$|U|_{g_0}\leq |U|_g=r$ gives
\begin{equation}
 8\bigl(\sqrt{r^2+\varepsilon}-r\bigr)|U|_{g_0}
 =\frac{8\varepsilon |U|_{g_0}}{\sqrt{r^2+\varepsilon}+r}
 \leq 4\varepsilon .
\end{equation}
Thus the last term is bounded below by
$-8r|U|_{g_0}\Phi_\theta-4\varepsilon\Phi_\theta$. Collecting the terms with factors
$\varepsilon$ and $r^2$ now gives
\begin{equation}\label{eq:weighted-scalar-difference-estimate}
\begin{aligned}
 &\frac{\delta^2}{\hat L^2}
   \bigl(\Sc_{\hat\weight}(\hat g)-\Sc_{\weight}(g)\bigr)\\
 &\quad\geq
   \varepsilon\bigl(\Phi^2+2\Phi_\weight\Phi
                       -n\Phi_\weight^2-4\Phi_\theta\bigr) +r^2\left(4\Phi_\weight\Phi-n\Phi_\weight^2
                  -8\frac{|U|_{g_0}}{r}\Phi_\theta\right)
   +2r^2z\Phi_\theta .
\end{aligned}
\end{equation}

To prove part \textup{(iii)} of Lemma~\ref{lemma:flattenone}, we set 
\begin{equation}\label{eq:adjusted-curvature-change}
 \mathcal L:=
 \frac{\delta^2}{\hat L^2}
 \bigl(\Sc_{\hat\weight}(\hat g)-\Sc_{\weight}(g)\bigr)
 -\bigl((K-\hat\weight)^2-(K-\weight)^2\bigr).
\end{equation}
We will prove the first inequality in
\begin{equation}\label{eq:expected}
 \begin{aligned}
 \mathcal L
 &\geq -\left(\frac{|U|_{g_0}^2}{8n}+100\varepsilon\right)(K-\weight)^2 \geq -\left(\frac{|U|_{g_0}^2}{8n}+100\varepsilon\right)(K-\hat\weight)^2.
 \end{aligned}
\end{equation}
The second follows from $K-\hat\weight\geq K-\weight\geq K>0$.
After multiplication by $\hat L^2/\delta^2$, this gives
\eqref{eq:single-component-curvature-loss}.

We first show that
\begin{equation}\label{eq:exponent-square-increase}
 0\leq (K-\hat\weight)^2-(K-\weight)^2
 \leq\left(6r^2z+\frac{\varepsilon}{8}\right)(K-\weight).
\end{equation}
The factor $r^2z$ is useful because the curvature estimate  \eqref{eq:weighted-scalar-difference-estimate} contains
the positive term $2r^2z\Phi_\theta$, and \eqref{eq:solv-pressure} below gives
$\Phi_\theta\geq A(K-\weight)$ with $A=20$.

Since $\hat\weight=\weight+\log v$ and $0<v\leq1$, the inequality
$e^x\geq1+x+x^2/2$ applied to $x=-\log v$, together with
$K-\weight\geq1$, gives
\[
 \begin{aligned}
 (K-\hat\weight)^2-(K-\weight)^2
 &=2(K-\weight)(-\log v)+(\log v)^2\\
 &\leq 2(K-\weight)(v^{-1}-1).
 \end{aligned}
\]
It remains to bound $2(v^{-1}-1)$ in terms of $z=|\nabla f|_g$.
If $z\leq1/4$, then $\chi(z)=\sqrt{\varepsilon}$ by
\eqref{eq:single-component-cutoff}, so
\[
 2(v^{-1}-1)
 =\frac{2\varepsilon z^2}{\sqrt{1+\varepsilon z^2}+1}
 \leq\varepsilon z^2\leq\frac{\varepsilon}{16}.
\]
If $z\geq1/4$, we use $r^2=1-v^2$ and
$v^{-1}=\sqrt{1+\chi(z)^2z^2}\leq1+z$. Then
\[
 2(v^{-1}-1)
 =(2v^{-1}-1)r^2-(1-v)^2
 \leq(1+2z)r^2\leq6r^2z.
\]
These two bounds prove \eqref{eq:exponent-square-increase}.

Combining  \eqref{eq:exponent-square-increase}
with \eqref{eq:weighted-scalar-difference-estimate}
gives
\begin{equation}\label{eq:L>=}
 \begin{aligned}
 \mathcal L\geq{}&
 \varepsilon\bigl(\Phi^2+2\Phi_\weight\Phi-n\Phi_\weight^2-4\Phi_\theta\bigr)+r^2\left(4\Phi_\weight\Phi-n\Phi_\weight^2
            -8\frac{|U|_{g_0}}{r}\Phi_\theta\right)\\
 &+2r^2z\Phi_\theta-6r^2z(K-\weight)
   -\frac{\varepsilon}{8}(K-\weight).
 \end{aligned}
\end{equation}

To compare the linear and fifth-power terms in $\tan(A\theta)$ that occur
in $\Phi$, factor out $(K-\weight)\tan(A\theta)$. The remaining factor is
$1+K^2\tan^4(A\theta)/(K-\weight)^2$, which suggests setting
\begin{equation}\label{eq:pressure-rescaling}
 T:=K-\weight,\qquad
 a:=\frac{|U|_{g_0}}{r},\qquad
 s:=\sqrt{\frac KT}\tan(A\theta).
\end{equation}
Then $T\geq K$ since $\weight\leq0$, and $0\leq a\leq1$ since
$|U|_{g_0}\leq|U|_g=r$ and we are working on the set where $r>0$. In these
variables, $\Phi=T\tan(A\theta)(1+s^4)$, so the linear and fifth-power
terms have equal magnitude when $|s|=1$.

Differentiating $\Phi$ with respect to $\theta$ and $\weight$, using
$\partial_\weight T=-1$, gives
\begin{equation}\label{eq:solv-pressure}
 \begin{aligned}
 \Phi_\theta
 &=A\sec^2(A\theta)
      \left(T+\frac{5K^2}{T}\tan^4(A\theta)\right)\geq AT,\\
 \Phi_\weight
 &=\tan(A\theta)\left(\frac{K^2}{T^2}\tan^4(A\theta)-1\right).
 \end{aligned}
\end{equation}
Since $|s^4-1|\leq1+5s^4$ and $2|\tan(A\theta)|\leq1+\tan^2(A\theta)$,
\begin{equation}\label{eq:ratioPhi}
 \frac{|\Phi_\weight|}{\Phi_\theta}
 =\frac{|\tan(A\theta)|}{AT(1+\tan^2(A\theta))}
   \frac{|s^4-1|}{1+5s^4}
 \leq\frac{1}{2AT}\leq\frac{1}{2AK}.
\end{equation}
Substituting $\tan(A\theta)=\sqrt{T/K}\,s$ into $\Phi$ and its derivatives
gives
\begin{equation}\label{eq:rescaled-phi-formulas}
 \begin{aligned}
 \Phi&=\frac{T^{3/2}}{\sqrt K}s(1+s^4),\qquad
 \Phi_\weight=\sqrt{\frac TK}s(s^4-1),\\
 \Phi_\theta&=\frac{AT^2}{K}\left(\frac KT+s^2\right)(1+5s^4).
 \end{aligned}
\end{equation}

We now estimate the term $r^2z(2\Phi_\theta-6T)$ in \eqref{eq:L>=}.
By \eqref{eq:solv-pressure}, $\Phi_\theta\geq20T$, so
$2\Phi_\theta-6T\geq\Phi_\theta$. To obtain a lower bound in terms of $r^2$
and $\varepsilon$, we use
\begin{equation}\label{eq:r-square-z-bound}
 r^2z\geq\frac{r^2}{4}-\frac{\varepsilon}{64}.
\end{equation}
Indeed, if $z\geq1/4$, then $r^2z\geq r^2/4$. If $z<1/4$,
\eqref{eq:single-component-cutoff} gives $\chi=\sqrt\varepsilon$,
so $r^2=\chi^2v^2z^2\leq\varepsilon/16$ and the right-hand side of
\eqref{eq:r-square-z-bound} is nonpositive. Thus
\[
 r^2z(2\Phi_\theta-6T)
 \geq \frac{r^2}{4}\Phi_\theta-\frac{\varepsilon}{64}\Phi_\theta.
\]
Substituting this bound into \eqref{eq:L>=} gives 
\begin{equation}\label{eq:L>=2}
 \begin{aligned}
 \mathcal L\geq{}&
 \varepsilon\left(\Phi^2+2\Phi_\weight\Phi
                  -n\Phi_\weight^2-5\Phi_\theta\right)-\varepsilon T\\
 &+r^2\left(4\Phi_\weight\Phi-n\Phi_\weight^2
            +\left(\frac14-8a\right)\Phi_\theta\right).
 \end{aligned}
\end{equation}
To obtain \eqref{eq:expected} from \eqref{eq:L>=2}, it suffices to bound
the terms containing $\varepsilon$ from below by $-100\varepsilon T^2$
and the coefficient of $r^2$ from below by $-T^2a^2/(8n)$.
Indeed, $r^2a^2=|U|_{g_0}^2$.

\paragraph{The terms multiplied by $\varepsilon$.}
We first establish the bounds
\begin{equation}\label{eq:phi-quadratic-bounds}
 |\Phi_\weight|\leq\frac{|\Phi|}{T}\leq\frac{|\Phi|}{K},
 \qquad
 \Phi_\theta\leq AT+\frac{4A}{K}\Phi^2.
\end{equation}
The first bound follows from \eqref{eq:rescaled-phi-formulas} and
$|s^4-1|\leq1+s^4$. For the second, the same formulas give
\[
 \Phi_\theta-AT
 =\frac{AT^2}{K}s^2\left(1+5\frac KT s^2+5s^4\right).
\]
Since $K/T\leq1$ and $5s^2\leq3(1+s^4)$, the expression in
parentheses is at most $4+8s^4\leq4(1+s^4)^2$. Hence
$\Phi_\theta-AT\leq(4A/T)\Phi^2\leq(4A/K)\Phi^2$.

Applying \eqref{eq:phi-quadratic-bounds} to the terms $\Phi^2+2\Phi_\weight\Phi-n\Phi_\weight^2-5\Phi_\theta$ in
\eqref{eq:L>=2}, we obtain
\begin{equation}\label{eq:epsilon-curvature-estimate}
 \begin{aligned}
 &\Phi^2+2\Phi_\weight\Phi-n\Phi_\weight^2-5\Phi_\theta\\
 &\qquad\geq
 \left(1-\frac2K-\frac n{K^2}-\frac{20A}{K}\right)\Phi^2-5AT
 \geq -100T.
 \end{aligned}
\end{equation}
Indeed, $A=20$ and $K=10^{10}n$, so the coefficient of $\Phi^2$ is
positive. After including $-\varepsilon T$, the terms containing
$\varepsilon$ are bounded below by
$-101\varepsilon T\geq-100\varepsilon T^2$, since $T\geq K = 10^{10} n$.

\paragraph{The terms multiplied by $r^2$.}
We first compare $4\Phi_\weight\Phi-n\Phi_\weight^2$ with $\Phi_\theta$.
By \eqref{eq:phi-quadratic-bounds},
$\Phi_\weight^2\leq |\Phi_\weight\Phi|/K$.
If $\Phi_\weight\Phi\geq0$, it follows that
$4\Phi_\weight\Phi-n\Phi_\weight^2
 \geq(4-n/K)\Phi_\weight\Phi\geq0$.
If $\Phi_\weight\Phi<0$, then $s^4<1$, and
\eqref{eq:rescaled-phi-formulas} gives
\[
 |\Phi_\weight\Phi|
 =\frac{T^2}{K}s^2(1-s^8)\leq\frac{T^2}{K}s^2\leq\frac{\Phi_\theta}{A}.
\]
In either case,
\begin{equation}\label{eq:phi-cross-term-bound}
 4\Phi_\weight\Phi-n\Phi_\weight^2
 \geq-\left(\frac4A+\frac n{AK}\right)\Phi_\theta.
\end{equation}
It follows that
\begin{equation}\label{eq:phi-signed-coefficient}
 4\Phi_\weight\Phi-n\Phi_\weight^2
 +\left(\tfrac14-8a\right)\Phi_\theta
 \geq\left(\tfrac1{25}-8a\right)\Phi_\theta.
\end{equation}
since $\tfrac14-4/A-n/(AK)\geq1/25$.

\begin{enumerate}[label=\textup{(\alph*)},leftmargin=*]
\item Suppose $|s|\leq5$. Since $K/T\leq1$,
\eqref{eq:rescaled-phi-formulas} gives
\begin{equation}\label{eq:bounded-tangent-derivative}
 \Phi_\theta\leq20\cdot26\cdot3126\,\frac{T^2}{K}
 <2\cdot10^6\frac{T^2}{K}.
\end{equation}
Note that 
\[
 \frac1{25}-8a
 =400\left(a-\frac1{100}\right)^2-400a^2\geq-400a^2.
\]
Thus \eqref{eq:phi-signed-coefficient} and
\eqref{eq:bounded-tangent-derivative} imply
\begin{equation}\label{eq:bounded-tangent-curvature}
 \begin{aligned}
 4\Phi_\weight\Phi-n\Phi_\weight^2+\left(\tfrac14-8a\right)\Phi_\theta
 &\geq \left(\tfrac1{25}-8a\right)\Phi_\theta \geq-400a^2\Phi_\theta\\
 &\geq-\frac{8\cdot10^8}{K}T^2a^2
 \geq-\frac{T^2a^2}{8n},
 \end{aligned}
\end{equation}
where the last inequality uses $K=10^{10}n$.

\item Suppose $|s|>5$. Since $n/T\leq1$ and
$(s^4-1)^2\leq s^8-1$ in this range, \eqref{eq:rescaled-phi-formulas} gives
\begin{equation}\label{eq:large-tangent-positive-term}
 \begin{aligned}
 4\Phi_\weight\Phi-n\Phi_\weight^2
 &=\frac{T^2}{K}s^2
   \left(4(s^8-1)-\frac nT(s^4-1)^2\right)\\
 &\geq\frac{3T^2}{K}s^2(s^8-1).
 \end{aligned}
\end{equation}
In the formula for $\Phi_\theta$ in \eqref{eq:rescaled-phi-formulas}, we have $K/T+s^2\leq(6/5)s^2$ and
$1+5s^4\leq6s^4$. Therefore
\begin{equation}\label{eq:large-tangent-derivative}
 \Phi_\theta\leq144\frac{T^2}{K}s^6.
\end{equation}
Since $0\leq a\leq1$, the remaining term
$(\tfrac14-8a)\Phi_\theta$ is bounded below by $-8\Phi_\theta$.
Combining \eqref{eq:large-tangent-positive-term} and
\eqref{eq:large-tangent-derivative} now gives
\begin{equation}\label{eq:large-tangent-curvature}
 \begin{aligned}
 &4\Phi_\weight\Phi-n\Phi_\weight^2
       +\left(\tfrac14-8a\right)\Phi_\theta\\
 &\qquad\geq\frac{3T^2}{K}s^2\bigl(s^4(s^4-384)-1\bigr)\geq0,
 \end{aligned}
\end{equation}
because $s^4>625$. The fifth-power term in $\Phi$ gives the positive
term of degree ten in \eqref{eq:large-tangent-positive-term}.
The possible loss from $(\tfrac14-8a)\Phi_\theta$ is at most
$1152(T^2/K)s^6$, which explains the different powers of $s$ in
\eqref{eq:large-tangent-curvature}.
\end{enumerate}

By \eqref{eq:bounded-tangent-curvature} and
\eqref{eq:large-tangent-curvature}, the coefficient of $r^2$ in
\eqref{eq:L>=2} is bounded below by $-T^2a^2/(8n)$ for every $s$.
By \eqref{eq:epsilon-curvature-estimate}, the terms containing
$\varepsilon$, including $-\varepsilon T$, have sum at least
$-101\varepsilon T\geq-100\varepsilon T^2$. Substituting both bounds into
\eqref{eq:L>=2} and using $r^2a^2=|U|_{g_0}^2$, we obtain
\[
 \mathcal L\geq
 -\left(\frac{|U|_{g_0}^2}{8n}+100\varepsilon\right)T^2.
\]
As $0<T=K-\weight\leq K-\hat\weight$, this proves
\eqref{eq:expected} on $\{df\ne0\}$. Both sides of
\eqref{eq:single-component-curvature-loss} are continuous, so the
inequality holds on the closure of this set. On the interior of
$\{df=0\}$, the function $f$ is locally constant. There
$\hat g=g$, $\hat\weight=\weight$, and $U=0$, so the left-hand
side is zero and the right-hand side is nonpositive. This proves
part~\textup{(iii)} of Lemma~\ref{lemma:flattenone} on all of $X$.

\section{Solvability of the divergence equation}\label{app:solvability}
In this appendix, we prove existence and uniqueness for the divergence equation
\eqref{eq:div} used in Lemma~\ref{lemma:flattenone}. Fix a complete
Riemannian manifold $(X^n,g_0)$ of bounded geometry. Choose a cover of
$X$ by $g_0$-geodesic normal charts of a common radius smaller than
the injectivity radius. We use these charts to define the uniform
H\"older spaces.

For an integer $k\geq0$ and $0<\alpha<1$, a function belongs to
$C_b^{k,\alpha}(X)$ if its  derivatives through order $k$
are uniformly bounded and its derivatives of order $k$ are
$\alpha$-H\"older continuous with a common H\"older constant in all
charts. We write $C_b^{k,0}(X)$ for the $C^k$ functions whose
 derivatives through order $k$ are uniformly bounded, and
$C_b^\infty(X):=\bigcap_{k\geq0} C_b^{k,0}(X)$. For tensor fields
these conditions apply to all components. 

\begin{proposition}\label{prop:an-existence}
Let $g$ be a smooth metric on $X$ with uniformly bounded coordinate
derivatives of every order and $g_0\leq g\leq\Lambda g_0$ for some
$\Lambda\geq1$. Let $G,\weight\in C_b^\infty(X)$ with $\weight\leq0$.
Fix $\delta,\hat L>0$ and $0<\varepsilon\leq1$. Let
$\chi\colon[0,\infty)\to[\sqrt\varepsilon,1]$ be a smooth function satisfying
\[
 \chi(z)=\sqrt\varepsilon\quad(0\leq z\leq1/4),\qquad
 \chi(z)=1\quad(z\geq1/2),\qquad
 0\leq\chi'(z)\leq5\quad(z\geq0).
\]
For a function $f$ on $X$, set
\begin{equation}\label{eq:solv-graph-quantities}
 \begin{gathered}
 z:=|\nabla_g f|_g,\qquad v:=(1+\chi(z)^2z^2)^{-1/2},\qquad
 U:=\chi(z)v\nabla_g f,\\
 r:=|U|_g,\qquad \theta:=\frac{G-\hat L f}{\delta}.
 \end{gathered}
\end{equation}
With $A=20$ and $K=10^{10}n$, define
\begin{equation}\label{eq:solv-nonlinearity}
 \Phi(\theta,\weight)
 :=(K-\weight)\tan(A\theta)
    +\frac{K^2}{K-\weight}\tan^5(A\theta),
 \qquad |\theta|<\frac{\pi}{2A}.
\end{equation}
Then there exists a unique $f\in C_b^\infty(X)$ satisfying
\begin{equation}\label{eq:solv-prescribed-equation}
 -\operatorname{div}_g(U)-U(\weight)
 =\frac{\hat L}{\delta}\sqrt{r^2+\varepsilon}\,\Phi(\theta,\weight),
 \qquad |\theta(x)|<\frac{\pi}{2A}\quad(x\in X).
\end{equation}
\end{proposition}

Note that \eqref{eq:solv-prescribed-equation} is precisely \eqref{eq:div}. We prove the proposition by the method of continuity. Replacing $G$
by $\tau G$ changes only the argument $\theta$ in
\eqref{eq:solv-prescribed-equation}; the vector field $U$ and 
$r = |U|_g$ are still determined by $df$ as in \eqref{eq:solv-graph-quantities}.
For $0\leq\tau\leq1$, set
\begin{equation}\label{eq:solv-continuation-family}
 \begin{aligned}
 \theta_\tau&:=\frac{\tau G-\hat L f}{\delta},\\
 \mathcal Q_\tau(f)
 &:=-\operatorname{div}_g(U)-U(\weight)
   -\frac{\hat L}{\delta}\sqrt{r^2+\varepsilon}\,\Phi(\theta_\tau,\weight).
 \end{aligned}
\end{equation}
At $\tau=0$, the function $f=0$ solves $\mathcal Q_0(f)=0$.
At $\tau=1$, the equation $\mathcal Q_1(f)=0$ is precisely
\eqref{eq:solv-prescribed-equation}; we write $\mathcal Q:=\mathcal Q_1$.

Fix $0<\alpha<1$. For the continuity argument, we seek solutions
$f\in C_b^{2,\alpha}(X)$ satisfying $\|\theta_\tau\|_\infty<\pi/(2A)$.
Let $\mathcal I$ be the set of $\tau$ such that \eqref{eq:solv-continuation-family} admits such a solution. Clearly $\mathcal I$  contains $0$, since
$\mathcal Q_0(0)=0$. To prove existence at $\tau=1$, it therefore
suffices to show that $\mathcal I$ is both open and closed in $[0,1]$. For openness, we show that the linearized operator
\eqref{eq:solv-linearization} is an isomorphism from $C_b^{2,\alpha}(X)$
to $C_b^{0,\alpha}(X)$ and apply the implicit function theorem.
Comparison gives uniqueness and the uniform bounds on $f$ and
$\theta_\tau$ in \eqref{eq:solv-strip}. For closedness, the remaining
estimate is the gradient bound \eqref{eq:solv-gradient}. It keeps the
equations uniformly elliptic. Interior H\"older estimates for the
gradient, followed by Schauder estimates, then give a subsequence
converging in $C^2$ on compact sets as $\tau$ tends to a limit value.

\begin{proof}[Proof of Proposition \ref{prop:an-existence}]
   We prove the proposition in three steps. 

\textbf{Openness: linearization and the maximum principle.}
Fix $\tau\in\mathcal I$ and a solution $f\in C_b^{2,\alpha}(X)$ of
$\mathcal Q_\tau(f)=0$ with $\|\theta_\tau\|_\infty<\pi/(2A)$.
To apply the implicit function theorem, we need to show that the
derivative of $\mathcal Q_\tau$ with respect to $f$ is an isomorphism
from $C_b^{2,\alpha}(X)$ to $C_b^{0,\alpha}(X)$. For
$h\in C_b^{2,\alpha}(X)$, vary $f$ by $f_s=f+sh$, keeping $\tau$ fixed.

Let us compute  the derivative at $s=0$ of
$\mathcal Q_\tau(f_s)$, which will be denoted by $D\mathcal Q_f(h)$. We first differentiate $U=\chi(z)v\nabla_g f$, where
$z=|\nabla_g f|_g$ and $v=(1+\chi(z)^2z^2)^{-1/2}$.
Evaluating $z$ and $v$ at $f_s$, let
\[ U_s = \chi(z)v\nabla_g f_s. \]
Write $a(\nabla h)$ for
$\left.\frac{d}{ds}\right|_{s=0}U_s$. Its $i$th component is
$\sum_{j=1}^n a^{ij}\partial_jh$, where
\begin{equation}\label{eq:solv-a}
 a^{ij}=v\chi g^{ij}
 +v^3\left(\frac{\chi'}{z}-\chi^3\right)\nabla^if\nabla^jf.
\end{equation}
 Indeed, for $z>0$ the
variation of $z$ is $\langle\nabla_g f,\nabla_g h\rangle_g/z$, and
$d(\chi v)/dz=v^3(\chi'-z\chi^3)$. Since $\chi$ is constant near
zero, the quotient $\chi'/z$ extends by zero at $z=0$.

 From $r^2=|U|_g^2$ and
$\theta_\tau=(\tau G-\hat L f)/\delta$, the variations at $s=0$ are
\[
 \left.\frac{d}{ds}\right|_{s=0}\sqrt{|U_s|_g^2+\varepsilon}
 =\frac{\langle U,a(\nabla h)\rangle_g}{\sqrt{r^2+\varepsilon}},
 \qquad
 \left.\frac{d}{ds}\right|_{s=0}\frac{\tau G-\hat L f_s}{\delta}
 =-\frac{\hat L}{\delta}h.
\]
Consequently, we have
\begin{equation}\label{eq:solv-linearization}
 \begin{aligned}
 D\mathcal Q_f(h)
 &=-\operatorname{div}_g\!\bigl(a(\nabla h)\bigr)
   -d\weight\bigl(a(\nabla h)\bigr)\\
 &\quad-\frac{\hat L}{\delta}\frac{\Phi}{\sqrt{r^2+\varepsilon}}
        \langle U,a(\nabla h)\rangle_g
   +\frac{\hat L^2}{\delta^2}\sqrt{r^2+\varepsilon}\,\Phi_\theta h ,
 \end{aligned}
\end{equation}
where $\Phi$ and $\Phi_\theta$ are evaluated at $(\theta_\tau,\weight)$.

The eigenvalues of the symmetric matrix $a = (a^{ij})$ are 
\[
 v\chi \quad\text{on }(\nabla_g f)^\perp,\qquad
 v^3(\chi+z\chi')\quad\text{on }\operatorname{span}(\nabla_g f).
\]
 Since $\chi\geq\sqrt\varepsilon$,
$\chi'\geq0$, and $z$ is bounded, the eigenvalues are bounded above
and away from zero on $X$. Hence for $f\in C_b^{2,\alpha}(X)$ with $\|\theta_\tau\|_\infty<\pi/(2A)$,  the
coefficients of $D\mathcal Q_f$ are uniformly $\alpha$-H\"older continuous, and $D\mathcal Q_f$ is a uniformly elliptic second order differential operator.  Furthermore,  its zeroth order coefficient  satisfies 
\begin{equation}\label{eq:solv-positive-coefficient}
 \frac{\hat L^2}{\delta^2}\sqrt{r^2+\varepsilon}\,\Phi_\theta
 \geq\frac{AK\hat L^2\sqrt\varepsilon}{\delta^2}>0,
\end{equation}
since \eqref{eq:solv-pressure} gives $\Phi_\theta\geq A(K-\weight)\geq AK$.

Suppose first that $h$ attains its maximum and minimum. At a
nonnegative maximum $p$, we have $dh(p)=0$ and $\Hess_g h(p)\leq0$.
In a $g$-orthonormal eigenbasis $E_1,\ldots,E_n$ of $a= (a^{ij})$ at $p$, with
eigenvalues $\lambda_i>0$, this gives
\[
 -\operatorname{div}_g\!\bigl(a(\nabla h)\bigr)(p)
 =-\sum_{i=1}^n\lambda_i\,\Hess_g h(p)(E_i,E_i)\geq0.
\]
The first-order terms in \eqref{eq:solv-linearization} vanish at $p$, so
\eqref{eq:solv-positive-coefficient} gives
\[
 h(p)\leq\frac{\delta^2}{AK\hat L^2\sqrt\varepsilon}\,D\mathcal Q_f(h)(p).
\]
Similarly, at a nonpositive minimum $q$, applying the same argument to
$-h$ gives
\[
 h(q)\geq\frac{\delta^2}{AK\hat L^2\sqrt\varepsilon}\,D\mathcal Q_f(h)(q).
\]
It follows that
\begin{equation}\label{eq:solv-inverse}
 \|h\|_\infty
 \leq\frac{\delta^2}{AK\hat L^2\sqrt\varepsilon}
      \|D\mathcal Q_f(h)\|_\infty.
\end{equation}
If an extremum is not attained, the same estimate follows by passing
to a local limit in normal charts centered at points where $h$
approaches its supremum or infimum. Thus
$D\mathcal Q_f\colon C_b^{2,\alpha}(X)\to C_b^{0,\alpha}(X)$ is injective.

The ellipticity and $C^{0,\alpha}$ bounds for the coefficients of
$D\mathcal Q_f$ are uniform in the $g_0$-normal charts. The interior
Schauder estimate therefore holds on the concentric balls of half the
chart radius with a constant independent of the center
\cite[Theorem~6.2, p.~90; Corollary~6.3, p.~93]{GT}. Taking the supremum over these charts and using \eqref{eq:solv-inverse}, we obtain
\begin{equation}\label{eq:schauder}
 \|h\|_{C_b^{2,\alpha}}
 \leq C\bigl(\|D\mathcal Q_f(h)\|_{C_b^{0,\alpha}}+\|h\|_\infty\bigr)
 \leq C'\|D\mathcal Q_f(h)\|_{C_b^{0,\alpha}}.
\end{equation}

To prove surjectivity, fix $\xi\in C_b^{0,\alpha}(X)$ and exhaust $X$
by relatively compact smooth domains $\Omega_j\Subset\Omega_{j+1}$.
On each $\Omega_j$, consider the Dirichlet problem
\[
 D\mathcal Q_f(h_j)=\xi\quad\text{in }\Omega_j,\qquad
 h_j=0\quad\text{on }\partial\Omega_j.
\]
It has a unique solution $h_j\in C^{2,\alpha}(\overline{\Omega_j})$
by the classical Dirichlet theorem (see 
\cite[Theorem~6.14, p.~107]{GT}).\footnote{In the sign convention of \cite[Theorem~6.14]{GT}, the
operator is $-D\mathcal Q_f$, whose zeroth-order coefficient is
negative by \eqref{eq:solv-positive-coefficient}.}  Since $h_j$ vanishes
on the boundary, the maximum principle gives a bound independent of $j$:
\[
 \|h_j\|_{L^\infty(\Omega_j)}
 \leq\frac{\delta^2}{AK\hat L^2\sqrt\varepsilon}\,\|\xi\|_\infty.
\]

Every fixed geodesic normal ball is contained in $\Omega_j$ for all sufficiently
large $j$. On the corresponding geodesic normal ball of half the radius, the interior
Schauder estimate  \eqref{eq:schauder} and the preceding supremum bound give
$\|h_j\|_{C^{2,\alpha}}\leq C'\|\xi\|_{C_b^{0,\alpha}}$, independently
of $j$ and of the geodesic normal ball. A diagonal subsequence therefore converges
in $C^2$ on compact subsets of $X$ to a function $h$ satisfying
$D\mathcal Q_f(h)=\xi$. The same $C^{2,\alpha}$ bound passes to the
limit on each ball, so $h\in C_b^{2,\alpha}(X)$. This proves surjectivity.

\textbf{Uniqueness and bounds by comparison.}
Let $f\in C_b^{2,\alpha}(X)$ satisfy $\|\theta\|_\infty<\pi/(2A)$,
where $\theta=(G-\hat Lf)/\delta$. 
We first prove the comparison principle: for two functions in this class,
\begin{equation}\label{eq:solv-comparison}
 \mathcal Q(f_1)\leq\mathcal Q(f_2)\quad\Longrightarrow\quad f_1\leq f_2.
\end{equation}

Suppose that $f_2-f_1$ has a negative minimum at $p$. Then
$\nabla_g f_1(p)=\nabla_g f_2(p)$ and
$\Hess_g(f_2-f_1)(p)\geq0$. At $p$ the vector field $U$, its length
$r$, and the coefficients $a^{ij}$ in \eqref{eq:solv-a} therefore have
the same values for $f_1$ and $f_2$. Write
$\theta_i=(G-\hat L f_i)/\delta$ for $i=1,2$. Since $f_1(p)>f_2(p)$,
we have $\theta_1(p)<\theta_2(p)$. Subtracting the two operators at
$p$ gives
\[
\begin{aligned}
 \mathcal Q(f_1)-\mathcal Q(f_2)
 &=\sum_{i,j=1}^n a^{ij}\bigl(\Hess_g(f_2-f_1)\bigr)_{ij}\\
 &\quad+\frac{\hat L}{\delta}\sqrt{r^2+\varepsilon}
       \bigl(\Phi(\theta_2,\weight)-\Phi(\theta_1,\weight)\bigr)>0.
\end{aligned}
\]
The first term is nonnegative because $(a^{ij})$ is positive definite,
and the second is positive because $\Phi_\theta>0$ by \eqref{eq:solv-pressure}.
This contradicts the hypothesis in \eqref{eq:solv-comparison}. If the
infimum is negative but not attained, the same argument applies to a limiting $g_0$-geodesic normal chart along a sequence
approaching the infimum, as in the proof of \eqref{eq:solv-inverse}.
Applying \eqref{eq:solv-comparison} in both orders gives uniqueness.

The same argument shows that the solution is increasing with respect
to $G$: if $G_1\leq G_2$ and $f_i$ solves the equation with data
$G_i$, then $f_1\leq f_2$. Indeed, at a negative minimum of $f_2-f_1$,
we still have $(G_1-\hat L f_1)/\delta<(G_2-\hat L f_2)/\delta$.

We call $f$ a lower solution if
$\mathcal Q(f)\leq0$ and an upper solution if $\mathcal Q(f)\geq0$. We now bound a solution of $\mathcal Q$ by explicit lower and upper solutions. For
$0<s<\pi/(2A)$, set
\begin{equation}\label{eq:solv-barriers}
 f_-:=\frac{G-\delta s}{\hat L},\qquad
 f_+:=\frac{G+\delta s}{\hat L}.
\end{equation}
Both have differential $dG/\hat L$, so  $U_\pm \coloneqq  \chi(z)v\nabla_g f_\pm$ coincide
and $-\operatorname{div}_g U_\pm-U_\pm(\weight)$ is bounded independently of
$s$. Moreover, we have $\theta_\pm \coloneqq (G-\hat Lf_\pm)/\delta = \mp s$. By
\eqref{eq:solv-nonlinearity}, $\Phi(-s,\weight)=-\Phi(s,\weight)$ and
\[
 \Phi(s,\weight)\geq K\tan(As)\to +\infty
 \qquad\text{as }s \to \frac{\pi}{2A},
\]
uniformly for $\weight\leq0$. Since $\sqrt{r^2+\varepsilon}\geq
\sqrt\varepsilon$, we can choose $s$ so that
$\mathcal Q(f_-)<0<\mathcal Q(f_+)$. For every solution $f$,
comparison with $f_-$ and $f_+$ now gives
\begin{equation}\label{eq:solv-strip}
 f_-\leq f\leq f_+,\qquad
 |\theta|\leq s<\frac{\pi}{2A},\qquad
 \|f\|_\infty\leq\frac{\|G\|_\infty+\delta s}{\hat L}.
\end{equation}

\textbf{Closedness: a uniform gradient bound.}
Our goal is to prove that, for every $\tau\in[0,1]$, every solution
$f\in C_b^{2,\alpha}(X)$ of $\mathcal Q_\tau(f)=0$ with
$\|\theta_\tau\|_\infty<\pi/(2A)$ satisfies
\begin{equation}\label{eq:solv-gradient}
	\|df\|_\infty\leq
	\frac{\|dG\|_\infty}{\hat L}
	+\frac{\delta\|d\weight\|_\infty}{2AK\hat L}
	+\frac{\rho \delta^2}{AK\hat L^2\sqrt\varepsilon}.
\end{equation}
Throughout this calculation, $\nabla$ denotes the Levi-Civita connection
of $g$, $\nabla f$ is the gradient with respect to $g$, and all norms
are taken with respect to $g$. Here $A=20$, $K=10^{10}n$, and $\rho\geq0$ is chosen so that
\begin{equation}
 \operatorname{Ric}_g-\nabla^2\weight\geq-\rho g.
\end{equation}
Such a $\rho$ exists by Proposition~\ref{prop:an-existence}, since the
curvature of $g$ and the covariant Hessian of $\weight$ are bounded.
Thus the right-hand side of \eqref{eq:solv-gradient} depends only on
$n$, $\hat L$, $\delta$, $\varepsilon$, $\rho$, $\|dG\|_\infty$,
and $\|d\weight\|_\infty$.

It suffices to prove \eqref{eq:solv-gradient} for $\mathcal Q(f)=0$.
Indeed, replacing $G$ by $\tau G$ gives the equation
$\mathcal Q_\tau(f)=0$, and $\|d(\tau G)\|_\infty
=\tau\|dG\|_\infty\leq\|dG\|_\infty$ for $0\leq\tau\leq1$.
For each fixed solution $f\in C_b^{2,\alpha}(X)$, successive interior
Schauder estimates in the $g_0$-geodesic normal charts give
$f\in C_b^\infty(X)$ \cite[Theorem~6.17, p.~109]{GT}.

Set $z:=|\nabla f|_g$. If $z$ vanishes identically, the estimate \eqref{eq:solv-gradient} 
is immediate. Now suppose first that $z$ attains its positive maximum
at $p\in X$. Then $dz(p)=0$ and $\nabla^2(z^2)(p)\leq0$.
By symmetry of the Hessian, for every $W\in T_pX$ we have
\[
 \langle\nabla_{\nabla f}\nabla f,W\rangle_g
 =\nabla^2f(W,\nabla f)=\tfrac12 d(z^2)(W)=0.
\]
Thus $\nabla_{\nabla f}\nabla f=0$ at $p$. By \eqref{eq:solv-a},
\[
 a=v\chi\,g^{-1}
   +v^3\left(\frac{\chi'}{z}-\chi^3\right)\nabla f \nabla f.
\]
Both scalar coefficients depend only on $z$, so their derivatives
vanish at $p$ because $dz(p)=0$. Metric compatibility of Levi-Civita connection gives
$\nabla g^{-1}=0$. Applying $\nabla_{\nabla f}$ to \eqref{eq:solv-a},
to $U=\chi v\nabla f$, and to $r=\chi vz$, we obtain at $p$,
\[
 \nabla_{\nabla f}a=0,\qquad
 \nabla_{\nabla f}U=0,\qquad
 dr(\nabla f)=0.
\]

We differentiate $\mathcal Q(f)=0$ in the direction $\nabla f$ to
compute the third derivatives of $f$ that occur in the Bochner identity.
For a covariant two-tensor $S$, write
$\langle a,S\rangle:=\sum_{i,j=1}^n a^{ij}S_{ij}$.
Since $\operatorname{div}_g U=\langle a,\nabla^2 f\rangle$, the
equation $\mathcal Q(f)=0$ takes the form
\begin{equation}\label{eq:solv-expanded-divergence}
 \langle a,\nabla^2 f\rangle+v\chi\langle d\weight,df\rangle_g
 +\frac{\hat L}{\delta}\sqrt{r^2+\varepsilon}\,\Phi(\theta,\weight)=0.
\end{equation}
At $p$, both $d(v\chi)$ and $\nabla_{\nabla f}\nabla f$ vanish, so
\[
 d\bigl(v\chi\langle d\weight,df\rangle_g\bigr)(\nabla f)
 =v\chi\,\nabla^2\weight(\nabla f,\nabla f).
\]
Also, $dr(\nabla f)=0$. Thus in the last term of
\eqref{eq:solv-expanded-divergence} only $\Phi(\theta,\weight)$ contributes
to the derivative at $p$. From $\theta=(G-\hat L f)/\delta$ we get
\[
 \begin{aligned}
 d\theta(\nabla f)
 &=\frac{\langle dG,df\rangle_g-\hat L z^2}{\delta},\\
 d\Phi(\nabla f)
 &=\frac{\Phi_\theta}{\delta}
     \bigl(\langle dG,df\rangle_g-\hat L z^2\bigr)
   +\Phi_\weight\langle d\weight,df\rangle_g .
 \end{aligned}
\]
Let $c$ denote the zeroth-order coefficient of $D\mathcal Q_f$ at $p$,
\[
 c:=\frac{\hat L^2}{\delta^2}\sqrt{r^2+\varepsilon}\,\Phi_\theta>0
 \qquad\text{by \eqref{eq:solv-positive-coefficient}.}
\]
Since $\nabla_{\nabla f}a=0$ at $p$, the derivative of
\eqref{eq:solv-expanded-divergence} in the direction $\nabla f$ gives
\begin{equation}\label{eq:equationInDf}
 \begin{aligned}
 \langle a,\nabla_{\nabla f}\nabla^2 f\rangle
 ={}&-v\chi\,\nabla^2\weight(\nabla f,\nabla f)\\
 &+c\left(z^2-\frac{\langle dG,df\rangle_g}{\hat L}
          -\frac{\delta}{\hat L}\frac{\Phi_\weight}{\Phi_\theta}
                         \langle d\weight,df\rangle_g\right).
 \end{aligned}
\end{equation}

We would like to rewrite  $\langle a,\nabla_{\nabla f}\nabla^2 f\rangle$ in terms of  $\langle a,\nabla^2(z^2/2)\rangle$ at $p$. Note that 
\[
\langle a,\nabla^2(z^2/2)\rangle
=v\chi\,\Delta_g(z^2/2)
+b\,\nabla^2(z^2/2)(\nabla f,\nabla f).
\]
For the term $\Delta_g(z^2/2)$, it follows from the Bochner formula that 
\[
 \Delta_g(z^2/2)=|\nabla^2 f|_g^2
   +d(\Delta_g f)(\nabla f)+\operatorname{Ric}_g(\nabla f,\nabla f).
\]
For the term $\nabla^2(z^2/2)(\nabla f,\nabla f)$, the identity
$d(z^2/2)=\nabla^2 f(\nabla f,\cdot)$ and
$\nabla_{\nabla f}\nabla f=0$ at $p$ give
\[
 \nabla^2(z^2/2)(\nabla f,\nabla f)
 =(\nabla_{\nabla f}\nabla^2 f)(\nabla f,\nabla f).
\]
These, together with the fact that $d(\Delta_g f)(\nabla f)$ is the $g$-trace of
$\nabla_{\nabla f}\nabla^2 f$, imply
\begin{equation}\label{eq:Bochner}
 \langle a,\nabla^2(z^2/2)\rangle
 = v\chi|\nabla^2 f|_g^2+\langle a,\nabla_{\nabla f}\nabla^2 f\rangle
   +v\chi\operatorname{Ric}_g(\nabla f,\nabla f).
\end{equation}
At the maximum $p$, $\nabla^2(z^2/2)\leq0$ and $a$ is positive
definite, so the left-hand side of \eqref{eq:Bochner} is nonpositive.
Plugging \eqref{eq:Bochner} into  \eqref{eq:equationInDf} and using $v\chi|\nabla^2 f|_g^2\geq0$
therefore gives
\begin{equation}\label{eq:solv-bochner}
 \begin{aligned}
 c\left(z^2-\frac{\langle dG,df\rangle_g}{\hat L}
          -\frac{\delta}{\hat L}\frac{\Phi_\weight}{\Phi_\theta}
                         \langle d\weight,df\rangle_g\right)
 &\leq -v\chi(\operatorname{Ric}_g-\nabla^2\weight)(\nabla f,\nabla f)\\
 &\leq \rho v\chi z^2=\rho rz\leq\rho z .
 \end{aligned}
\end{equation}
Here we used $\operatorname{Ric}_g-\nabla^2\weight\geq-\rho g$
and $r=v\chi z<1$. Dividing \eqref{eq:solv-bochner} by $cz>0$,
applying Cauchy--Schwarz to the two inner products, and using
$|\Phi_\weight|/\Phi_\theta\leq1/(2AK)$ from \eqref{eq:ratioPhi}, we obtain
\[
 z(p)\leq\frac{\|dG\|_\infty}{\hat L}
          +\frac{\delta\|d\weight\|_\infty}{2AK\hat L}
          +\frac{\rho}{c}.
\]
By \eqref{eq:solv-positive-coefficient},
$\rho/c\leq\rho\delta^2/(AK\hat L^2\sqrt\varepsilon)$.
Since $z(p)=\|df\|_\infty$, this proves \eqref{eq:solv-gradient}
when $z$ attains its maximum.

For the general case, choose $p_j\in X$ with $z(p_j)\to\sup_X z$.
Bounded geometry gives $g_0$-geodesic normal charts centered at $p_j$,
all defined on the same Euclidean ball $B$ centered at $0$.
In these charts, the components of $g$ and the functions $\weight,G,f$
have uniform bounds on all derivatives. By Arzel\`a--Ascoli and a
diagonal argument, a common subsequence converges in $C^\infty_{\mathrm{loc}}(B)$
to $g_\infty,\weight_\infty,G_\infty,f_\infty$, respectively.
The uniform lower bound on $g$ makes $g_\infty$ positive definite.
By \eqref{eq:solv-strip}, $|\theta|\leq s<\pi/(2A)$, so we may pass to
the limit in \eqref{eq:solv-prescribed-equation} and obtain the same
equation for $f_\infty$ with data $g_\infty,\weight_\infty,G_\infty$.
Since $z\leq\sup_X z$ in every chart, 
\[
 |df_\infty(x)|_{g_\infty}\leq\sup_X z \quad(x\in B),\qquad
 |df_\infty(0)|_{g_\infty}=\lim_{j\to\infty}z(p_j)=\sup_X z .
\]
Thus $|df_\infty|_{g_\infty}$ attains its maximum at $0$.
The inequality $\operatorname{Ric}_g-\nabla^2\weight\geq-\rho g$ and the
bounds on $|dG|_g$ and $|d\weight|_g$ pass to the limit with the same
constants. Applying the preceding
calculation at $0$ therefore gives \eqref{eq:solv-gradient} for $\sup_X z$.

\textbf{Conclusion of the continuity argument.} Recall that $\mathcal I$ is the set of $\tau$ such that \eqref{eq:solv-continuation-family} admits such a solution.
Since $\mathcal Q_0(0)=0$, $\mathcal I$ clearly 
contains $0$. At each solution, the linearization \eqref{eq:solv-linearization}
is an isomorphism from $C_b^{2,\alpha}(X)$ to $C_b^{0,\alpha}(X)$.
The Banach implicit function theorem therefore gives a solution for all nearby
$\tau$, so $\mathcal I$ is open in $[0,1]$
\cite[Theorem~17.6, p.~447]{GT}.

To prove closedness, let $\tau_j\in\mathcal I$ tend to $\tau\in[0,1]$
and choose solutions $f_j$ of $\mathcal Q_{\tau_j}(f_j)=0$.
Applying \eqref{eq:solv-strip} and
\eqref{eq:solv-gradient} with $G$ replaced by $\tau_jG$ gives
\[
 \sup_j\bigl(\|f_j\|_\infty+\|df_j\|_\infty\bigr)<\infty,\qquad
 \sup_j\left\|\frac{\tau_jG-\hat Lf_j}{\delta}\right\|_\infty
 \leq s<\frac{\pi}{2A}.
\]
By \eqref{eq:solv-a}, the ellipticity bounds at $f_j$ are independent of $j$.
In the $g_0$-geodesic normal charts, the interior H\"older estimate for
$df_j$ followed by the interior Schauder estimate gives a uniform
$C_b^{2,\beta}(X)$ bound on $f_j$ for some $0<\beta<1$
\cite[Theorems~13.1 and~6.2]{GT}.

A diagonal subsequence converges in $C^2$ on compact sets to
$f\in C_b^{2,\beta}(X)$. Passing to the limit gives $\mathcal Q_\tau(f)=0$
and $\|(\tau G-\hat Lf)/\delta\|_\infty\leq s$. Successive interior
Schauder estimates for the smooth data give $f\in C_b^\infty(X)$
\cite[Theorem~6.17]{GT}. Hence $\tau\in\mathcal I$, proving closedness.

Since $[0,1]$ is connected, $\mathcal I=[0,1]$. At $\tau=1$ this gives
a solution of \eqref{eq:solv-prescribed-equation}. For any $C_b^\infty$
solution in the stated pointwise range, the left-hand side of
\eqref{eq:solv-prescribed-equation} is bounded. Since
$\sqrt{r^2+\varepsilon}\geq\sqrt\varepsilon$ and
$|\Phi(\theta,\weight)|\geq K|\tan(A\theta)|$, it follows that
$\|\theta\|_\infty<\pi/(2A)$. The comparison principle
\eqref{eq:solv-comparison} therefore gives uniqueness.
\end{proof}

\section{The kernel of the comparison to proper actions}
\label{app:proper-stolz-kernel}

In this appendix, we give some more details on the proof of \eqref{eq:proper-stolz-kernel}, which is outlined in 
\cite[pp.~25--27, proofs of Theorems~3.10 and~3.11]{StolzProper}.
Let $\Gamma$ be a discrete group and let
\begin{equation}\label{eq:proper-kernel-comparison-appendix}
 j_{\Gamma,n}:KO_n(B\Gamma)\cong KO_n^\Gamma(E\Gamma)
       \longrightarrow KO_n^\Gamma(\underline E\Gamma)
\end{equation}
be induced by $E\Gamma\to\underline E\Gamma$.
Write $b\in KO_8(\mathrm{pt})$ for the real Bott element. Let
$\operatorname{Pos}KO_n(B\Gamma)$ be the subgroup generated by
$b^{-k}v_*[D_P]$, where $k\ge0$, $P^{n+8k}$ is a closed spin
manifold admitting positive scalar curvature, and
$v\colon P\to B\Gamma$.

\begin{proposition}[{\cite[proofs of Theorems~3.10 and~3.11]{StolzProper}}]\label{prop:proper-stolz-kernel}
For every discrete group $\Gamma$ and every $n\in\Z$,
\begin{equation}\label{eq:proper-stolz-kernel-appendix}
 \ker j_{\Gamma,n}\subseteq\operatorname{Pos}KO_n(B\Gamma).
\end{equation}
\end{proposition}

\begin{proof}
Fix $x\in\ker j_{\Gamma,n}$. We first work at a prime $p$,
writing $A_{(p)}:=A\otimes\Z_{(p)}$ for localization of an abelian
group $A$. At the end we pass from these localized statements to
the integral inclusion.

\paragraph{1. Reduction to finite $p$-subgroups.}
Let $\mathcal F_p$ be the family of finite $p$-subgroups of $\Gamma$,
and let $E_{\mathcal F_p}\Gamma$ be the univeral  space for  actions with stabilizers
in $\mathcal F_p$. The map 
\[ KO_n(B\Gamma)\to  KO_n^\Gamma(\underline E\Gamma) \]
(after localization at a prime $p$) has the decomposition 
\begin{equation}\label{eq:proper-prime-local-comparison}
 KO_n(B\Gamma)_{(p)}
 \xrightarrow{f_{p,n}}KO_n^\Gamma(E_{\mathcal F_p}\Gamma)_{(p)}
 \xrightarrow{g_{p,n}}KO_n^\Gamma(\underline E\Gamma)_{(p)}.
\end{equation}
\begin{claim}[{\cite[p.~26, proof of Theorem~3.11]{StolzProper}}]
    The map $g_{p,n}$ is split injective.
\end{claim}
To prove the claim, we first construct compatible splittings of
the maps
\begin{equation}\label{eq:proper-finite-subgroup-collapse}
 KO_n^H(E_{\mathcal F_p}\Gamma)_{(p)}
       \longrightarrow KO_n^H(\mathrm{pt})_{(p)},
       \qquad H\subset\Gamma\text{ finite},
\end{equation}
induced by collapse to a point. Here $E_{\mathcal F_p}\Gamma$,
restricted to $H$, is a model for the classifying space for the
$p$-subgroups of $H$.

Dress's classification
\cite[Proposition~2 and its localized extension,
pp.~216--217]{DressSolvable}, as restated in
\cite[Theorem~3.4]{BohmeSplittings}, gives an idempotent
selecting this family of subgroups. Together with the sphere
splitting in \cite[Proposition~3.15]{BohmeSplittings}, it
identifies the collapse map, after passing to suspension spectra
and $p$-localization, with the inclusion of a direct summand of
the $p$-local $H$-equivariant sphere spectrum. Taking the corresponding equivariant $KO$ groups 
therefore gives a left inverse for
\eqref{eq:proper-finite-subgroup-collapse}, defined at the level
of spectra. These splittings are compatible with subgroup
inclusions and conjugation
\cite[Proposition~3.9 and Remark~3.11]{BohmeSplittings}.

Consider the orbit category of finite subgroups with objects $\Gamma/H$, where $H\subset\Gamma$ is finite,  and morphisms the $\Gamma$-equivariant
maps between these orbits. By the orbit-category description
in \cite[p.~26, proof of Theorem~3.11]{StolzProper}, taking
homotopy colimits of the maps
\eqref{eq:proper-finite-subgroup-collapse} at the spectrum level
gives $g_{p,n}$ on the $n$-th homotopy  groups $\pi_n$. Their compatible left inverses
therefore give a left inverse for $g_{p,n}$. Consequently,
\begin{equation}\label{eq:proper-prime-local-kernel}
 (\ker j_{\Gamma,n})_{(p)}=\ker f_{p,n}.
\end{equation}
Let $x_{(p)}\in\ker f_{p,n} = (\ker j_{\Gamma,n})_{(p)}$ be the element induced by $x$.  
\paragraph{2. Expressing the kernel by cyclic-subgroup products.}
For a finite $p$-subgroup $H\subset\Gamma$, we have the map 
\begin{equation}\label{eq:proper-finite-group-comparison}
 j_{H,i}\colon KO_i(BH)\cong KO_i^H(EH)
       \longrightarrow KO_i^H(\mathrm{pt}),
\end{equation}
since $\underline EH=\mathrm{pt}$. To describe its kernel,
let $\mathbf F_H$ be the homotopy fiber of the corresponding map at
the level of $p$-localized spectra. Similarly, let
$\mathbf F_{\Gamma,p}$ be the homotopy fiber of the spectrum map
inducing $f_{p,*}$ in \eqref{eq:proper-prime-local-comparison}.
Their  exact sequences of homotopy groups give
\begin{equation}\label{eq:proper-kernel-fiber-sequences}
 \begin{gathered}
 \pi_i\mathbf F_H\xrightarrow{\partial_H}KO_i(BH)_{(p)}
       \xrightarrow{j_{H,i}}KO_i^H(\mathrm{pt})_{(p)},\\
 \pi_n\mathbf F_{\Gamma,p}\xrightarrow{\partial_{\Gamma,p}}
       KO_n(B\Gamma)_{(p)}
       \xrightarrow{f_{p,n}}KO_n^\Gamma(E_{\mathcal F_p}\Gamma)_{(p)}.
 \end{gathered}
\end{equation}
In particular, $x_{(p)}$ lifts to
$\widetilde x\in\pi_n\mathbf F_{\Gamma,p}$. We will express this
lift using the finite-group fibers $\mathbf F_H$ and then apply
$\partial_{\Gamma,p}$.

For each finite cyclic $p$-subgroup $H$, set
\begin{equation}\label{eq:proper-centralizer-product-map}
 \begin{gathered}
 C_\Gamma(H):=\{c\in\Gamma:ch=hc\text{ for every }h\in H\},\\
 m_H\colon H\times C_\Gamma(H)\longrightarrow\Gamma,
       \qquad m_H(h,c):=hc.
 \end{gathered}
\end{equation}
The homomorphism $m_H$ induces the map of classifying spaces
\begin{equation}\label{eq:proper-centralizer-classifying-map}
 Bm_H\colon BH\times BC_\Gamma(H)\longrightarrow B\Gamma.
\end{equation}

Let
\begin{equation}\label{eq:proper-orbit-categories}
 \mathcal O_p:=\operatorname{Or}_{\mathcal F_p}(\Gamma),
 \qquad
 \mathcal O_p^{\mathrm{cyc}}\subset\mathcal O_p
\end{equation}
be the full subcategories of the orbit category consisting of finite
$p$-subgroups and finite cyclic $p$-subgroups, respectively. Let
\begin{equation}\label{eq:proper-free-orbit-inclusion}
 i\colon\operatorname{Or}_{\{1\}}(\Gamma)\hookrightarrow\mathcal O_p
\end{equation}
be the inclusion of the full subcategory consisting of the single object  $\Gamma/\{1\}$.

Consider the covariant functor
\begin{equation}\label{eq:proper-orbit-ko-diagram}
 \mathbf K\colon\mathcal O_p\longrightarrow\mathrm{Spectra}, \textup{ by }
 \Gamma/H \mapsto \mathbf{KO}^H(\mathrm{pt})_{(p)},
\end{equation}
where $\mathbf{KO}^H(-)$ denotes the spectrum of
$H$-equivariant $KO$-homology. Write $\mathbf{KO}$ for the
ordinary $KO$-theory spectrum. Let $\mathbf L$ be the
homotopy left Kan extension of the restriction $i^*\mathbf K$
along $i$, which gives $\mathbf L(\Gamma/H)\simeq(\mathbf{KO}\wedge BH_+)_{(p)}$. Here $+$ denotes a disjoint basepoint. Consider the natural transformation
\begin{equation}\label{eq:proper-kan-extension-comparison}
 \mathbf j\colon\mathbf L\longrightarrow\mathbf K,
\end{equation}
where, for the orbit $\Gamma/H$, the corresponding map is
\[
 \mathbf j_{\Gamma/H}\colon
 (\mathbf{KO}\wedge BH_+)_{(p)}
 \longrightarrow \mathbf{KO}^H(\mathrm{pt})_{(p)}.
\]
On the $i$-th
homotopy group, this induces the $p$-localization of
$j_{H,i}$ from \eqref{eq:proper-finite-group-comparison}:
\[
 (j_{H,i})_{(p)}\colon
 KO_i(BH)_{(p)}\cong KO_i^H(EH)_{(p)}
 \longrightarrow KO_i^H(\mathrm{pt})_{(p)}.
\]
Taking the pointwise homotopy fiber defines
\begin{equation}\label{eq:proper-orbit-fiber-diagram}
 \mathbf F\colon\mathcal O_p\longrightarrow\mathrm{Spectra} \quad \textup{ with  }
 \mathbf F(\Gamma/H):=\operatorname{hofib}(\mathbf j_{\Gamma/H})
       \simeq\mathbf F_H.
\end{equation}

Taking homotopy colimits gives the following commutative diagram
of spectra, whose rows are homotopy fiber sequences:
\begin{equation}\label{eq:proper-orbit-hocolimit-diagram}
 \begin{tikzcd}[ampersand replacement=\&,column sep=2.5em,row sep=2.5em]
 \operatorname*{hocolim}_{\mathcal O_p}\mathbf F
    \arrow[r]\arrow[d,"\simeq"']
 \& \operatorname*{hocolim}_{\mathcal O_p}\mathbf L
    \arrow[r,"\operatorname{hocolim}\mathbf j"]\arrow[d,"\simeq"]
 \& \operatorname*{hocolim}_{\mathcal O_p}\mathbf K
    \arrow[d,"\simeq"]\\
 \mathbf F_{\Gamma,p}\arrow[r]
 \& (\mathbf{KO}\wedge B\Gamma_+)_{(p)}
    \arrow[r,"\mathbf f_p"]
 \& \mathbf{KO}^{\Gamma}(E_{\mathcal F_p}\Gamma)_{(p)}.
 \end{tikzcd}
\end{equation}
Here $\mathbf f_p$ induces $f_{p,n}$ on the $n$-th homotopy group $\pi_n$, and
$\mathbf F_{\Gamma,p}$ is the homotopy fiber of $\mathbf f_p$. The middle vertical
equivalence follows from the homotopy left Kan extension, and the right vertical equivalence follows by expressing \(E_{\mathcal F_p}\Gamma\) as the homotopy colimit of the orbits \(\Gamma/H\) over \(\mathcal O_p\), applying equivariant \(KO\)-homology, and using \(\mathbf{KO}^{\Gamma}(\Gamma/H)\simeq\mathbf{KO}^{H}(\mathrm{pt})\), cf. \cite[pp.~26--27, proof of Theorem~3.11]{StolzProper}. Since homotopy colimits of spectra preserve
homotopy fiber sequences, these two equivalences give
\begin{equation}\label{eq:proper-global-fiber-hocolimit}
 \operatorname*{hocolim}_{\mathcal O_p}\mathbf F
       \simeq\mathbf F_{\Gamma,p}.
\end{equation}

Let $\mathcal C_p$ have one object $H$ for each conjugacy class
of finite cyclic $p$-subgroups, with endomorphism group
$C_\Gamma(H)$ and no morphisms between distinct objects. Define the functor
\begin{equation}\label{eq:proper-centralizer-category-functor}
 \begin{gathered}
 J\colon\mathcal C_p\longrightarrow\mathcal O_p^{\mathrm{cyc}}
 \end{gathered}
\end{equation}
by $J(H):=\Gamma/H$ and $J(c)(\gamma H):=\gamma c^{-1}H$ for $c\in C_\Gamma(H)$. Recall that $\mathbf F_H$ is the homotopy fiber from \eqref{eq:proper-kernel-fiber-sequences}.
Let us use the 
natural rational model for $\mathbf F_H$ from 
\cite[Corollary~3.8 and p.~27]{StolzProper}. Then the
restriction of $J^*\mathbf F$ to each endomorphism group
$C_\Gamma(H)$ is constant, since conjugation by its elements
acts trivially on $H$. Consequently,
\begin{equation}\label{eq:proper-centralizer-hocolimit}
 \operatorname*{hocolim}_{\mathcal C_p}J^*\mathbf F
       \simeq\bigvee_{(H)}
              \bigl(\mathbf F_H\wedge BC_\Gamma(H)_+\bigr).
\end{equation}

The relevant composite is
\begin{equation}\label{eq:proper-centralizer-hocolimit-maps}
 \operatorname*{hocolim}_{\mathcal C_p}J^*\mathbf F
 \xrightarrow{J_*}
 \operatorname*{hocolim}_{\mathcal O_p^{\mathrm{cyc}}}\mathbf F
 \longrightarrow
 \operatorname*{hocolim}_{\mathcal O_p}\mathbf F.
\end{equation}
The first map $J_*$ is labeled $k$ and the second map is labeled  $h$, respectively, on p.~27
of \cite{StolzProper}. For every finite $p$-subgroup $H$ and every $i\in\Z$,
the group $\pi_i(\mathbf F(\Gamma/H))$ is a $\Q$-vector space by
\cite[Corollary~3.8]{StolzProper}. Artin induction applied to the
functor $\mathbf F$ in \eqref{eq:proper-orbit-fiber-diagram} gives
the homotopy equivalence $h$,  cf
\cite[\S9.2, Theorem~17 and its corollary]{SerreRepresentations}
and \cite[p.~27, proof of Theorem~3.11]{StolzProper}. For the first map $k=J_*$ in
\eqref{eq:proper-centralizer-hocolimit-maps}, we use the
surjectivity statement in
\cite[p.~27, proof of Theorem~3.11]{StolzProper}.
Under \eqref{eq:proper-centralizer-hocolimit}, this means that
every class in
$\pi_n(\operatorname*{hocolim}_{\mathcal O_p^{\mathrm{cyc}}}\mathbf F)$
is a finite sum of images of classes in
$\pi_n(\mathbf F_H\wedge BC_\Gamma(H)_+)$,
where $H$ runs over finite cyclic $p$-subgroups up to conjugacy.
For the construction of these centralizer maps and the
equivariant Chern character theorem implying the surjectivity
of their direct sum, see
\cite[Theorems~0.1--0.2 and \S4, (4.2)]{LuckHomologyCharacters}.
Taking $\pi_n$ in \eqref{eq:proper-centralizer-hocolimit-maps}
and using \eqref{eq:proper-global-fiber-hocolimit} and
\eqref{eq:proper-centralizer-hocolimit} therefore gives the
surjection
\begin{equation}\label{eq:proper-centralizer-fiber-surjection}
 \bigoplus_{(H)}
 \pi_n\bigl(\mathbf F_H\wedge BC_\Gamma(H)_+\bigr)
       \longrightarrow\pi_n\mathbf F_{\Gamma,p},
\end{equation}
where $(H)$ runs over conjugacy classes of finite cyclic
$p$-subgroups.

Recall that 
$\widetilde x\in\pi_n\mathbf F_{\Gamma,p}$ is a lift of $x_{(p)}$. We explain why \eqref{eq:proper-centralizer-fiber-surjection}
gives products with coefficients in $\Z_{(p)}$, although the
fiber calculation is rational. The rational $KO$-module
structure of $\mathbf F_H$ expresses each class on the left
as a finite sum of external products of elements of
$\pi_i\mathbf F_H$ with classes in
$KO_{n-i}(BC_\Gamma(H))\otimes\Q$. A denominator in the second
factor can be moved to the first factor, since
$\pi_i\mathbf F_H$ is a rational vector space:
\begin{equation}\label{eq:proper-fiber-denominators}
 \zeta\times\frac{\eta}{d}
       =\frac{\zeta}{d}\times\eta,
 \qquad
 \zeta\in\pi_i\mathbf F_H,\quad
 \eta\in KO_{n-i}(BC_\Gamma(H))_{(p)},\quad d\ge1.
\end{equation}
 Exactness in
\eqref{eq:proper-kernel-fiber-sequences} gives
$\partial_H(\zeta/d)\in(\ker j_{H,i})_{(p)}$. The image of $\partial_H(\zeta/d)\times\eta$ under the map  $Bm_H$ from \eqref{eq:proper-centralizer-classifying-map}
is 
$(Bm_H)_*(\partial_H(\zeta/d)\times\eta) \in KO_n(B\Gamma)_{(p)} $.
Applying this to a preimage of $\widetilde x$ in
\eqref{eq:proper-centralizer-fiber-surjection} yields
\begin{equation}\label{eq:proper-kernel-product-generation}
 \begin{gathered}
 x_{(p)}=\sum_{\ell=1}^{r}
       (Bm_{H_\ell})_*(\xi_\ell\times\eta_\ell)
 \end{gathered}
\end{equation}
with $\xi_\ell\in(\ker j_{H_\ell,i_\ell})_{(p)}$ and $
 \eta_\ell\in KO_{n-i_\ell}(BC_\Gamma(H_\ell))_{(p)},$ where each $H_\ell$ is a finite cyclic $p$-subgroup.

\paragraph{3. Positive scalar curvature on the products.}
The equivariant index identifies $KO_i^H(\mathrm{pt})$ with
$KO_i(C^*_{\R}H)$, and the map $j_{H,i}$ with the Baum-Connes assembly map, where $C^*_{\R}H$ is the group algebra of $H$ with $\R$-coefficients.
The finite-group stable Gromov--Lawson--Rosenberg theorem
\cite[Theorem~4.6]{RS} therefore gives
\begin{equation}\label{eq:proper-finite-group-positive-kernel}
 \ker j_{H,i}=\operatorname{Pos}KO_i(BH).
\end{equation}
Also, every  $KO$-homology class is represented by a
closed spin manifold after multiplication by a sufficiently
large power of the Bott manifold $b$ \cite[Theorem~4.3]{RS}.

Fix a summand of \eqref{eq:proper-kernel-product-generation}.
After clearing denominators prime to $p$ and multiplying by
suitable powers of $b$, the two factors are represented by
closed spin manifolds $P\to BH_\ell$ and
$Q\to BC_\Gamma(H_\ell)$, respectively, with $P$ admitting
positive scalar curvature. Their external product is
represented by $P\times Q$. Choose metrics $g_P$ and $g_Q$ with
$\Scal_{g_P}>0$. Since both manifolds are compact,
\begin{equation}\label{eq:proper-positive-product-metric}
 \Scal_{t^2g_P\oplus g_Q}
     =t^{-2}\Scal_{g_P}+\Scal_{g_Q}>0
       \qquad\text{for sufficiently small }t>0.
\end{equation}
The map of this product to $B\Gamma$ is the product of the maps
to $BH_\ell$ and $BC_\Gamma(H_\ell)$, followed by $Bm_{H_\ell}$. Hence each summand
belongs to $\operatorname{Pos}KO_n(B\Gamma)_{(p)}$, and so does
$x_{(p)}$.

\paragraph{4. Returning to integral coefficients.}
We have shown that 
$x_{(p)}\in\operatorname{Pos}KO_n(B\Gamma)_{(p)}$, for every prime $p$. Let
$\bar x$ be the image of $x$ in
$KO_n(B\Gamma)/\operatorname{Pos}KO_n(B\Gamma)$.
Then $\bar x_{(p)}=0$ for every prime. A nonzero element of
infinite order remains nonzero in every localization, and a
nonzero element of finite order remains nonzero at a prime
dividing its order. Thus $\bar x=0$, proving
\eqref{eq:proper-stolz-kernel-appendix}.
\end{proof}

\end{document}